\documentclass[11pt,a4paper]{amsart}
\usepackage[a4paper,margin=2.6cm]{geometry}
\usepackage[utf8]{inputenc}
\usepackage[T1]{fontenc}
\usepackage{lmodern}
\usepackage{amsmath,amssymb,amsthm,mathtools,enumitem,graphicx,booktabs,xcolor}
\usepackage[colorlinks=true,linkcolor=blue!50!black,citecolor=blue!50!black,urlcolor=blue!50!black]{hyperref}

\newtheorem{theorem}{Theorem}[section]
\newtheorem{proposition}[theorem]{Proposition}
\newtheorem{lemma}[theorem]{Lemma}
\newtheorem{corollary}[theorem]{Corollary}
\theoremstyle{definition}

\newtheorem{remark}[theorem]{Remark}
\numberwithin{equation}{section}

\newcommand{\E}{\mathbb{E}(\kappa,\tau)}
\newcommand{\M}{\mathbb{M}^2(\kappa)}
\newcommand{\R}{\mathbb{R}}
\newcommand{\Sp}{\mathbb{S}}
\newcommand{\Hy}{\mathbb{H}}
\newcommand{\la}{\langle}
\newcommand{\ra}{\rangle}
\newcommand{\nb}{\overline{\nabla}}
\newcommand{\ct}{\operatorname{ct}_\kappa}
\newcommand{\Nil}{\mathrm{Nil}_3}
\newcommand{\PSL}{\widetilde{\mathrm{PSL}}_2(\R)}
\newcommand{\rk}{\varrho_\kappa}
\newcommand{\ro}{\varrho_0}
\newcommand{\Fl}{\mathrm{Fl}}

\title[Mean curvature flow solitons in $\E$]{Mean curvature flow solitons with a one-parameter symmetry in the homogeneous spaces $\E$}

\author{Hiuri Reis}
\address{Instituto de Matem\'atica e Estat\'istica, Universidade Federal de Goi\'as, Campus Samambaia, Caixa Postal 131, 74001-970 Goi\^ania, GO, Brazil}
\email{hiuri\_ reis@ufg.br}


\begin{document}

\begin{abstract}
We study solitons of the mean curvature flow in the homogeneous three-manifolds $\E$, that is, surfaces with $H=\la X,N\ra$ for a Killing field $X$. With $\kappa$ and $\tau$ as parameters, we classify the complete non-minimal solitons that are invariant under a one-parameter group of isometries commuting with the vertical flow. We first show that the soliton field may be taken vertical, except for homogeneous surfaces and for one family of parabolic groups when $\kappa<0$. Apart from the vertical cylinders, which correspond to the solitons of the curve shortening flow of the base, the problem then reduces to one planar system in which $\tau$ and the pitch of the group enter through a single coefficient. For $\kappa>0$ the rotational and helicoidal solitons are asymptotic to the minimal Clifford-type tube, spiralling if and only if the speed is below an explicit threshold; for $\kappa\le0$ they form a one-parameter family whose ends have an explicit limit angle. For $\kappa<0$ we also classify the solitons invariant under parabolic and hyperbolic groups, which include entire graphs and surfaces asymptotic to a minimal vertical plane. In the parabolic case of pitch zero the mean curvature flow of the invariant surfaces reduces to the curve shortening flow of a flat plane, which gives the stability of these solitons under perturbations with the same symmetry; for $\kappa<0$ we also prove the asymptotic stability, in the same sense, of the entire graphs of the parabolic and hyperbolic classes. As a consequence, a soliton with such a symmetry and non-zero constant mean curvature is a horocylinder or a parabolic helicoid.
\end{abstract}

\maketitle

\section{Introduction}

A family of immersed surfaces $F_t:\Sigma\to M^3$ in a Riemannian three-manifold moves by the mean curvature flow if $\partial_tF_t=\vec H$, where $\vec H=HN$ is the mean curvature vector. The solutions that move by a one-parameter group of isometries of the ambient space are the analogue, in a general Riemannian manifold, of the translating and rotating solitons of Euclidean space. By Hungerb\"uhler and Smoczyk \cite{HS}, a surface $\Sigma$ generates such a solution, for the group generated by a Killing field $X$, if and only if
\begin{equation}\label{eq:soliton}
H=\la X,N\ra\qquad\text{on }\Sigma .
\end{equation}
We call a surface satisfying \eqref{eq:soliton} a \emph{soliton with respect to $X$}. A soliton is minimal exactly when $X$ is tangent to it, and then the flow does not move it.

In $\R^3$ the basic examples are the solitons with a one-parameter symmetry: the grim reaper cylinder, the bowl and the translating catenoids \cite{CSS}, and the helicoidal surfaces that rotate and translate \cite{Ha2}. In the last years the same question has been studied in other homogeneous three-manifolds, one space at a time. In the Heisenberg group $\Nil$, Pipoli \cite{Pi} classified the invariant vertical translators, and Bueno \cite{Bu-Nil} the invariant $\lambda$-translators. In $\Hy^2\times\R$, Bueno \cite{Bu18} constructed the rotational vertical translators, Lira and Mart\'in \cite{LMa} extended the theory to products $M\times\R$, Bueno and L\'opez \cite{BL-grim} classified the translators invariant under the three types of translations of the space, and de Lima, Ramos and dos Santos \cite{LRS-H2R} found helicoidal solitons that rotate and translate. L\'opez and Munteanu studied $\Sp^2\times\R$ \cite{LM-S2R} (see also \cite{Bu-S2R} for $\lambda$-translators) and $\mathrm{SL}(2,\R)$, where the surfaces considered are invariant under the subgroups of the Iwasawa decomposition \cite{LM-SL2}. Solitons of the round sphere along the Hopf field were studied in \cite{MMRS}, and in \cite{RCS} the solitons of the Berger spheres were classified in two classes: Hopf tubes, and surfaces invariant under rotations about a Hopf fibre. Outside the spaces considered here we mention $\Hy^3$ \cite{LRS-H3,BL}, the group $\mathrm{Sol}_3$ \cite{Pi-Sol} and the two-dimensional subgroups of three-dimensional Lie groups \cite{AOS}.

All the spaces above, except $\Hy^3$ and $\mathrm{Sol}_3$, belong to the two-parameter family $\E$ of simply connected homogeneous three-manifolds that fibre over the space form $\M$ of curvature $\kappa$, with geodesic fibres and bundle curvature $\tau$ (Table~\ref{tab:spaces}). These are the homogeneous three-manifolds whose isometry group has dimension four, the largest possible after the space forms, and they include five of the eight Thurston geometries \cite{Sc}. Since the work of Abresch and Rosenberg \cite{AR} and Daniel \cite{Da} they are the standard setting for the theory of minimal and constant mean curvature surfaces beyond space forms; see for instance \cite{DH}. The two parameters play different roles: $\kappa$ is the curvature of the base, and $\tau$ measures the twisting of the fibration, so that varying $\tau$ interpolates between a product and a twisted bundle. By comparison with this elliptic theory, the mean curvature flow in $\E$ is at an early stage. Besides the works on solitons quoted above, Pipoli \cite{Pi-sub} gave a condition for the flow to commute with a Riemannian submersion, Lira and Wanderley \cite{LW} studied the evolution of Killing graphs, and the sub-Riemannian flow of graphs on step two groups was treated in \cite{CCM}.

\begin{table}[htbp]
\centering
\begin{tabular}{lccc}
\toprule
 & $\tau=0$ & $\tau\ne0$ & base $\M$\\
\midrule
$\kappa>0$ & $\Sp^2(\kappa)\times\R$ & Berger spheres (round $\Sp^3$ if $\kappa=4\tau^2$) & $\Sp^2(\kappa)$\\
$\kappa=0$ & $\R^3$ & $\Nil$ & $\R^2$\\
$\kappa<0$ & $\Hy^2(\kappa)\times\R$ & $\PSL$ & $\Hy^2(\kappa)$\\
\bottomrule
\end{tabular}
\caption{The spaces $\E$.}\label{tab:spaces}
\end{table}

Each of the works above fixes one space, one normalisation of the metric and of the Killing field, and one or a few symmetry groups. Some works treat families of ambient spaces, such as the products $M\times\R$ in \cite{LMa} or the total spaces of Riemannian submersions in \cite{Pi-sub,ALO}, but to our knowledge there is no classification in which $\kappa$ and $\tau$ are parameters, and it is not known which other solitons with a one-parameter symmetry exist; the space $\PSL$ is the least explored. The purpose of this paper is to answer this question in the whole family: we classify the complete solitons of $\E$ that are invariant under a one-parameter group of isometries, when the group and the soliton field are generated by Killing fields that commute with the vertical flow, and we describe the surfaces in each class in a way that makes the role of $\kappa$ and $\tau$ explicit.

\subsection{The setting and the classification}
Let $\pi:\E\to\M$ be the Riemannian submersion and $\xi$ the unit vertical Killing field. Throughout, $\mathfrak k$ denotes the four-dimensional Lie algebra of the Killing fields that commute with $\xi$. It consists of all the Killing fields when $\kappa\neq4\tau^2$, and $\pi_*:\mathfrak k\to\mathfrak{iso}(\M)$ is onto with kernel $\R\xi$. We use $H=k_1+k_2$, the trace of the second fundamental form.

A one-parameter group generated by $Y\in\mathfrak k$ is \emph{vertical} if $Y\in\R\xi$. Otherwise we name it after the Killing field $\pi_*Y$ of the base: \emph{elliptic} if $\pi_*Y$ is a rotation, of \emph{translation type} if $\kappa=0$ and $\pi_*Y$ is a translation, and \emph{parabolic} or \emph{hyperbolic} if $\kappa<0$ and $\pi_*Y$ is of that type. Up to isometries and constant factors (Lemma~\ref{lem:types}), there are coordinates $(\varrho,\theta,z)$ in which
\begin{equation}\label{eq:intromodel}
g=d\varrho^2+f(\varrho)^2\,d\theta^2+\big(dz-\tau\,M(\varrho)\,d\theta\big)^2,\qquad \xi=\partial_z,\qquad Y=\partial_\theta+a\,\xi ,
\end{equation}
where the pair $(f,M)$, with $f''=-\kappa f$ and $M'=2f$, depends on the type:
\begin{equation}\label{eq:fMtable}
\begin{array}{llll}
\text{elliptic:} & f=\dfrac{\sin(\sqrt\kappa\,\varrho)}{\sqrt\kappa}, & M=\dfrac2\kappa\big(1-\cos(\sqrt\kappa\,\varrho)\big), & \varrho\in(0,\rk);\\[8pt]
\text{translation }(\kappa=0): & f=1, & M=2\varrho, & \varrho\in\R;\\[4pt]
\text{parabolic }(\kappa=-k^2): & f=e^{k\varrho}, & M=\tfrac2k\,e^{k\varrho}, & \varrho\in\R;\\[4pt]
\text{hyperbolic }(\kappa=-k^2): & f=\cosh k\varrho, & M=\tfrac2k\sinh k\varrho, & \varrho\in\R .
\end{array}
\end{equation}
In the elliptic case the formulas are understood in the usual way when $\kappa\le0$, $\varrho$ is the distance, measured in the base, to the fibre $F_0=\{\varrho=0\}$, the \emph{axis} of the rotations, and $\rk=\pi/\sqrt\kappa$ if $\kappa>0$, $\rk=\infty$ otherwise. In the parabolic and hyperbolic cases $(\varrho,\theta)$ are horocyclic and Fermi coordinates of $\Hy^2(\kappa)$. The number $a$ is the \emph{pitch}: the $Y$-invariant surfaces are rotational for $a=0$ and helicoidal for $a\neq0$ in the elliptic class, and in general they are invariant under a screw motion when $a\ne0$. In the parabolic class the pitch zero is characterised by the fact that $Y$ becomes horizontal at the fixed point of $\pi_*Y$ at infinity.

For a curve $\gamma\subset\M$, the surface $\pi^{-1}(\gamma)$ is the \emph{vertical cylinder} over $\gamma$: a Hopf tube in a Berger sphere, the product $\gamma\times\R$ when $\tau=0$. A curve $\gamma$ of $\M$ is a soliton of the curve shortening flow with respect to a Killing field $V$ of $\M$ if its geodesic curvature satisfies $k_g=\la V,n\ra$. Our main result is the following.

\begin{theorem}[Classification]\label{thm:class}
Let $(\kappa,\tau)\ne(0,0)$, and let $\Sigma$ be a complete connected surface of $\E$ which is not minimal, is invariant under the one-parameter group generated by a non-zero field $Y\in\mathfrak k$, and is a soliton of the mean curvature flow with respect to a field $X\in\mathfrak k$. Then, up to an isometry of $\E$, $\Sigma$ is one of the following surfaces.
\begin{enumerate}[label=\textup{(\arabic*)}]
\item \emph{Vertical cylinders.} $\Sigma=\pi^{-1}(\gamma)$, where $\gamma$ is a soliton of the curve shortening flow of $\M$ with respect to $\pi_*X$. This is the case if $Y$ is vertical, and it includes the cylinders over curves of constant curvature, which are invariant under a two-dimensional group.
\item \emph{Homogeneous graphs.} $\kappa<0$ and $\Sigma$ is one of the entire graphs $\Pi_m$, $m\ne0$, of Proposition~\ref{prop:homog}, an orbit of a two-dimensional group.
\end{enumerate}
In the remaining cases $X\equiv\mu\,\xi$ modulo $Y$ for some $\mu\neq0$, except in the first alternative of \textup{(5)}.
\begin{enumerate}[label=\textup{(\arabic*)},resume]
\item \emph{Elliptic class.} $\Sigma$ is rotational (pitch $a=0$) or helicoidal ($a\ne0$) about a fibre $F_0$.
If $\kappa>0$, $\Sigma$ belongs to a one-parameter family $\{\Sigma_{\varrho_*}\}_{\varrho_*\in[0,\rk]}$; both ends of each of these surfaces are asymptotic to the minimal tube $T_0$ over the equator of $\Sp^2(\kappa)$ relative to $F_0$, and they cross $T_0$ infinitely many times if and only if $|\mu|<\mu_*=2\sqrt{\kappa+(\kappa a-2\tau)^2}$ (Theorem~\ref{thm:pos}; the congruences in the family are given in Proposition~\ref{prop:congpos}).
If $\kappa\le0$, $\Sigma$ belongs to a one-parameter family $\{\Sigma_d\}_{d\ge0}$ of pairwise non-congruent surfaces, where $d$ is the distance to $F_0$: $\Sigma_0$ meets $F_0$, and is an entire vertical graph if $a=0$, and $\Sigma_d$, $d>0$, has two ends; along every end the angle of the profile converges to $\sigma_\infty$, where $\tan\sigma_\infty=|\mu|/\sqrt{4\tau^2-\kappa}$ if $\kappa<0$ and $\tan\sigma_\infty=|\mu|/|\tau|$ if $\kappa=0$ (Theorem~\ref{thm:neg}).
\item \emph{Translation class.} $\kappa=0$ and $\Sigma$ is one of the surfaces $\Sigma_c$, $c\ge0$, of Proposition~\ref{thm:trans}: a graph over a slab of width $|\tau|^{-1}\cosh(2\tau c)\sinh(\pi|\tau|/|\mu|)$, asymptotic to two minimal vertical planes.
\item \emph{Parabolic class.} $\kappa=-k^2<0$. If the pitch is zero, the orbit space of $Y$ is a flat plane, $X$ belongs to the normaliser of $Y$, and $\Sigma$ is the surface over a grim reaper of that plane; it exists and is unique up to congruence for each $X$ whose velocity $V$ in Theorem~\ref{thm:par0} is not zero. If the pitch is not zero, $\Sigma$ is the entire graph $\mathfrak B$ over $\Hy^2(\kappa)$, whose profile has slope $|\mu|/(2k)$ towards the fixed point of $\pi_*Y$ and $|\mu|/k$ at the other end, or one of the surfaces $W_d$, $d\in\R$, which have two ends (Theorem~\ref{thm:parscrew}).
\item \emph{Hyperbolic class.} $\kappa=-k^2<0$. Let $\mathcal A$ be the minimal vertical plane over the axis of $\pi_*Y$. Then $\Sigma$ is an entire graph $G_\eta$, $\eta\in(-\frac\pi2,\frac\pi2)$, over $\Hy^2(\kappa)$, whose height is $|\mu|/k$ times the distance to $\mathcal A$ up to a bounded term; or a surface $W_d$, $d\ne0$, with two ends, on one side of $\mathcal A$; or one of the four separatrix surfaces $S^{\downarrow}_{\pm}$, $S^{\uparrow}_{\pm}$, graphs over a half-space bounded by $\mathcal A$ that are asymptotic to $\mathcal A$ at explicit exponential rates (Theorem~\ref{thm:hyp}).
\end{enumerate}
Conversely, all these surfaces are solitons. The surfaces of \textup{(2)}, \textup{(4)}, \textup{(5)} and \textup{(6)}, and the rotational surfaces of \textup{(3)} for $\kappa\le0$, are properly embedded.
\end{theorem}

The theorem leaves aside the minimal surfaces with a one-parameter symmetry, on which the soliton equation only says that $X$ is tangent, and the Killing fields that do not commute with $\xi$, which exist only in the round spheres. 

Part of Theorem~\ref{thm:class} unifies results that were known in particular spaces; they are listed in Table~\ref{tab:summary} and compared with ours in Remark~\ref{rem:known}. Here all the surfaces are obtained from one system, with $\kappa$, $\tau$ and the pitch as parameters. To our knowledge the following solitons are new: the helicoidal solitons of the Berger spheres and of $\Sp^2(\kappa)\times\R$; the whole elliptic class of $\PSL$; the parabolic and hyperbolic classes for $\tau\neq0$ or non-zero pitch, in particular the entire graph $\mathfrak B$ and the solitons asymptotic to a minimal vertical plane. It is also new that the surfaces $\Pi_m$ of (2), which are the parabolic helicoids of Dom\'inguez-V\'azquez and Manzano \cite{DVM}, are solitons, and for which fields.

The preprint \cite{RCS} treats the Berger spheres $\mathbb E(4,\tau)$, and there only the Hopf tubes and the rotational surfaces ($a=0$). Four statements of the present paper specialise to results of \cite{RCS}: Proposition~\ref{thm:compact} (\cite[Theorem~A]{RCS}), Corollary~\ref{cor:cyl}(a) for $\kappa=4$ (\cite[Theorem~B]{RCS}), the system \eqref{eq:S} with its monotone quantity for $\kappa=4$ and $a=0$ (\cite[Proposition~5.3]{RCS}), and Theorem~\ref{thm:pos} for $\kappa=4$ and $a=0$ (\cite[Theorem~C]{RCS}). The proofs given here do not rely on \cite{RCS}, and everything else is new with respect to it.

Two statements do not depend on a particular class. The first is that Theorem~\ref{thm:class} is a classification and not a list of examples: Proposition~\ref{prop:normaliser} determines, for a given symmetry field $Y$, all the Killing fields $X$ that admit $Y$-invariant solitons, by studying the Lie algebra of the Killing fields tangent to the surface. The second is the rigidity of constant mean curvature (Theorem~\ref{thm:cmcintro}). In the exceptional parabolic case of pitch zero, the orbit space of $Y$ is a flat plane, for every $\tau$, and the soliton equation with respect to any field of the normaliser of $Y$ is the translator equation of the curve shortening flow of that plane (Theorem~\ref{thm:par0}); this explains the explicit formulas found in \cite{BL-grim,LM-SL2}.

\subsection{The method: one reduced system}
The proof of Theorem~\ref{thm:class} rests on the following statement, which reduces all the classes that are not vertical to the same planar system. Parts (ii) and (iii) are an explicit and uniform form, for the spaces $\E$, of the classical reduction of equivariant geometry \cite{HL,BdCH}, which was used for minimal and constant mean curvature surfaces of homogeneous three-manifolds in \cite{CPR,FMP,MO,On,Pe,To}; part (i) is Proposition~\ref{prop:normaliser}.

\begin{theorem}[Reduction]\label{thm:red}
Let $(\kappa,\tau)\neq(0,0)$, let $Y\in\mathfrak k$ with $\pi_*Y\neq0$, and let $\Sigma$ be a connected $Y$-invariant soliton with respect to $X\in\mathfrak k$ which is not an open subset of an orbit of a group of isometries of dimension at least two.
\begin{enumerate}[label=\textup{(\roman*)}]
\item Either $X\equiv\mu\,\xi$ modulo $Y$ for a number $\mu$, the \emph{speed}, or $\kappa<0$, $Y$ is parabolic of pitch zero and $\pi_*X$ is a hyperbolic field that normalises $\pi_*Y$.
\item In the coordinates \eqref{eq:intromodel}, the surface is determined by a profile curve in the orbit space of $Y$ (locally, see Remark~\ref{rem:local}), which carries the metric $d\varrho^2+q(\varrho)^2d\zeta^2$, $\zeta=z-a\theta$, with
\begin{equation}\label{eq:q}
q(\varrho)=\frac{f}{\sqrt{f^2+(a-\tau M)^2}},\qquad q\,|Y|=f .
\end{equation}
If the profile is parametrised by arc length and $\sigma$ is its angle with $\partial_\varrho$, then
\[
H=\sigma'+\frac{f'(\varrho)}{f(\varrho)}\sin\sigma,\qquad \la\xi,N\ra=q(\varrho)\cos\sigma ,
\]
and $\Sigma$ is a soliton with respect to $X\equiv\mu\,\xi$ if and only if
\begin{equation}\label{eq:S}
\varrho'=\cos\sigma,\qquad \sigma'=\mu\,q(\varrho)\cos\sigma-\frac{f'(\varrho)}{f(\varrho)}\sin\sigma .
\end{equation}
\item Along every solution of \eqref{eq:S},
\begin{equation}\label{eq:Phi}
\Phi=f(\varrho)\sin\sigma\qquad\text{satisfies}\qquad \mu\,\Phi'=\mu^2\,f\,q\cos^2\sigma=|Y|\,H^2\ \ge0 .
\end{equation}
\end{enumerate}
\end{theorem}

Thus vertical translators, rotators and their combinations are governed by the single number $\mu$: if $Y=\partial_\theta+a\,\xi$ and $X=p\,\xi+b\,\partial_\theta$, then $X\equiv\mu\,\xi$ modulo $Y$ with $\mu=p-ab$. The mean curvature, as a function of the profile, sees neither $\tau$ nor the pitch; both enter \eqref{eq:S} only through the coefficient $q$ of the forcing term, because the length of the orbits of $Y$ measured in the orbit space is $f$, the length of the orbits of $\pi_*Y$ in the base. The monotone quantity $\Phi$ is the flux of the tangential part of $X$ across the orbits of $Y$; it excludes closed and periodic profiles in every class and organises the phase portraits. For the Berger spheres $\mathbb E(4,\tau)$ and $a=0$, \eqref{eq:S} is the system of \cite[Proposition~5.3]{RCS} and $\Phi$ is the weighted momentum used there. A reduction of the soliton equation to an ordinary differential equation by means of Riemannian submersions was given by Artacho, Lawn and Ortega \cite{ALO} for a Killing field without zeros whose orthogonal distribution is integrable; when $\tau\ne0$ the horizontal distribution of $\E$ is not integrable, and the reduction above is by the orbits of the symmetry field $Y$ rather than of the soliton field.

\subsection{Summary of the classes}
Table~\ref{tab:summary} lists the classes of Theorem~\ref{thm:class}, the behaviour of their ends and the cases that were known; the precise statements are in the sections indicated. In the table $\mu>0$, and $k=\sqrt{-\kappa}$ when $\kappa<0$.

\begin{table}[htbp]
\centering\small
\renewcommand{\arraystretch}{1.3}
\begin{tabular}{@{}p{2.5cm}p{3.5cm}p{4.8cm}p{3.8cm}@{}}
\toprule
class & complete non-minimal solitons & ends & known cases\\
\midrule
vertical cylinders (Section~\ref{sec:cyl}) & $\pi^{-1}(\gamma)$, $\gamma$ a soliton of the curve shortening flow of $\M$ & those of $\gamma$ & \cite{dRT,Ha,dST}; $\Nil$ \cite{Pi}; $\kappa=4$ \cite{RCS}\\
elliptic, $\kappa>0$ (Section~\ref{sec:pos}) & $\Sigma_{\varrho_*}$, $\varrho_*\in[0,\rk]$ & asymptotic to $T_0$; they cross $T_0$ infinitely often iff $\mu<\mu_*$ & $\kappa=4$, $a=0$ \cite{RCS}; $\tau=0$, $a=0$ \cite{LM-S2R}\\
elliptic, $\kappa\le0$ (Section~\ref{sec:neg}) & $\Sigma_d$, $d\ge0$ & angle $\to\sigma_\infty$; height $\sim(\mu/k)\,\varrho$ if $\kappa<0$, $\sim\mu\varrho^2/2$ if $\kappa=0$ & $\Nil$ \cite{Pi}; $\Hy^2\times\R$ \cite{Bu18,LRS-H2R}\\
translation, $\kappa=0$ (Section~\ref{sec:trans}) & $\Sigma_c$, $c\ge0$ & asymptotic to two minimal vertical planes & \cite{Pi}\\
parabolic, pitch $0$ (Section~\ref{sec:parhyp}) & surfaces over the grim reapers of a flat plane; homogeneous: $\Pi_m$, horocylinders & between two surfaces $\Pi_m$, or two horocylinders & $\tau=0$ \cite{BL-grim} and $\mathbb E(-4,1)$ \cite{LM-SL2}, for some $X$; $\Pi_m$ \cite{DVM}\\
parabolic, pitch $\ne0$ (Section~\ref{sec:parscrew}) & $\mathfrak B$; $W_d$, $d\in\R$ & slope $\mu/k$; slope $\mu/(2k)$ for $\mathfrak B$ towards the fixed point of $\pi_*Y$ & $\tau=0$: the surfaces $W_d$ \cite{BL-grim}\\
hyperbolic (Section~\ref{sec:hyp}) & $G_\eta$; $W_d$, $d\ne0$; $S^{\downarrow}_{\pm}$, $S^{\uparrow}_{\pm}$ & height $\sim(\mu/k)\operatorname{dist}(\cdot,\mathcal A)$; the separatrices are asymptotic to $\mathcal A$ & $\tau=0$, $a=0$ \cite{BL-grim}\\
\bottomrule
\end{tabular}
\caption{The classes of Theorem~\ref{thm:class}.}\label{tab:summary}
\end{table}

Three features of this list deserve a comment. First, the role of the bundle curvature. For the vertical cylinders neither $\tau$ nor the vertical component of $X$ plays a role, and the mean curvature flow of a vertical cylinder is the lift of the curve shortening flow of its base curve \cite{Pi-sub}; in particular an embedded cylinder over a closed curve collapses onto a fibre at an explicit time, except when $\kappa>0$ and the curve bisects the area of $\Sp^2(\kappa)$ (Corollary~\ref{cor:flow}). In the elliptic class with $\kappa\le0$, the bundle curvature changes the limit angle and the limit of the mean curvature, but not the leading growth of the height, which is that of the product space with the same base. In $\Nil$ the behaviour of the two ends of $\Sigma_d$ changes at the resonance $\mu=|\tau|$ (Proposition~\ref{prop:asym}), in agreement with \cite{Pi}. Second, for $\kappa>0$ the threshold $\mu_*$ is smallest, $\mu_*=2\sqrt\kappa$, for the \emph{balanced} pitch $a=2\tau/\kappa$, which is also the only pitch for which the family $\Sigma_{\varrho_*}$ has a symmetry exchanging the two fibres fixed by the rotations when $\tau\ne0$ (Proposition~\ref{prop:congpos}). Third, the graphs $G_\eta$ are the analogues, for the hyperbolic translations, of the grim reaper cylinders, whereas the separatrix solitons have no Euclidean counterpart.

\subsection{Constant mean curvature and further results}
A soliton with a one-parameter symmetry cannot have non-zero constant mean curvature unless it is homogeneous.

\begin{theorem}[Constant mean curvature]\label{thm:cmcintro}
Let $\Sigma$ be a connected soliton of $\E$ with respect to a field of $\mathfrak k$, with non-zero constant mean curvature, invariant under the one-parameter group generated by a non-zero field of $\mathfrak k$. Then $\kappa<0$ and $\Sigma$ is an open subset of a horocylinder, with $H^2=-\kappa$, or of a surface $\Pi_m$, $m\neq0$, with $H^2<-\kappa$. Conversely, every horocylinder and every $\Pi_m$ is a soliton, and in $\Pi_m$ the mean curvature takes every value of $(-\sqrt{-\kappa},\sqrt{-\kappa})$.
\end{theorem}

In the normalisation $H/2$, these are exactly the values up to the critical mean curvature $\sqrt{-\kappa}/2$ of $\E$. The Killing fields of the horocylinders are given in Theorem~\ref{thm:cmc}(a), and by \cite{DVM} the surfaces of the theorem are homogeneous.

We also describe the mean curvature flow of the invariant surfaces (Section~\ref{sec:stab}). In the parabolic class of pitch zero it reduces to the curve shortening flow of a flat plane, and the known stability theorems for lines and grim reapers give the stability of the solitons of that class under perturbations with the same symmetry (Theorem~\ref{thm:stab}); when $\kappa<0$, the entire graphs $\mathfrak B$, $G_\eta$ and the bowls are asymptotically stable under perturbations with the same symmetry that tend to a constant at the ends from which the perturbations are transported (Theorem~\ref{thm:asstab}); for $\mathfrak B$ and $G_\eta$ the flow of the perturbed surfaces exists for all time (Proposition~\ref{prop:exist}), and for the bowls its existence is assumed. Finally we prove some results that do not depend on symmetry or that relate the different spaces. Compact solitons are minimal, a standard fact, and there are none when $\kappa\le0$ (Proposition~\ref{thm:compact}). Up to homothety the solitons depend only on $\kappa/\tau^2$, $\mu/|\tau|$ and $a\tau$; they depend continuously on the parameters on compact sets; and in the sub-Riemannian limit of the Heisenberg group the bowls converge to the paraboloid $\tilde z=\frac v2\varrho^2$ (Propositions~\ref{prop:scaling} and~\ref{prop:subriem}, Remark~\ref{prop:cont}). The figures illustrate the theorems; they were produced by numerical integration of the reduced systems, and no result depends on numerical computations.

\subsection{Organisation}
Section~\ref{sec:prelim} describes the spaces and the adapted coordinates. Section~\ref{sec:compact} contains the flux identity and the determination of the soliton field, Section~\ref{sec:cyl} the vertical cylinders, and Section~\ref{sec:red} the reduced system. The classes are studied in Sections~\ref{sec:axis}--\ref{sec:hyp}, the flow of the invariant surfaces and their stability in Section~\ref{sec:stab}, and constant mean curvature in Section~\ref{sec:cmc}. Section~\ref{sec:other} proves Theorem~\ref{thm:class} and compares it with the known cases, Section~\ref{sec:limits} studies homotheties and limits, and Appendix~\ref{sec:special} describes the models used in the figures.

\section{Preliminaries}\label{sec:prelim}

\subsection{The spaces and the Cartan model}
Let $\kappa,\tau\in\R$ and let
\begin{equation}\label{eq:sm}
s(\varrho)=\frac{\sin(\sqrt\kappa\,\varrho)}{\sqrt\kappa},\qquad m(\varrho)=\frac2\kappa\big(1-\cos(\sqrt\kappa\,\varrho)\big),\qquad \ct(\varrho)=\frac{s'(\varrho)}{s(\varrho)} ,
\end{equation}
with the usual interpretation when $\kappa\le0$; this is the pair $(f,M)$ of the elliptic case in \eqref{eq:fMtable}. These functions satisfy
\begin{equation}\label{eq:ids}
s''=-\kappa s,\qquad s'^2+\kappa s^2=1,\qquad m'=2s,\qquad s'=1-\tfrac\kappa2m,\qquad s^2=m\big(1-\tfrac\kappa4m\big).
\end{equation}
On $(0,\rk)\times\R/2\pi\mathbb Z\times\R$, with coordinates $(\varrho,\theta,z)$, consider the metric
\begin{equation}\label{eq:metric}
g=d\varrho^2+s(\varrho)^2\,d\theta^2+\big(dz-\tau\,m(\varrho)\,d\theta\big)^2 .
\end{equation}
This is the Cartan model of $\E$ \cite{Da}, $\lambda^2(dx^2+dy^2)+\big(dz+\tau\lambda(y\,dx-x\,dy)\big)^2$ with $\lambda=(1+\frac\kappa4(x^2+y^2))^{-1}$, written in the coordinates $x+iy=re^{i\theta}$, $d\varrho=\lambda\,dr$; indeed $\lambda r=s(\varrho)$ and $\lambda r^2=m(\varrho)$. Here $(\varrho,\theta)$ are geodesic polar coordinates of $\M$ and $\xi=\partial_z$ (see Lemma~\ref{lem:unified}). The model covers $\E$ minus the fibre $F_0=\{\varrho=0\}$ when $\kappa\le0$; when $\kappa>0$ it is a Riemannian covering of the complement of the two fibres $F_0$ and $F_\kappa=\{\varrho=\rk\}$ (in a Berger sphere the fibres are circles). All our computations are local or concern the invariant quantities $\varrho$ and $\sigma$, so this causes no ambiguity.

The flow of the Killing field $\partial_\theta$ consists of the rotations about $F_0$, which it fixes pointwise.

We recall from \cite{Da} that the isometry group of $\E$ has dimension four if $\kappa\neq4\tau^2$, that every isometry of $\M$ in the identity component lifts to $\E$, and that the lift is unique up to vertical translations. Hence the algebra $\mathfrak k$ of Killing fields commuting with $\xi$ has dimension four in all cases, every $X\in\mathfrak k$ is projectable, and $\pi_*:\mathfrak k\to\mathfrak{iso}(\M)$ is onto with kernel $\R\xi$. The centraliser in $\mathfrak k$ of $Y=\partial_\theta+a\xi$ is $\mathrm{span}\{\xi,\partial_\theta\}$, because the centraliser of a rotation in $\mathfrak{iso}(\M)$ is one-dimensional.

\subsection{Conventions}
For an oriented surface $\Sigma\subset\E$ with unit normal $N$ we set $h(U,V)=\la\nb_UV,N\ra$ and $H=\operatorname{tr}h$, so that $\vec H=HN$. If $\Fl^X_t$ is the flow of a Killing field $X$ and $H=\la X,N\ra$, then $\Fl^X_t(\Sigma)$ is, up to tangential reparametrisation, a solution of the mean curvature flow \cite{HS}. Adding to $X$ a Killing field tangent to $\Sigma$ changes neither \eqref{eq:soliton} nor the family $\Fl^X_t(\Sigma)$.

\subsection{One-parameter groups and adapted coordinates}\label{sec:models}
Let $J\subset\R$ be an interval and let $f>0$ and $M$ be functions on $J$ with
\begin{equation}\label{eq:fM}
f''=-\kappa f,\qquad M'=2f .
\end{equation}
On $J\times\R\times\R$, with coordinates $(\varrho,\theta,z)$, consider the metric
\begin{equation}\label{eq:unified}
g=d\varrho^2+f(\varrho)^2\,d\theta^2+\big(dz-\tau\,M(\varrho)\,d\theta\big)^2 .
\end{equation}

\begin{lemma}[Adapted models]\label{lem:unified}
The metric \eqref{eq:unified} is locally isometric to $\E$. The fields $\partial_\theta$ and $\xi=\partial_z$ are commuting Killing fields of $\mathfrak k$, $\xi$ is the unit vertical field, and $\partial_\theta$ projects to the Killing field $\partial_\theta$ of the base $d\varrho^2+f^2d\theta^2$. The four choices \eqref{eq:fMtable}, with $J=(0,\rk)$ in the elliptic case and $J=\R$ in the other three, give the four types of Killing fields of $\M$.
The elliptic model is \eqref{eq:metric}, with $\theta$ taken modulo $2\pi$. In the other three cases $(\varrho,\theta)$ are global coordinates of $\M$ (Cartesian, horocyclic and Fermi coordinates, respectively) and \eqref{eq:unified} is a global model of $\E$.
\end{lemma}

\begin{proof}
The base metric $d\varrho^2+f^2d\theta^2$ has curvature $-f''/f=\kappa$. The projection $(\varrho,\theta,z)\mapsto(\varrho,\theta)$ is a Riemannian submersion, $\partial_z$ is a unit Killing field tangent to the fibres, and $d(dz-\tau M\,d\theta)=-2\tau f\,d\varrho\wedge d\theta$ is $-2\tau$ times the area form of the base, so the bundle curvature is $\tau$. By \cite{Da} these properties characterise $\E$ locally. The coefficients do not depend on $\theta$, so $\partial_\theta$ is Killing, and it commutes with $\partial_z$. In the last three cases the base coordinates are global, so \eqref{eq:unified} is complete and simply connected, hence isometric to $\E$.
\end{proof}

In all the models, $\partial_\varrho$ is a unit field orthogonal to $\partial_\theta$ and $\xi$, and
\begin{equation}\label{eq:productsgen}
\la\partial_\theta,\partial_\theta\ra=f^2+\tau^2M^2,\qquad \la\partial_\theta,\xi\ra=-\tau M,\qquad \la\xi,\xi\ra=1 .
\end{equation}
The function $M$ is determined by \eqref{eq:fM} up to an additive constant. Replacing $M$ by $M+c_0$ amounts to the change of coordinate $z\mapsto z+\tau c_0\theta$, which replaces $\partial_\theta$ by $\partial_\theta-\tau c_0\,\xi$: the lift of a Killing field of the base is defined up to a multiple of $\xi$, and only the combination $a-\tau M$ in $\la\partial_\theta+a\xi,\xi\ra$ has an invariant meaning. With the choices \eqref{eq:fMtable}, we call $a$ the \emph{pitch} of $Y=\partial_\theta+a\,\xi$, and we say that $Y$, the group that it generates and the surfaces invariant under this group are of elliptic, translation, parabolic or hyperbolic type. Throughout the paper, the arc length of a profile curve is denoted by $t$.

\begin{lemma}[Normal form of the group]\label{lem:types}
Let $Y\in\mathfrak k$, $Y\ne0$. After an isometry of $\E$ and multiplication by a constant, either $Y=\xi$, or $Y=\partial_\theta+a\,\xi$ in one of the four models of Lemma~\ref{lem:unified}. If $\kappa=0$, $\tau\ne0$ and $Y$ is of translation type, one can take $a=0$.
If $\kappa<0$ and $Y$ is of parabolic type, one can take $a\in\{0,1,-1\}$, and $a\in\{0,1\}$ if $\tau=0$.
\end{lemma}

\begin{proof}
If $\pi_*Y=0$, then $Y\in\R\xi$. Otherwise $\pi_*Y$ is a non-zero Killing field of $\M$, hence conjugate by an isometry of the base, up to a constant factor, to the field $\partial_\theta$ of one of the four models; the isometry lifts to $\E$ \cite{Da}, and the lift of $\partial_\theta$ is $\partial_\theta$ up to a multiple of $\xi$. For the last claim, in the translation model the map $(\varrho,\theta,z)\mapsto(\varrho-\varrho_0,\,\theta,\,z-2\tau\varrho_0\theta)$ is an isometry, because $dz-2\tau\varrho\,d\theta$ is preserved, and it sends $\partial_\theta+a\xi$ to $\partial_\theta+(a-2\tau\varrho_0)\xi$; take $\varrho_0=a/2\tau$.
In the parabolic model the maps $(\varrho,\theta,z)\mapsto(\varrho+\epsilon,e^{-k\epsilon}\theta,z)$ preserve $e^{k\varrho}d\theta$, hence are isometries; they fix $\xi$ and multiply $\partial_\theta$ by a positive constant, so $|a|$ can be normalised to $1$ when $a\ne0$, and if $\tau=0$ the isometry $\theta\mapsto-\theta$ changes the sign of $a$.
\end{proof}

\section{General properties of solitons}\label{sec:compact}

\subsection{The flux identity and compact solitons}

The first result is well known: it is stated in \cite{MMRS} for the Hopf field of the spheres and in \cite[Theorem~A]{RCS} for the Berger spheres; see also \cite{CMR} for solitons in general Riemannian manifolds. We include the short proof because the identity behind it, Lemma~\ref{lem:div}, is the origin of the monotone quantity of Theorem~\ref{thm:red}.

\begin{proposition}[Compact solitons]\label{thm:compact}
Let $\Sigma\subset\E$ be a compact immersed soliton with respect to a Killing field $X$. Then $\Sigma$ is minimal and $X$ is tangent to $\Sigma$. If $\kappa\le0$, there are no compact solitons.
\end{proposition}

\begin{lemma}\label{lem:div}
Let $X$ be a Killing field and $\Sigma$ a surface in a Riemannian three-manifold, and let $X^\top$ be the tangential part of $X$ along $\Sigma$. Then $\operatorname{div}_\Sigma X^\top=H\la X,N\ra$.
\end{lemma}

\begin{proof}
Let $\{e_1,e_2\}$ be a local orthonormal frame of $\Sigma$. Since $X$ is Killing, $\sum_i\la\nb_{e_i}X,e_i\ra=0$. Writing $X=X^\top+\varphi N$ with $\varphi=\la X,N\ra$, we have $\sum_i\la\nb_{e_i}(\varphi N),e_i\ra=\varphi\sum_i\la\nb_{e_i}N,e_i\ra=-\varphi H$. Hence $\operatorname{div}_\Sigma X^\top=\sum_i\la\nb_{e_i}X^\top,e_i\ra=\varphi H$.
\end{proof}

\begin{proof}[Proof of Proposition~\ref{thm:compact}]
On a soliton, Lemma~\ref{lem:div} gives $\operatorname{div}_\Sigma X^\top=H^2$. If $\Sigma$ is compact, the divergence theorem yields $\int_\Sigma H^2=0$, so $H\equiv0$ and $\la X,N\ra\equiv0$.

Let $\kappa\le0$. That $\E$ has no compact minimal surfaces is well known: at a point of a compact surface where the distance $\varrho$ to a fixed fibre is maximal, the surface is tangent from inside to a vertical cylinder $\{\varrho=\varrho_1\}$, whose mean curvature with respect to $-\partial_\varrho$ is $\ct(\varrho_1)>0$ by Theorem~\ref{thm:cyl}(i), and the comparison principle gives a contradiction.
\end{proof}

\subsection{The Killing field of an invariant soliton}\label{sec:normaliser}
Let $Y\in\mathfrak k$ with $\pi_*Y\ne0$. We now determine the Killing fields $X$ for which there are $Y$-invariant solitons. The next proposition contains part (i) of Theorem~\ref{thm:red}: apart from homogeneous surfaces and one exceptional situation of parabolic type, the soliton field may be taken to be a multiple of $\xi$.

\begin{proposition}[The Killing field of the soliton]\label{prop:normaliser}
Let $(\kappa,\tau)\ne(0,0)$, let $Y\in\mathfrak k$ with $\pi_*Y\ne0$, and let $\Sigma$ be a connected $Y$-invariant surface which is a soliton with respect to $X\in\mathfrak k$. Then one of the following holds.
\begin{enumerate}[label=\textup{(\alph*)}]
\item $[X,Y]=0$ and $X\in\mathrm{span}\{\xi,Y\}$. In the model in which $Y=\partial_\theta+a\xi$, writing $X=p\,\xi+b\,\partial_\theta$, we have $X\equiv\mu\,\xi$ modulo $Y$ with $\mu=p-ab$, and the surface is described by the system \eqref{eq:S}.
\item $\kappa<0$, $\pi_*Y$ is parabolic, and $[X,Y]=cY$ with $c\ne0$; then $\pi_*X$ is a hyperbolic field normalising $\pi_*Y$.
\item $\Sigma$ is an open subset of an orbit of a connected group of isometries of dimension at least two. Then $\Sigma$ is a vertical cylinder over a curve of constant curvature, or $\tau=0$ and $\Sigma$ is a slice $\M\times\{z_0\}$, or $\kappa<0$ and $\Sigma$ is an orbit of a two-dimensional group whose Lie algebra projects isomorphically onto a Borel subalgebra of $\mathfrak{iso}(\Hy^2(\kappa))$; in the last case $\Sigma$ is invariant under a group of parabolic type.
\end{enumerate}
\end{proposition}

\begin{proof}
\emph{Step 1.} The flow of $Y$ preserves $\Sigma$, its normal and its mean curvature. Hence $Y(H)=0$ and $Y\la X,N\ra=\la[Y,X],N\ra$ on $\Sigma$, and the soliton equation gives $\la[Y,X],N\ra=0$: the Killing field $W=[Y,X]\in\mathfrak k$ is tangent to $\Sigma$.

\emph{Step 2.} Let $\mathfrak h\subset\mathfrak k$ be the set of fields of $\mathfrak k$ that are tangent to $\Sigma$ along $\Sigma$. It is a Lie subalgebra containing $Y$ and $W$, and the flows of its elements preserve $\Sigma$ locally. If $\dim\mathfrak h=1$, then $[X,Y]=cY$ for some $c$. Projecting, $[\pi_*X,\pi_*Y]=c\,\pi_*Y$. If $c\ne0$, then $\mathrm{ad}(\pi_*X)$ has a non-zero real eigenvalue; this does not happen in $\mathfrak{so}(3)$ nor in the Lie algebra of the Euclidean group, where the eigenvalues of $\mathrm{ad}$ are zero or purely imaginary, and in $\mathfrak{sl}(2,\R)$ it happens exactly when $\pi_*X$ is hyperbolic and $\pi_*Y$ is a parabolic field that it normalises. This is case (b). If $c=0$, then $\pi_*X$ commutes with $\pi_*Y$, so $\pi_*X\in\R\,\pi_*Y$, except when $\pi_*Y$ is a translation of $\R^2$, where $\pi_*X$ may be any translation; but in the translation model the lifts of the translations are $\partial_\theta$ and $\partial_\varrho+2\tau \theta\,\partial_z$, whose bracket is $2\tau\xi\ne0$, so $[X,Y]=0$ forces $\pi_*X\in\R\,\pi_*Y$ also in this case. Thus $X\in\mathrm{span}\{\xi,Y\}$: this is case (a), and the system is obtained in Section~\ref{sec:red}.

\emph{Step 3.} Suppose $\dim\mathfrak h\ge2$, and let us show (c). We use two facts. First, an element $\mathcal K$ of $\mathfrak k$ that vanishes at a point $p$ is a multiple of the field $R_p\in\mathfrak k$ of the rotations about the fibre through $p$: indeed $\pi_*\mathcal K$ vanishes at $\pi(p)$, so $\pi_*\mathcal K=c\,\pi_*R_p$ for some $c$, and $\mathcal K-cR_p\in\R\xi$ vanishes at $p$. Second, the differential at $p$ of the flow of $R_p$ fixes $\xi$ and rotates the horizontal plane; hence, if $R_p\in\mathfrak h$ and $p\in\Sigma$, the plane $T_p\Sigma$ is invariant under these rotations, so it is the horizontal plane. By the first fact, for $p\in\Sigma$ the evaluation map $\mathfrak h\to T_p\Sigma$ has a kernel of dimension at most one; in particular $\dim\mathfrak h\le3$.

If $\dim\mathfrak h=3$, this kernel is one-dimensional for every $p\in\Sigma$, so $R_p\in\mathfrak h$ and $T_p\Sigma$ is horizontal for every $p\in\Sigma$. A surface that is everywhere horizontal exists only if $\tau=0$, and then, being connected, it is an open subset of a slice $\M\times\{z_0\}$, which is an orbit of the three-dimensional group of the lifts of the isometries of $\M$.

\emph{Step 4.} Let $\dim\mathfrak h=2$. If $\xi\in\mathfrak h$, then $\mathfrak h=\mathrm{span}\{\xi,Y\}$ and $\xi$ is tangent to $\Sigma$, so $\Sigma$ is an open subset of a vertical cylinder $\pi^{-1}(\gamma)$ over a connected regular curve $\gamma$ (Theorem~\ref{thm:cyl}(iii), whose proof does not use the soliton equation), and $\pi_*Y$ is tangent to $\gamma$. Near a zero of $\pi_*Y$ the orbits of $\pi_*Y$ are circles around it, so $\gamma$ contains no zero of $\pi_*Y$ and is an open subset of one orbit of $\pi_*Y$, a curve of constant curvature. Thus $\Sigma$ is an open subset of an orbit of the group generated by $\xi$ and $Y$.

If $\xi\notin\mathfrak h$, then $\pi_*$ maps $\mathfrak h$ isomorphically onto a two-dimensional subalgebra $\mathfrak b$ of $\mathfrak{iso}(\M)$. There is none in $\mathfrak{so}(3)$. For $\kappa=0$ it must be the algebra of translations, but then, by the bracket computed in Step~2, $\mathfrak h$ would contain $2\tau\xi$, which is excluded because $\tau\neq0$. Hence $\kappa<0$ and $\mathfrak b$ is a Borel subalgebra, which contains a parabolic field. The corresponding group of isometries of $\Hy^2(\kappa)$ is simply connected and acts simply transitively. Therefore the fields of $\mathfrak b$ span the tangent plane of $\Hy^2(\kappa)$ at every point, the fields of $\mathfrak h$ span a plane field $\mathcal D$ on $\E$ that is transverse to $\xi$, and the connected group $G_{\mathfrak h}$ generated by $\mathfrak h$ projects isomorphically onto that group; its orbits are the leaves of $\mathcal D$, and each of them is an entire section of $\pi$, hence a closed embedded surface. Since $T_p\Sigma=\mathcal D_p$ for every $p\in\Sigma$, the connected surface $\Sigma$ is an open subset of one of these orbits.
\end{proof}

When $\kappa\ne4\tau^2$, the list of surfaces in (c) is the classification of the homogeneous surfaces of $\E$ of Dom\'inguez-V\'azquez and Manzano \cite[Theorem~1.1]{DVM}; the orbits of the last type are the parabolic helicoids $P_{H,\kappa,\tau}$ defined there. The solitons of case (c) that are vertical cylinders are those of Theorem~\ref{thm:cmc}(a). Cases (b) and the last alternative of (c) belong to the parabolic class of pitch zero; they are treated in Theorem~\ref{thm:par0} and Proposition~\ref{prop:homog}.

\section{Vertical cylinders}\label{sec:cyl}

For a curve $\gamma\subset\M$ let $\Sigma_\gamma=\pi^{-1}(\gamma)$ be the vertical cylinder over $\gamma$. The vertical class is governed by the following transfer principle.

\begin{theorem}[Vertical cylinders]\label{thm:cyl}
Let $\gamma$ be a regular curve of $\M$ with unit normal $n$ and geodesic curvature $k_g$, let $\Sigma_\gamma=\pi^{-1}(\gamma)$, and let $N$ be the horizontal lift of $n$.
\begin{enumerate}[label=\textup{(\roman*)}]
\item In the frame $(\widetilde T,\xi)$ of $\Sigma_\gamma$, where $\widetilde T$ is the horizontal lift of the unit tangent of $\gamma$, the second fundamental form of $\Sigma_\gamma$ is $\begin{psmallmatrix}k_g&\pm\tau\\ \pm\tau&0\end{psmallmatrix}$. In particular $H=k_g\circ\pi$, and $\Sigma_\gamma$ is intrinsically flat.
\item For $X\in\mathfrak k$, the cylinder $\Sigma_\gamma$ is a soliton with respect to $X$ if and only if $\gamma$ is a soliton of the curve shortening flow in $\M$ with respect to $\pi_*X$.
\item A soliton whose normal is everywhere horizontal is an open subset of a vertical cylinder.
\end{enumerate}
\end{theorem}

\begin{proof}[Proof of Theorem~\ref{thm:cyl}]
We use two facts about $\E$ \cite{Da,ON}: $\nb_U\xi=\tau\,U\times\xi$ for every $U$, and, for horizontal lifts $\widetilde U,\widetilde V$ of vector fields $U,V$ of $\M$, the horizontal part of $\nb_{\widetilde U}\widetilde V$ is the horizontal lift of $\nabla_UV$.

(i) These formulas are classical. In the orthonormal frame $(\widetilde T,\xi)$, with $N=\widetilde n$: $h(\widetilde T,\widetilde T)=\la\nabla_TT,n\ra=k_g$ by the second fact, $h(\xi,\xi)=0$ because the fibres are geodesics, and $h(\widetilde T,\xi)=\tau\la\widetilde T\times\xi,N\ra=\pm\tau$ by the first. Since the sectional curvature of $\E$ on a vertical plane is $\tau^2$ \cite{Da}, the Gauss equation gives the flatness of $\Sigma_\gamma$.

(ii) Every $X\in\mathfrak k$ is projectable, and $N$ is the horizontal lift of $n$, so $\la X,N\ra=\la\pi_*X,n\ra\circ\pi$. Together with $H=k_g\circ\pi$, this shows that \eqref{eq:soliton} holds on $\Sigma_\gamma$ if and only if $k_g=\la\pi_*X,n\ra$ along $\gamma$.

(iii) If $\la N,\xi\ra\equiv0$, then $\xi$ is tangent to $\Sigma$, so $\Sigma$ is a union of segments of fibres, that is, an open subset of $\pi^{-1}(\pi(\Sigma))$, and $\pi(\Sigma)$ is a regular curve since $\pi$ restricted to $\Sigma$ has rank one.
\end{proof}

A soliton of the CSF in $\Sp^2(\kappa)$ with respect to $V$ is, after the homothety that takes $\Sp^2(\kappa)$ to the unit sphere, a soliton with respect to $V/\kappa$. Combining Theorem~\ref{thm:cyl} with the known classifications we obtain the following.

\begin{corollary}\label{cor:cyl}
Let $X\in\mathfrak k$ with $V=\pi_*X\neq0$.
\begin{enumerate}[label=\textup{(\alph*)}]
\item $\kappa>0$. Then $V$ is a rotation of $\Sp^2(\kappa)$, of angular speed $\alpha$ say. By \cite{dRT} (see \cite[Theorem~B]{RCS} for $\kappa=4$), the complete soliton cylinders other than the cylinder over the equator of $V$ are the cylinders over a one-parameter family of non-closed curves, both of whose ends converge to the equator; the cylinders accumulate on the minimal tube over the equator, and the ends oscillate if and only if $|\alpha|<2\kappa$ (see Remark~\ref{rem:hopf}).
\item $\kappa=0$. If $V$ is a translation, the non-trivial soliton cylinders are the cylinders over grim reapers; if $V$ is a rotation, they are the cylinders over the rotating curves of \cite{Ha}, whose ends spiral out to infinity. In $\Nil$ the former appear in \cite{Pi}.
\item $\kappa<0$. For each of the three types of Killing fields of $\Hy^2(\kappa)$ (elliptic, parabolic, hyperbolic) the soliton cylinders are the cylinders over the curves classified in \cite{dST}; see also \cite{WX}. Those of non-zero constant mean curvature are determined in Theorem~\ref{thm:cmc}(a).
\end{enumerate}
\end{corollary}

\subsection{The mean curvature flow of vertical cylinders}\label{sec:flow}
Theorem~\ref{thm:cyl} has a dynamical version. It follows at once from Theorem~\ref{thm:cyl}(i) and is a special case of the principle of Pipoli \cite{Pi-sub} on the mean curvature flow and Riemannian submersions; we state it because of its consequences for closed curves, Corollary~\ref{cor:flow}.

\begin{proposition}[Flow of vertical cylinders]\label{thm:flow}
Let $\gamma_t$, $t\in[0,t_*)$, be a solution of the curve shortening flow $\partial_t\gamma=k_g\,n$ in $\M$. Then the vertical cylinders $\Sigma_t=\pi^{-1}(\gamma_t)$ form a solution of the mean curvature flow in $\E$, for every $\tau$. Conversely, every solution of the mean curvature flow by surfaces tangent to $\xi$ is of this form.
\end{proposition}

\begin{proof}
Let $F_t$ be a parametrisation of $\Sigma_t$ with $\pi\circ F_t=\gamma_t\circ\mathrm{pr}$, where $\mathrm{pr}$ forgets the fibre parameter. Then $\pi_*\partial_tF=\partial_t\gamma=k_g\,n$, and since $N$ is the horizontal lift of $n$, Theorem~\ref{thm:cyl}(i) gives $\la\partial_tF,N\ra=\la\pi_*\partial_tF,n\ra=k_g=H$. So the normal velocity of $\Sigma_t$ is its mean curvature. Conversely, a family of surfaces tangent to $\xi$ is of the form $\pi^{-1}(\gamma_t)$, and the same identity shows that the normal velocity of $\gamma_t$ is $k_g$.
\end{proof}

\begin{corollary}\label{cor:flow}
Let $\gamma_0\subset\M$ be a closed embedded curve bounding a disc of area $A_0$; if $\kappa>0$, choose the disc of smaller area, so that $A_0\le2\pi/\kappa$. Let $\Sigma_t$ be the evolution by mean curvature flow of the cylinder $\Sigma_0=\pi^{-1}(\gamma_0)$ given by Proposition~\ref{thm:flow}.
\begin{enumerate}[label=\textup{(\alph*)}]
\item If $\kappa\le0$, or if $\kappa>0$ and $A_0<2\pi/\kappa$, then $\Sigma_t$ is defined exactly on $[0,t_*)$ and collapses onto a fibre as $t\to t_*$, where
\[
t_*=-\frac1\kappa\log\Big(1-\frac{\kappa A_0}{2\pi}\Big)\quad(\kappa\neq0),\qquad t_*=\frac{A_0}{2\pi}\quad(\kappa=0).
\]
\item If $\kappa>0$ and $A_0=2\pi/\kappa$, that is, if $\gamma_0$ bisects the area of $\Sp^2(\kappa)$, then $\Sigma_t$ is defined for all $t\ge0$ and converges smoothly, as $t\to\infty$, to the minimal tube over a great circle.
\end{enumerate}
In particular, in a Berger sphere an embedded Hopf torus collapses onto a Hopf fibre in the finite time $t_*$, unless it divides the sphere into two solid tori of equal volume, in which case it converges to a Clifford torus.
\end{corollary}

\begin{proof}
Let $A(t)$ be the area of the disc bounded by $\gamma_t$. By the Gauss--Bonnet theorem, $A'=-\int_{\gamma_t}k_g\,ds=-(2\pi-\kappa A)$, hence $A(t)-2\pi/\kappa=(A_0-2\pi/\kappa)e^{\kappa t}$ if $\kappa\ne0$ and $A(t)=A_0-2\pi t$ if $\kappa=0$. By the theorems of Gage--Hamilton and Grayson \cite{GH,Gr87,Gr89}, $\gamma_t$ remains embedded and either shrinks to a point in finite time, with $A\to0$, or exists for all time with curvature converging to zero. In case (a) the second alternative is impossible: $\R^2$ and $\Hy^2(\kappa)$ have no closed geodesics, and on $\Sp^2(\kappa)$ the formula for $A(t)$ would give $A<0$ in finite time. Hence $\gamma_t$ shrinks to a point $p$ at the time $t_*$ at which $A(t_*)=0$, and $\Sigma_t$ collapses onto $\pi^{-1}(p)$. In case (b), $A(t)\equiv2\pi/\kappa$, so $\gamma_t$ cannot shrink to a point; by Grayson's theorem \cite{Gr89} it exists for all time and its curvature converges to zero in $C^\infty$. Since the length of $\gamma_t$ is non-increasing, for $t$ large $\gamma_t$ is $C^1$-close to a great circle, but Grayson's theorem does not say that this great circle can be chosen independently of $t$. This is a theorem of Gage \cite[Theorem~5.1]{Ga90}: a simple closed curve that bisects the area of the sphere converges under the flow to a single great circle. Together with the convergence of the curvature and of its derivatives, this gives the smooth convergence of $\gamma_t$.
\end{proof}

\section{Invariant surfaces and the reduced system}\label{sec:red}

In this section we prove parts (ii) and (iii) of Theorem~\ref{thm:red}, for all the types at once. The reduction is the classical one of equivariant geometry \cite{HL,BdCH}: the mean curvature of an invariant surface is the geodesic curvature of its profile in the orbit space minus the normal derivative of the logarithm of the length of the orbits (compare \cite{CPR,FMP,MO,On,To} in homogeneous three-manifolds). What we need is its explicit form in the models of Lemma~\ref{lem:unified}. Fix $a\in\R$ and let $Y=\partial_\theta+a\,\xi$ in one of the models of Lemma~\ref{lem:unified}, where $\varrho$ ranges over the interval $J$. By \eqref{eq:productsgen},
\begin{equation}\label{eq:L}
L(\varrho):=|Y|=\sqrt{f^2+(a-\tau M)^2} .
\end{equation}
The field $Y$ has no zeros in the model, and the functions $\varrho$ and $\zeta=z-a\theta$ are invariant under its flow.

\begin{lemma}[The orbit space]\label{lem:orbit}
The horizontal lift, with respect to the projection $(\varrho,\theta,z)\mapsto(\varrho,\zeta)$, of $\partial_\zeta$ is
\[
\Lambda=-\frac{a-\tau M}{L^2}\,\partial_\theta+\frac{f^2-\tau M(a-\tau M)}{L^2}\,\xi,\qquad |\Lambda|^2=\la\Lambda,\xi\ra=\frac{f^2}{L^2}.
\]
Hence the orbit space carries the quotient metric $\hat g=d\varrho^2+q(\varrho)^2d\zeta^2$, with $q=f/L$ as in \eqref{eq:q}.
\end{lemma}

\begin{proof}
A vector $\Lambda=\alpha\partial_\theta+\beta\xi$ projects to $\partial_\zeta$ if and only if $\beta-a\alpha=1$, and by \eqref{eq:productsgen} it is orthogonal to $Y$ if and only if $\alpha(f^2+\tau^2M^2-a\tau M)+\beta(a-\tau M)=0$. Substituting $\beta=1+a\alpha$ gives $\alpha L^2=-(a-\tau M)$, and then $\beta=(L^2-a(a-\tau M))/L^2$. By \eqref{eq:productsgen}, $\la\Lambda,\xi\ra=-\tau M\alpha+\beta=f^2/L^2$, and, since $\la\Lambda,Y\ra=0$ and $\beta-a\alpha=1$, $|\Lambda|^2=\la\Lambda,\alpha Y+(\beta-a\alpha)\xi\ra=\la\Lambda,\xi\ra$. As $\partial_\varrho$ is unit and orthogonal to $\partial_\theta$ and $\xi$, the quotient metric is $d\varrho^2+|\Lambda|^2d\zeta^2$.
\end{proof}

\begin{remark}[The orbit space is used locally]\label{rem:local}
In the translation, parabolic and hyperbolic models the group generated by $Y$ acts freely and properly, and $(\varrho,\zeta)$ are global coordinates of the orbit space. In the elliptic model $\theta$ is defined modulo $2\pi$, so for $a\neq0$ the function $\zeta$ is defined modulo $2\pi a$ and the orbit space of the model is a cylinder; moreover, in a Berger sphere the fibres are circles, and the orbits of $Y$ on the tori $\{\varrho=\mathrm{const}\}$ are closed only for special values of the pitch. For this reason we use the orbit space only locally: a \emph{profile} is a curve $t\mapsto(\varrho(t),\zeta(t))$ in the plane, and the corresponding $Y$-invariant surface is the image of the immersion \eqref{eq:param} below with $u\in\R$. The system \eqref{eq:S}, the function $\Phi$ and the statements about them do not depend on this convention. In particular a profile that closes up in a quotient gives a periodic orbit of \eqref{eq:S}, so excluding periodic orbits excludes closed profiles. Completeness always refers to the induced metric. When $\kappa>0$ and $\tau\neq0$ the ambient space is compact, and the surfaces of Theorem~\ref{thm:pos} are complete but not properly immersed, since their ends accumulate on $T_0$.
\end{remark}

A $Y$-invariant surface is locally of the form
\begin{equation}\label{eq:param}
F(t,u)=\big(\varrho(t),\ u,\ \zeta(t)+a\,u\big),
\end{equation}
where $t\mapsto(\varrho(t),\zeta(t))$ is the \emph{profile}. We parametrise the profile by its $\hat g$-arc length $t$, denote by a prime the derivative with respect to $t$, and define the angle $\sigma$ by
\begin{equation}\label{eq:gauge}
\varrho'=\cos\sigma,\qquad \zeta'=\frac{\sin\sigma}{q(\varrho)} .
\end{equation}
Let $N$ be the horizontal lift of the unit normal $\nu=-\sin\sigma\,\partial_\varrho+\cos\sigma\,q^{-1}\partial_\zeta$ of the profile, that is,
\begin{equation}\label{eq:N}
N=-\sin\sigma\,\partial_\varrho+\frac{\cos\sigma}{q}\,\Lambda .
\end{equation}

\begin{proposition}\label{prop:H}
For the surface \eqref{eq:param} with the normal \eqref{eq:N},
\[
H=\sigma'+\frac{f'(\varrho)}{f(\varrho)}\sin\sigma,\qquad \la\xi,N\ra=q\cos\sigma,\qquad \la\partial_\theta,N\ra=-a\,q\cos\sigma .
\]
\end{proposition}

\begin{proof}
Let $\widetilde T$ be the horizontal lift of the unit tangent $T=\cos\sigma\,\partial_\varrho+\sin\sigma\,q^{-1}\partial_\zeta$ of the profile. Then $\{\widetilde T,Y/L\}$ is an orthonormal frame of the surface and $H=h(\widetilde T,\widetilde T)+L^{-2}h(Y,Y)$.

The projection onto the orbit space is a Riemannian submersion, so, as in the proof of Theorem~\ref{thm:cyl}, $h(\widetilde T,\widetilde T)=\hat g(\hat\nabla_TT,\nu)$ is the geodesic curvature of the profile in $(\text{orbit space},\hat g)$. For a metric $d\varrho^2+q^2d\zeta^2$ and the orthonormal frame $e_1=\partial_\varrho$, $e_2=q^{-1}\partial_\zeta$ one has $\hat\nabla_{e_1}e_i=0$, $\hat\nabla_{e_2}e_1=\frac{q'}qe_2$, $\hat\nabla_{e_2}e_2=-\frac{q'}qe_1$, whence
\[
\hat\nabla_TT=\Big(\sigma'+\frac{q'}{q}\sin\sigma\Big)\nu .
\]
Since $Y$ is Killing, $\nb_YY=-\frac12\operatorname{grad}|Y|^2=-LL'\partial_\varrho$, so $h(Y,Y)=-LL'\la\partial_\varrho,N\ra=LL'\sin\sigma$. Therefore
\[
H=\sigma'+\Big(\frac{q'}q+\frac{L'}L\Big)\sin\sigma=\sigma'+\big(\log(qL)\big)'\sin\sigma=\sigma'+\frac{f'}{f}\sin\sigma,
\]
because $qL=f$. By \eqref{eq:N} and Lemma~\ref{lem:orbit}, $\la\xi,N\ra=q^{-1}\cos\sigma\,\la\Lambda,\xi\ra=q\cos\sigma$, and $\la\partial_\theta,N\ra=\la Y,N\ra-a\la\xi,N\ra=-a\,q\cos\sigma$.
\end{proof}

\begin{proof}[Proof of Theorem~\ref{thm:red}]
Part (i) is contained in Proposition~\ref{prop:normaliser}. The first assertions of (ii) are Lemma~\ref{lem:orbit} and Proposition~\ref{prop:H}. If $X=p\,\xi+b\,\partial_\theta$, so that $X\equiv\mu\,\xi$ modulo $Y$ with $\mu=p-ab$, Proposition~\ref{prop:H} gives $\la X,N\ra=(p-ab)\,q\cos\sigma=\mu\,q\cos\sigma$, and \eqref{eq:soliton} becomes \eqref{eq:S}. Finally, along a solution of \eqref{eq:S},
\[
\Phi'=f'\cos\sigma\sin\sigma+f\cos\sigma\Big(\mu q\cos\sigma-\frac{f'}f\sin\sigma\Big)=\mu\,f\,q\cos^2\sigma,
\]
and $\mu^2fq\cos^2\sigma=(f/q)H^2=|Y|H^2$.
\end{proof}

The identity \eqref{eq:Phi} is the reduced form of Lemma~\ref{lem:div}: $\mu\Phi=|Y|\,\la X,\widetilde T\ra$ is the flux of $X^\top$ across an orbit of $Y$.

The system \eqref{eq:S} is a smooth autonomous system on the cylinder $J\times\R/2\pi\mathbb Z$. We record its elementary properties.

\begin{lemma}[Symmetries]\label{lem:sym}
\begin{enumerate}[label=\textup{(\alph*)}]
\item \emph{Reversal.} If $(\varrho(t),\sigma(t))$ solves \eqref{eq:S}, so does the curve $t\mapsto(\varrho(-t),\sigma(-t)+\pi)$; it describes the same profile with the opposite orientation, and it changes $\Phi$ into $-\Phi$.
\item \emph{Sign of the speed.} If $(\varrho,\sigma)$ solves \eqref{eq:S} for $\mu$, then $(\varrho,-\sigma)$ solves it for $-\mu$. The two surfaces are congruent by the isometry $(\varrho,\theta,z)\mapsto(\varrho,-\theta,-z)$.
\end{enumerate}
\end{lemma}

\begin{proof}
Both are verified by substitution; the map $(\theta,z)\mapsto(-\theta,-z)$ preserves \eqref{eq:unified}, sends $Y$ to $-Y$ and $\xi$ to $-\xi$, and changes $\zeta$ into $-\zeta$.
\end{proof}

In view of (b) we assume $\mu>0$ whenever $X\equiv\mu\,\xi$ modulo $Y$ with $\mu\ne0$. By (a), a statement about the behaviour of the orbits of \eqref{eq:S} in forward time gives a statement in backward time.

\begin{lemma}[Critical points of $\varrho$ and equilibria]\label{lem:crit}
Let $(\varrho,\sigma)$ be a solution of \eqref{eq:S}. At a point where $\cos\sigma=0$ we have $\varrho''=f'(\varrho)/f(\varrho)$. Hence a critical point of $\varrho$ is a strict local minimum if $f'(\varrho)>0$ and a strict local maximum if $f'(\varrho)<0$. The equilibria of \eqref{eq:S} are the points with $\cos\sigma=0$ and $f'(\varrho)=0$:
\begin{enumerate}[label=\textup{(\alph*)}]
\item in the elliptic model there are none if $\kappa\le0$, and if $\kappa>0$ they are $P_\pm=(\ro,\pm\pi/2)$, $\ro=\pi/(2\sqrt\kappa)$, which correspond to the minimal tube $T_0=\{\varrho=\ro\}$ over the equator of $\Sp^2(\kappa)$;
\item in the translation model they are all the points with $\cos\sigma=0$, which correspond to the vertical planes $\{\varrho=\mathrm{const}\}$;
\item in the parabolic model there are none;
\item in the hyperbolic model they are $(0,\pm\pi/2)$, which correspond to the vertical plane $\{\varrho=0\}$.
\end{enumerate}
In all cases the equilibria represent minimal vertical cylinders.
\end{lemma}

\begin{proof}
$\varrho''=-\sin\sigma\,\sigma'=-\sin\sigma\,\big(\mu q\cos\sigma-\frac{f'}{f}\sin\sigma\big)=\frac{f'}{f}\sin^2\sigma=\frac{f'}{f}$ when $\cos\sigma=0$. An equilibrium has $\cos\sigma=0$, hence $\sin\sigma=\pm1$ and $\sigma'=\mp f'(\varrho)/f(\varrho)$. The list follows from \eqref{eq:fMtable}.
\end{proof}

The next lemma makes precise the correspondence between complete solitons and orbits of \eqref{eq:S}.

\begin{lemma}[Profiles of complete solitons]\label{lem:complete}
Let $Y=\partial_\theta+a\,\xi$ in one of the models of Lemma~\ref{lem:unified}, let $\mu\neq0$, and let $\Gamma$ be an orbit of \eqref{eq:S}, defined on its maximal interval $(t_-,t_+)$.
\begin{enumerate}[label=\textup{(\alph*)}]
\item If $t_+<\infty$, then $\varrho(t)$ converges, as $t\to t_+$, to a finite endpoint of $J$; this happens only in the elliptic model, where the limit is $0$ or $\rk$. The same holds at $t_-$.
\item The $Y$-invariant surface \eqref{eq:param} with profile $\Gamma$ is complete if and only if $(t_-,t_+)=\R$.
\item Let $\Sigma$ be a complete connected $Y$-invariant soliton with respect to $X\equiv\mu\,\xi$ modulo $Y$. Then the profile of each connected component of the part of $\Sigma$ that lies in the model is a whole orbit of \eqref{eq:S}, defined on its maximal interval. Consequently, in the translation, parabolic and hyperbolic models the complete connected $Y$-invariant solitons are exactly the surfaces whose profiles are the orbits of \eqref{eq:S}, all of which are defined on $\R$; in the elliptic model they are the surfaces whose profiles are the orbits defined on $\R$, and the surfaces obtained by continuing across the fibre $F_0$ or $F_\kappa$ the orbits that reach it, which are described in Proposition~\ref{prop:axis}.
\end{enumerate}
\end{lemma}

\begin{proof}
(a) Since $|\varrho'|\le1$, if $t_+<\infty$ then $\varrho(t)$ has a limit $\varrho_+$ in the closure of $J$. The right-hand side of \eqref{eq:S} is smooth on $J\times\R/2\pi\mathbb Z$; if $\varrho_+\in J$, the solution would stay in a compact subset of this cylinder and could be continued beyond $t_+$. Hence $\varrho_+$ is a finite endpoint of $J$, and $J=\R$ except in the elliptic model.

(b) By Lemma~\ref{lem:orbit} and \eqref{eq:L}, $\xi-\Lambda=L^{-2}(a-\tau M)\,Y$. Hence, for the immersion \eqref{eq:param}, $F_u=Y$ and $F_t=\cos\sigma\,\partial_\varrho+\zeta'\xi=\widetilde T+\varpi\,Y$ with $\varpi=\zeta'(a-\tau M)/L^2$, where $\widetilde T$ is the unit field of Proposition~\ref{prop:H}, and the induced metric on $(t_-,t_+)\times\R$ is
\[
dt^2+L^2\,(du+\varpi\,dt)^2 ,
\]
where $L=L(\varrho(t))>0$ and $\varpi$ are smooth functions of $t$. If $t_+<\infty$, the curve $t\mapsto(t,0)$, $t\to t_+$, has finite length and leaves every compact set, so the metric is not complete. If $(t_-,t_+)=\R$, a curve that leaves every compact set either is unbounded in $t$, and then has infinite length because its length is at least the variation of $t$, or stays in a strip $\{|t|\le t_0\}$, on which the metric is bounded below by a constant multiple of $dt^2+du^2$, and is unbounded in $u$; so it has infinite length.

(c) Let $\Sigma^\circ$ be the part of $\Sigma$ that lies in the model; it is $\Sigma$ itself except in the elliptic model, where $\Sigma\setminus\Sigma^\circ=\Sigma\cap(F_0\cup F_\kappa)$. The field $Y$ has no zeros in the model, so each component of $\Sigma^\circ$ is of the form \eqref{eq:param}, and by Theorem~\ref{thm:red}(ii) its profile is a solution of \eqref{eq:S} on an interval. If an endpoint $t_1$ of this interval were interior to the maximal interval of the orbit, the curve $t\mapsto F(t,0)$, $t\to t_1$, would have finite length, so by completeness it would converge to a point of $\Sigma$; this point lies in the model, hence in $\Sigma^\circ$ and in the same component, whose profile would therefore extend beyond $t_1$. This proves the first claim. If $\Sigma$ does not meet $F_0\cup F_\kappa$, then $\Sigma=\Sigma^\circ$ is connected, and by (b) its profile is an orbit defined on $\R$; conversely such an orbit gives a complete soliton, by (b), and by (a) every orbit is of this kind except in the elliptic model. If $\Sigma$ meets $F_0$ or $F_\kappa$, a component of $\Sigma^\circ$ has a profile along which $\varrho\to0$ or $\varrho\to\rk$, and these are the orbits and the surfaces of Proposition~\ref{prop:axis} and Lemma~\ref{lem:exchange}.
\end{proof}

\section{The elliptic class: profiles that reach the axis}\label{sec:axis}

In Sections~\ref{sec:axis}--\ref{sec:neg} we study the elliptic class. We work in the elliptic model \eqref{eq:metric}, so that $(f,M)=(s,m)$ and $f'/f=\ct$, with $Y=\partial_\theta+a\,\xi$, $X\equiv\mu\,\xi$ and $\mu>0$; the fibre $F_0=\{\varrho=0\}$ is the axis and, if $\kappa>0$, $F_\kappa=\{\varrho=\rk\}$ is the antipodal fibre. When $\kappa>0$ the two fibres play symmetric roles.

\begin{lemma}[Exchange of the fibres]\label{lem:exchange}
Let $\kappa>0$. If $(\varrho,\sigma)$ solves \eqref{eq:S} for the pitch $a$, then $(\rk-\varrho,\pi-\sigma)$ solves it for the pitch $4\tau/\kappa-a$.
\end{lemma}

\begin{proof}
Put $\tilde\varrho=\rk-\varrho$. Then $s(\tilde\varrho)=s(\varrho)$, $\ct(\tilde\varrho)=-\ct(\varrho)$ and $m(\tilde\varrho)=4/\kappa-m(\varrho)$, so that $a-\tau m(\varrho)=-\big[(4\tau/\kappa-a)-\tau m(\tilde\varrho)\big]$ and $q$ is unchanged when $a$ is replaced by $4\tau/\kappa-a$. With $\tilde\sigma=\pi-\sigma$ we get $\tilde\varrho'=\cos\tilde\sigma$ and $\tilde\sigma'=-\sigma'=\mu q\cos\tilde\sigma-\ct(\tilde\varrho)\sin\tilde\sigma$.
\end{proof}

In a Berger sphere this symmetry is induced by the isometry that exchanges the fibres $F_0$ and $F_\kappa$.

The system \eqref{eq:S} is singular at $\varrho=0$. In this section $\kappa$ is arbitrary; by Lemma~\ref{lem:exchange} the statements at $F_0$ apply to $F_\kappa$ when $\kappa>0$, with $a$ replaced by $4\tau/\kappa-a$. Note that $q$ extends continuously to $\varrho=0$, with $q(0)=1$ if $a=0$ and $q(\varrho)=\varrho/|a|+O(\varrho^3)$ if $a\neq0$, and that $0<q\le1$.

\begin{proposition}\label{prop:axis}
There is, up to reversal, exactly one orbit $\Gamma_0$ of \eqref{eq:S} along which $\varrho\to0$ at one end. Oriented so that $\varrho$ increases, it leaves $\varrho=0$ at finite arc length, and near $\varrho=0$ the function $v=\sin\sigma$ of $\varrho$ satisfies
\begin{equation}\label{eq:integral}
s(\varrho)\,v(\varrho)=\mu\int_0^\varrho s\,q\,\sqrt{1-v^2}\,d\varrho,\qquad 0<v\le\mu\varrho .
\end{equation}
In particular $\sigma\to0$, $\Phi\to0$, and $v=\frac\mu2\varrho+O(\varrho^3)$ if $a=0$, $v=\frac{\mu}{3|a|}\varrho^2+O(\varrho^4)$ if $a\neq0$. The corresponding surface $\Sigma_0$ extends smoothly across the axis: if $a=0$ it is a disc that meets $F_0$ orthogonally at one point; if $a\neq0$ it contains $F_0$, and its profile is $\Gamma_0$ preceded by its reversal.
\end{proposition}

\begin{proof}
\emph{Any orbit with $\varrho\to0$ satisfies \eqref{eq:integral}.} Suppose $\varrho(t)\to0$ as $t\to t_-$. For $\varrho$ small, $\ct>0$, so by Lemma~\ref{lem:crit} every critical point of $\varrho$ near the axis is a strict minimum; an orbit with $\varrho\to0$ has therefore no critical point of $\varrho$ near that end, $\cos\sigma>0$ there, and $v=\sin\sigma$ is a function of $\varrho\in(0,\delta]$ with
\begin{equation}\label{eq:v}
\frac{dv}{d\varrho}=\mu\,q\sqrt{1-v^2}-\ct\,v,\qquad\text{that is,}\qquad (s\,v)'=\mu\,s\,q\sqrt{1-v^2}.
\end{equation}
Since $|v|\le1$ and $s\to0$, integrating from $0$ gives \eqref{eq:integral}; as $q\le1$ and $s$ is increasing near $0$, we get $0<v\le\mu\varrho$.

\emph{Existence and uniqueness.} Let $\delta>0$ be such that $s$ is increasing on $[0,\delta]$ and $\mu\delta\le\frac12$, and let $\mathcal X=\{v\in C^0[0,\delta]:0\le v\le\frac12\}$ with the supremum norm. The operator $(\mathcal Tv)(\varrho)=\frac{\mu}{s(\varrho)}\int_0^\varrho sq\sqrt{1-v^2}$, $(\mathcal Tv)(0)=0$, maps $\mathcal X$ into itself, because $0\le\mathcal Tv\le\mu\varrho\le\frac12$. Since $y\mapsto\sqrt{1-y^2}$ has Lipschitz constant $1/\sqrt3$ on $[0,\frac12]$, $\|\mathcal Tv-\mathcal Tw\|\le\frac{\mu\delta}{\sqrt3}\|v-w\|\le\frac{1}{2\sqrt3}\|v-w\|$. The unique fixed point solves \eqref{eq:v} on $(0,\delta]$ and gives an orbit with $\varrho\to0$; by the first step every such orbit, suitably oriented, is this one. The arc length $\int_0^\delta d\varrho/\sqrt{1-v^2}$ is finite, and the expansions of $v$ follow from \eqref{eq:integral}, $s=\varrho+O(\varrho^3)$ and the expansion of $q$.

\emph{Regularity, $a=0$.} Here $q=(1+\tau^2(m/s)^2)^{-1/2}$ and $m/s=\frac{2}{\sqrt\kappa}\tan\frac{\sqrt\kappa\varrho}{2}$ is analytic and odd, so $q$ is analytic and even, and $\varrho\,\ct(\varrho)$ is analytic, even, and equal to $1$ at $\varrho=0$. Equation \eqref{eq:v} reads $\varrho\,v'=\mathcal F(\varrho,v)$ with $\mathcal F=\mu\varrho q\sqrt{1-v^2}-\varrho\ct v$ analytic near $(0,0)$, $\mathcal F(0,0)=0$, $\partial_v\mathcal F(0,0)=-1$. By the Briot--Bouquet theorem \cite[\S12.6]{In} there is a unique analytic solution with $v(0)=0$; it is $\Gamma_0$, by uniqueness. Since $\mathcal F(-\varrho,-v)=-\mathcal F(\varrho,v)$, $v$ is odd. The surface is the graph $z=u(\varrho)$ with $u'=\zeta'/\varrho'=v/(q\sqrt{1-v^2})$ odd and analytic, so $u$ is an analytic function of $\varrho^2$, which is an analytic function on $\E$ near $F_0$. At the axis $\sigma=0$ and $N=\xi$.

\emph{Regularity, $a\neq0$.} The field $Y$ does not vanish near $F_0$, so the orbit space is a smooth surface $B$ near the point $o$ corresponding to $F_0$, with polar coordinates $(\varrho,\psi)$, $\psi=-\zeta/a\in\R/2\pi\mathbb Z$, and metric $\hat g=d\varrho^2+a^2q^2d\psi^2$, which is smooth at $o$ because $a^2q^2=\varrho^2(1+O(\varrho^2))$ is $\varrho^2$ times an even analytic function. By Proposition~\ref{prop:H} and its proof, a $Y$-invariant surface is a soliton if and only if its profile satisfies
\[
\hat k_g=\hat g(\hat X,\nu)+\hat g(\hat\nabla\varphi,\nu),\qquad \varphi=\log|Y|,
\]
where $\hat X$ is the projection of $X$, a Killing field of $(B,\hat g)$, and $\varphi$ is a smooth function on $B$. This is a second order equation with smooth coefficients on $B$, so through $o$ there passes a smooth solution in each direction; these are permuted by the rotations $\psi\mapsto\psi+\mathrm{const}$, which are induced by the vertical translations. Away from $o$ such a curve corresponds to an orbit of \eqref{eq:S} with $\varrho\to0$, hence to $\Gamma_0$ and, on the other side of $o$, to its reversal. The surface is the preimage of a regular curve of $B$ by a submersion, hence smooth, and it contains $F_0$.
\end{proof}

\section{The elliptic class for \texorpdfstring{$\kappa>0$}{kappa>0}}\label{sec:pos}

When $\kappa>0$ the tube $T_0=\{\varrho=\ro\}$, $\ro=\pi/(2\sqrt\kappa)$, over the equator of $\Sp^2(\kappa)$ relative to the axis is minimal, $Y$-invariant for every pitch, and tangent to $\xi$. It is the Clifford torus in a Berger sphere and the cylinder $\Sp^1\times\R$ in $\Sp^2(\kappa)\times\R$. The main result of this section is the following.

\begin{theorem}[Elliptic class, $\kappa>0$]\label{thm:pos}
Let $\kappa>0$, $a\in\R$ and $\mu\neq0$. Up to the isometries generated by $\xi$ and $Y$, the complete rotational or helicoidal solitons of pitch $a$ and speed $\mu$ in $\E$ other than $T_0$ are the surfaces of a one-parameter family $\{\Sigma_{\varrho_*}\}_{\varrho_*\in[0,\rk]}$, where $\varrho_*$ is the distance to the axis of the unique point of the profile at which $\Phi=0$. Moreover:
\begin{enumerate}[label=\textup{(\roman*)}]
\item $\Phi$ is strictly monotone along the profile, with limits $\pm1/\sqrt\kappa$; in particular no profile is closed.
\item Both ends of $\Sigma_{\varrho_*}$ are asymptotic to $T_0$, exponentially in the arc length of the profile.
\item Let
\[
\mu_*=2\sqrt{\kappa+(\kappa a-2\tau)^2}.
\]
If $|\mu|<\mu_*$, each end crosses $T_0$ infinitely many times; if $|\mu|\ge\mu_*$, each end stays eventually on one side of $T_0$.
\item $\Sigma_0$ and $\Sigma_{\rk}$ are the only solitons that meet the axis $F_0$ and the antipodal fibre $F_\kappa=\{\varrho=\rk\}$, respectively. The surface $\Sigma_0$ contains $F_0$ if $a\neq0$ and is a disc meeting $F_0$ orthogonally at one point if $a=0$; the same holds for $\Sigma_{\rk}$ and $F_\kappa$ with $a$ replaced by $4\tau/\kappa-a$.
\end{enumerate}
\end{theorem}

For $\kappa=4$ and $a=0$ this is \cite[Theorem~C]{RCS}, where the constant used is $\mu/\tau$ in our notation; for $\tau=0$ and $a=0$ these are the rotational translators of $\Sp^2(\kappa)\times\R$ studied in \cite{LM-S2R}. The threshold is smallest, $\mu_*=2\sqrt\kappa$, for the \emph{balanced} pitch $a=2\tau/\kappa$. The congruences between the surfaces $\Sigma_{\varrho_*}$ are determined in Proposition~\ref{prop:congpos}; we do not determine which of them are embedded.

The rest of the section is devoted to the proof.
Let $\kappa>0$ and $\mu>0$. By Lemma~\ref{lem:crit} the equilibria of \eqref{eq:S} are $P_\pm=(\ro,\pm\frac\pi2)$, with $\Phi(P_\pm)=\pm1/\sqrt\kappa$, the extreme values of $\Phi$. By Proposition~\ref{prop:axis} and Lemma~\ref{lem:exchange} there are orbits $\Gamma_0$ and $\Gamma_\kappa$ that leave the fibres $F_0$ and $F_\kappa$; on both, $\Phi>0$ (for $\Gamma_\kappa$, $\sin\sigma=\sin\tilde\sigma>0$). The arguments of this section use only that $q$ is a positive smooth function on $(0,\rk)$, bounded near the ends.

\begin{lemma}\label{lem:omega}
Let $\Gamma$ be an orbit of \eqref{eq:S} that is not an equilibrium. Then $\Phi$ is strictly increasing along $\Gamma$. If $\Phi>0$ at some point of $\Gamma$, then $\Gamma$ is defined for all later times and converges to $P_+$; if $\Phi<0$ at some point, then $\Gamma$ is defined for all earlier times and converges to $P_-$ in backward time.
\end{lemma}

\begin{proof}
By \eqref{eq:Phi}, $\Phi'\ge0$ with equality only where $\cos\sigma=0$; these points are isolated along $\Gamma$, because there $\sigma'=\mp\ct(\varrho)$, which vanishes only at the equilibria (if $\ct(\varrho)=0$ and $\cos\sigma=0$ the orbit is an equilibrium). Hence $\Phi$ is strictly increasing.

Suppose $\Phi(t_1)=\epsilon>0$. For $t\ge t_1$ we have $s(\varrho)\ge\Phi\ge\epsilon$, so the orbit remains in a compact subset of $(0,\rk)\times\R/2\pi\mathbb Z$; it is defined for all $t\ge t_1$ and its $\omega$-limit set $\omega(\Gamma)$ is non-empty, compact, connected and invariant. The function $\Phi$ is constant on $\omega(\Gamma)$, so $\Phi'=0$ on $\omega(\Gamma)$, that is, $\omega(\Gamma)\subset\{\cos\sigma=0\}$. An invariant subset of $\{\cos\sigma=0\}$ consists of equilibria, and $\Phi>0$ on $\omega(\Gamma)$, so $\omega(\Gamma)=\{P_+\}$. The last assertion follows by reversal, Lemma~\ref{lem:sym}(a).
\end{proof}

\begin{lemma}\label{lem:back}
Let $\Gamma$ be an orbit on which $\Phi>0$ everywhere. Then $\Gamma$ is $\Gamma_0$ or $\Gamma_\kappa$.
\end{lemma}

\begin{proof}
Let $(t_-,t_+)$ be the maximal interval and $\ell=\lim_{t\to t_-}\Phi\ge0$. If $\ell>0$, the argument of Lemma~\ref{lem:omega} in backward time shows that the $\alpha$-limit set is an equilibrium with $\Phi=\ell>0$, that is, $P_+$; then $\Phi\ge1/\sqrt\kappa=\max\Phi$ on $\Gamma$, so $\Gamma$ is an equilibrium, a contradiction. Hence $\ell=0$.

We claim that $\varrho$ has finitely many critical points as $t\to t_-$. At a critical point, $\sin\sigma=1$ (because $\Phi>0$) and $s(\varrho)=\Phi$. Let $I=[\ro/2,3\ro/2]$, $s_I=\min_Is$ and $q_I=\min_Iq$. If there were infinitely many critical points, their values of $s(\varrho)=\Phi$ would tend to $0$; by Lemma~\ref{lem:crit} the minima lie in $(0,\ro)$ and the maxima in $(\ro,\rk)$, they alternate, and eventually the minima lie below $\ro/2$ and the maxima above $3\ro/2$. So $\Gamma$ would cross $I$ infinitely many times while $\Phi<s_I/2$. During such a crossing $\sin\sigma=\Phi/s<\frac12$, so $\cos^2\sigma>\frac34$, and the crossing has length at least $\ro$; by \eqref{eq:Phi}, $\Phi$ increases by at least $\frac34\mu\,s_Iq_I\ro>0$ at each crossing. This contradicts the convergence of $\Phi$.

Hence $\varrho$ is monotone near $t_-$ and has a limit $\varrho_1\in[0,\rk]$. If $0<\varrho_1<\rk$, the orbit stays in a compact set in backward time, so $t_-=-\infty$ and its $\alpha$-limit set is an invariant subset of $\{\varrho=\varrho_1\}$, hence of $\{\cos\sigma=0\}$, hence an equilibrium, where $\Phi=\pm1/\sqrt\kappa\neq0$; a contradiction. Therefore $\varrho_1\in\{0,\rk\}$, and $\Gamma$ is $\Gamma_0$ or $\Gamma_\kappa$ by Proposition~\ref{prop:axis} and Lemma~\ref{lem:exchange}.
\end{proof}

\begin{lemma}\label{lem:lin}
The linearisation of \eqref{eq:S} at $P_+$ has characteristic polynomial $\lambda^2+\mu \hat q\lambda+\kappa$, where
\[
\hat q=q(\ro)=\frac{\sqrt\kappa}{\sqrt{\kappa+(\kappa a-2\tau)^2}} .
\]
Thus $P_+$ is a hyperbolic sink: a focus if $\mu<\mu_*=2\sqrt\kappa/\hat q$ and a node if $\mu\ge\mu_*$. Likewise $P_-$ is a hyperbolic source.
\end{lemma}

\begin{proof}
Put $\varrho=\ro+x$, $\sigma=\frac\pi2+y$. Then $\cos\sigma=-y+\dots$, $\sin\sigma=1+\dots$, and $\ct(\ro+x)=-\kappa x+\dots$, since $\ct'=-\kappa-\ct^2$. Hence $x'=-y$ and $y'=\kappa x-\mu \hat qy$ to first order. By \eqref{eq:ids}, $s(\ro)=1/\sqrt\kappa$ and $m(\ro)=2/\kappa$, which gives $\hat q$. The roots have negative real part, and are non-real exactly when $\mu^2\hat q^2<4\kappa$. At $P_-$ one finds $x'=y$, $y'=-\kappa x+\mu \hat qy$, with characteristic polynomial $\lambda^2-\mu \hat q\lambda+\kappa$.
\end{proof}

\begin{proof}[Proof of Theorem~\ref{thm:pos}]
Let $\Gamma$ be a non-constant orbit of \eqref{eq:S}. If $\Phi$ vanishes at a point of $\Gamma$, that point is unique by Lemma~\ref{lem:omega}; there $\sin\sigma=0$, and after a reversal $\sigma=0$. By Lemma~\ref{lem:omega}, $\Gamma$ is defined on $\R$ and joins $P_-$ to $P_+$. This is the orbit through $(\varrho_*,0)$, and we let $\Sigma_{\varrho_*}$, $0<\varrho_*<\rk$, be the corresponding surface. If $\Phi$ does not vanish on $\Gamma$, then after a reversal $\Phi>0$, and $\Gamma$ is $\Gamma_0$ or $\Gamma_\kappa$ by Lemma~\ref{lem:back}. The corresponding complete surfaces are $\Sigma_0$ and $\Sigma_{\rk}$ of Proposition~\ref{prop:axis}, whose profiles consist of $\Gamma_0$ (respectively $\Gamma_\kappa$) and its reversal, joined across the fibre; on them $\Phi$ vanishes exactly on the fibre, or at the point of the fibre met by the surface. Two solitons with the same $\varrho_*$ differ by an element of the group generated by $\xi$ and $\partial_\theta$ and, possibly, the orientation of the profile. By Lemma~\ref{lem:complete} these are all the complete solitons, and they are complete. This gives the classification and (iv).

(i) follows from Lemma~\ref{lem:omega}. For (ii) and (iii): each end of the profile converges to $P_+$ or, in backward time, to $P_-$; by reversal it suffices to consider $P_+$. It is a hyperbolic sink, so the convergence is exponential, and $\varrho\to\ro$, $\sigma\to\frac\pi2$ mean that the end converges to $T_0$. By Hartman's theorem \cite{Har60}, \cite[Chapter~IX]{Har}, near a hyperbolic sink a $C^2$ vector field is conjugate to its linear part $A$ by a $C^1$ diffeomorphism $h$. Composing $h$ with the inverse of its differential at the equilibrium, which commutes with $e^{tA}$, we may assume that this differential is the identity; then an orbit of \eqref{eq:S} near $P_+$ and the corresponding orbit of the linear flow differ by $o(r)$, where $r$ is the distance to $P_+$. Let $x=\varrho-\ro$ and $y=\sigma-\frac\pi2$, as in Lemma~\ref{lem:lin}. If $\mu<\mu_*$ the linear flow is a focus: the polar angle is unbounded along its orbits, hence also along the orbits of \eqref{eq:S} that converge to $P_+$, and $x$ changes sign infinitely often. If $\mu\ge\mu_*$ the eigenvalues $\lambda$ are real and negative and the eigenvectors are the multiples of $(1,-\lambda)$, which are transverse to $\{x=0\}$. Every non-constant orbit of the linear flow is tangent at the origin to an eigendirection; this is also true when $\mu=\mu_*$, where the eigenvalue is double, $A$ is not diagonalisable and there is only one eigendirection. Hence every orbit of \eqref{eq:S} that converges to $P_+$ is tangent at $P_+$ to an eigendirection, and $x$ has eventually a constant sign.
\end{proof}

\begin{proposition}[Congruence]\label{prop:congpos}
Let $\kappa>0$, $\kappa\neq4\tau^2$, and fix $a\in\R$ and $\mu\neq0$. Two surfaces $\Sigma_{\varrho_*}$ and $\Sigma_{\varrho_*'}$ of Theorem~\ref{thm:pos} with $\varrho_*\ne\varrho_*'$ are congruent if and only if $\varrho_*'=\rk-\varrho_*$ and either $\tau=0$ or $a=2\tau/\kappa$.
\end{proposition}

\begin{proof}
Since $\kappa\ne4\tau^2$, every Killing field of $\E$ belongs to $\mathfrak k$, and every isometry $\phi$ of $\E$ satisfies $\phi_*\xi=\delta\,\xi$ with $\delta=\pm1$ and induces an isometry $\bar\phi$ of $\Sp^2(\kappa)$ \cite{Da}. The mean curvature of $\Sigma_{\varrho_*}$ is not constant (Theorem~\ref{thm:cmc}(b)), so $\Sigma_{\varrho_*}$ is not an open subset of an orbit of a group of dimension at least two, and by Steps~3 and~4 of the proof of Proposition~\ref{prop:normaliser} the Killing fields tangent to $\Sigma_{\varrho_*}$ are the multiples of $Y$.

Let $\phi(\Sigma_{\varrho_*})=\Sigma_{\varrho_*'}$. Then $\phi_*Y$ is tangent to $\Sigma_{\varrho_*'}$, so $\phi_*Y=c\,Y$, and $\bar\phi$ preserves the set of the two zeros of $\pi_*Y$. Thus either $\varrho\circ\phi=\varrho$, or $\varrho\circ\phi=\rk-\varrho$, and in both cases $\phi$ maps $\partial_\varrho=\operatorname{grad}\varrho$ to $\pm\partial_\varrho$. By \eqref{eq:N}, $\Phi=-s(\varrho)\,\la\partial_\varrho,N\ra$, so the zero set of $\Phi$ is the set of the points of the surface, outside $F_0\cup F_\kappa$, at which $\partial_\varrho$ is tangent to it, and $\phi$ maps the zero set of $\Phi$ on $\Sigma_{\varrho_*}$ onto that of $\Sigma_{\varrho_*'}$. By Theorem~\ref{thm:pos} this set is the orbit of $Y$ at distance $\varrho_*$ from $F_0$ if $0<\varrho_*<\rk$, and it is empty for $\Sigma_0$ and $\Sigma_{\rk}$, which meet $F_0$ and $F_\kappa$ respectively. Hence $\varrho_*'=\varrho_*$ in the first case and $\varrho_*'=\rk-\varrho_*$ in the second.

Suppose that $\phi$ exchanges $F_0$ and $F_\kappa$. By \eqref{eq:productsgen}, $|\partial_\theta+c\,\xi|^2=s^2+(c-\tau m)^2$, and $m(\rk)=4/\kappa$, so the field of $\mathfrak k$ that projects to $\partial_\theta$ and vanishes on $F_\kappa$ is $R_\kappa=\partial_\theta+\frac{4\tau}\kappa\,\xi$. We have $\bar\phi_*\partial_\theta=\varepsilon\,\partial_\theta$ with $\varepsilon=\pm1$, and $\phi_*\partial_\theta$ vanishes on $F_\kappa$, so $\phi_*\partial_\theta=\varepsilon R_\kappa$ and $\phi_*Y=\varepsilon R_\kappa+a\delta\,\xi$. This is a multiple of $Y=R_\kappa+(a-\frac{4\tau}\kappa)\,\xi$ if and only if $a\delta=\varepsilon(a-\frac{4\tau}\kappa)$, that is, $\tau=0$ if $\delta=\varepsilon$, and $a=2\tau/\kappa$ if $\delta=-\varepsilon$.

Conversely, if $\tau=0$ the reflection $(\varrho,\theta,z)\mapsto(\rk-\varrho,\theta,z)$ is an isometry of $\Sp^2(\kappa)\times\R$ that preserves $\xi$ and $Y$. If $a=2\tau/\kappa$, let $\phi$ be the lift, with $\phi_*\xi=\xi$, of the rotation by $\pi$ of $\Sp^2(\kappa)$ about a point of the equator; then $\delta=1$, $\varepsilon=-1$, and $\phi_*Y=-Y$ by the computation above. In both cases the isometry maps the complete $Y$-invariant solitons with respect to $\mu\,\xi$ to surfaces of the same kind and $\varrho$ to $\rk-\varrho$, so it maps $\Sigma_{\varrho_*}$ to a surface congruent to $\Sigma_{\rk-\varrho_*}$.
\end{proof}

\begin{remark}[Hopf tubes]\label{rem:hopf}
For $\kappa=4$, Corollary~\ref{cor:cyl}(a) is \cite[Theorem~B]{RCS}. In general, in polar coordinates of $\Sp^2(\kappa)$, a curve is a soliton of the CSF for the rotation $\alpha\,\partial_\theta$ if and only if $\varrho'=\cos\sigma$, $\sigma'=\alpha\,s(\varrho)\cos\sigma-\ct(\varrho)\sin\sigma$, which is \eqref{eq:S} with $\mu q$ replaced by $\alpha s$; here $\Phi'=\alpha s^2\cos^2\sigma$. Lemmas~\ref{lem:omega}--\ref{lem:lin} and Proposition~\ref{prop:axis} apply verbatim, with $\hat q$ replaced by $s(\ro)=1/\sqrt\kappa$, and give the statements of Corollary~\ref{cor:cyl}(a): the linearisation at the equator is $\lambda^2+(\alpha/\sqrt\kappa)\lambda+\kappa$, a focus exactly when $\alpha<2\kappa$. For $\kappa=4$ this is the threshold $\alpha_*=8$ of \cite{RCS}.
\end{remark}

\begin{figure}[t]
\centering
\includegraphics[width=0.8\textwidth]{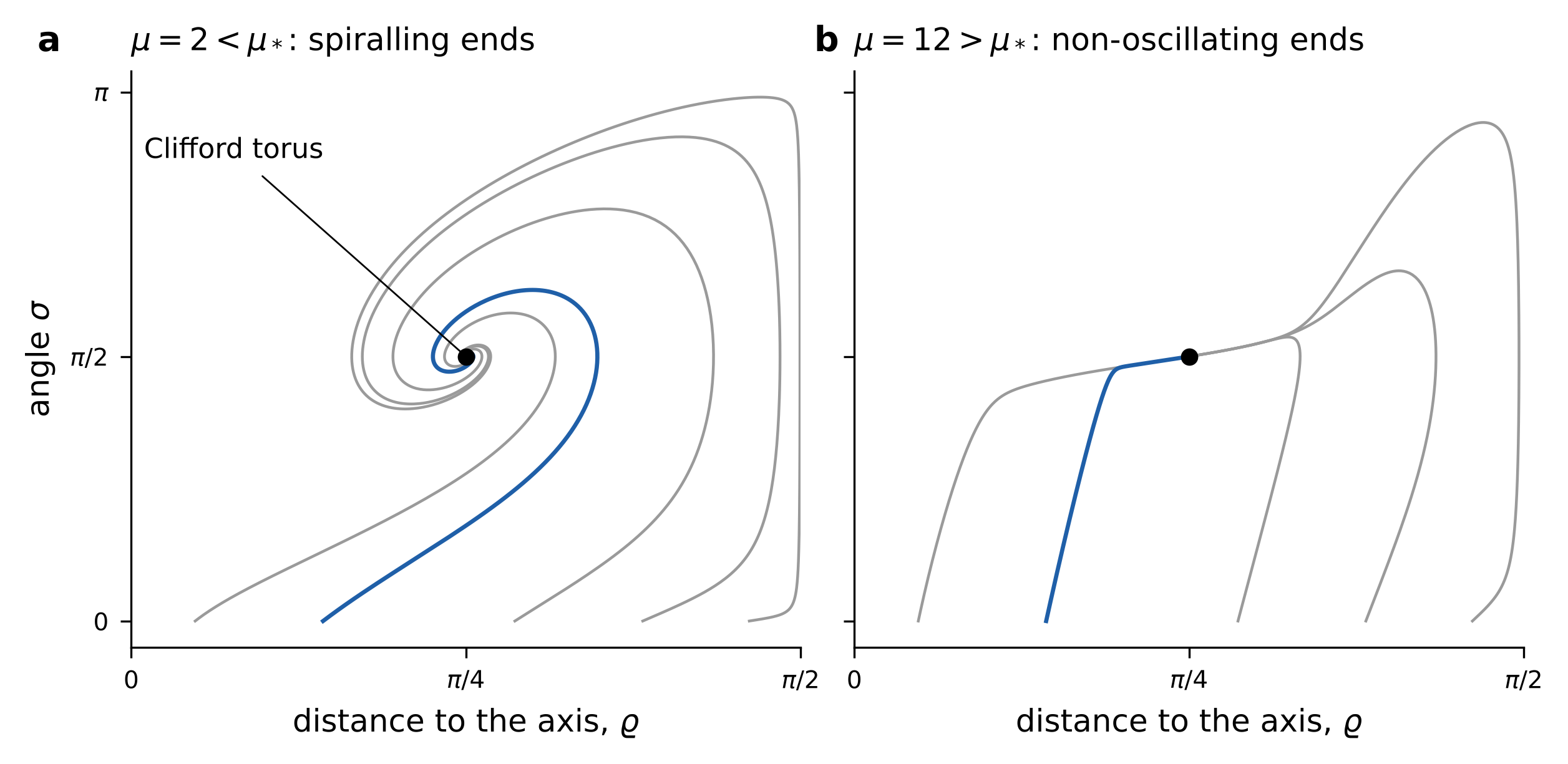}
\caption{Orbits of the system \eqref{eq:S} for $\kappa=4$, $\tau=0.6$, $a=0$ (a Berger sphere, rotational solitons), starting at $(\varrho_*,0)$ for five values of $\varrho_*$. The dot is the equilibrium $P_+$, the Clifford torus. Here $\mu_*=2\sqrt{\kappa+4\tau^2}\approx4.66$. (a) $\mu=2$: a focus. (b) $\mu=12$: a node.}\label{fig:pos}
\end{figure}

\section{The elliptic class for \texorpdfstring{$\kappa\le0$}{kappa<=0}}\label{sec:neg}

The main result of this section is the following.

\begin{theorem}[Elliptic class, $\kappa\le0$]\label{thm:neg}
Let $\kappa\le0$, $(\kappa,\tau)\neq(0,0)$, $a\in\R$ and $\mu>0$. Up to congruence, the complete rotational or helicoidal solitons of pitch $a$ and speed $\mu$ in $\E$ form a one-parameter family $\{\Sigma_d\}_{d\ge0}$, where $d$ is the distance from $\Sigma_d$ to the axis $F_0$. Moreover:
\begin{enumerate}[label=\textup{(\roman*)}]
\item Each $\Sigma_d$ is complete and properly immersed; $\Phi$ is strictly increasing along its profile, from $-\infty$ to $+\infty$ (from $0$ to $+\infty$ for the bowl).
\item $\Sigma_0$ is the only soliton meeting the axis. If $a=0$ it is an entire vertical graph over $\M$ meeting $F_0$ orthogonally (a \emph{bowl}); if $a\neq0$ it contains $F_0$.
\item For $d>0$, the distance to the axis has a unique critical point along the profile of $\Sigma_d$, a minimum, and $\Sigma_d$ has two ends.
\item Along every end, $\varrho\to\infty$ and the angle $\sigma$ of the profile converges (modulo $\pi$) to $\sigma_\infty\in(0,\pi/2)$, where
\[
\tan\sigma_\infty=\frac{\mu}{\sqrt{4\tau^2-\kappa}}\quad\text{if }\kappa<0,\qquad \tan\sigma_\infty=\frac{\mu}{|\tau|}\quad\text{if }\kappa=0 .
\]
Consequently $H\to\mu\sqrt{-\kappa}/\sqrt{4\tau^2-\kappa+\mu^2}$ if $\kappa<0$, and $H=\mu\big(\sqrt{\tau^2+\mu^2}\,\varrho\big)^{-1}(1+o(1))\to0$ if $\kappa=0$.
\item If $a=0$, every $\Sigma_d$ is embedded. Each end is a vertical graph $z=u(\varrho)$ with
\[
u'(\varrho)=\mu\,\frac{s(\varrho)}{s'(\varrho)}\,(1+o(1)),
\]
that is, $u\sim\mu\varrho^2/2$ in $\Nil$ and $u\sim(\mu/\sqrt{-\kappa})\,\varrho$ when $\kappa<0$, for every $\tau$; for $d>0$ the two ends of $\Sigma_d$ are graphs over the exterior of the disc of radius $d$, one above the other.
\end{enumerate}
\end{theorem}

For $\kappa=0$ these are the bowl, the translating catenoids and the helicoidal translators of $\Nil$ found by Pipoli \cite{Pi}; for $\tau=0$ and $\kappa<0$ they are the rotational translators of $\Hy^2\times\R$ of Bueno \cite{Bu18} and the rotators--translators of \cite{LRS-H2R}. The limit angle is not continuous at $\kappa=0$: $\mu/\sqrt{4\tau^2-\kappa}\to\mu/(2|\tau|)$ as $\kappa\to0^-$, whereas the value in $\Nil$ is $\mu/|\tau|$. For $a\neq0$ the surfaces $\Sigma_d$ are properly immersed, and we do not determine whether they are embedded. The expansion of the ends is refined in Proposition~\ref{prop:asym}.

\begin{remark}[Congruence]\label{rem:congr}
The surfaces $\Sigma_d$, $d\ge0$, are pairwise non-congruent. Indeed, $\Sigma_d$ is not an orbit of a two-dimensional group, because its mean curvature is not constant (Theorem~\ref{thm:cmc}(b)), so by the proof of Proposition~\ref{prop:normaliser} the Killing fields tangent to $\Sigma_d$ are the multiples of $Y$. Since $\kappa\neq4\tau^2$, every isometry $\phi$ of $\E$ preserves the fibration and $\mathfrak k$. If $\phi(\Sigma_d)=\Sigma_{d'}$, then $\phi_*Y$ is tangent to $\Sigma_{d'}$, hence a multiple of $Y$; so the isometry induced by $\phi$ on $\M$ fixes the fixed point of the rotations $\pi_*Y$, $\phi$ preserves the axis $F_0$ and the distance to it, and $d=d'$. The same argument applies to the families $W_d$ of Theorems~\ref{thm:parscrew} and~\ref{thm:hyp} once the pitch is fixed, with the distance to the axis replaced by the function $\varrho$, respectively $|\varrho|$.
\end{remark}

We now turn to the proof.
Let $\kappa\le0$, $(\kappa,\tau)\neq(0,0)$ and $\mu>0$. Now $\ct>0$ on $(0,\infty)$ and \eqref{eq:S} has no equilibria.

\begin{lemma}\label{lem:end}
Let $(\varrho,\sigma)$ be a solution of \eqref{eq:S} with $\cos\sigma(t_0)\ge0$ and $\varrho(t_0)>0$. Then it is defined for all $t\ge t_0$, $\cos\sigma>0$ for $t> t_0$, $\varrho\to\infty$, and the lift of $\sigma$ with values in $(-\frac\pi2,\frac\pi2)$ converges to the number $\sigma_\infty\in(0,\frac\pi2)$ of Theorem~\ref{thm:neg}(iv).
\end{lemma}

\begin{proof}
By Lemma~\ref{lem:crit} every critical point of $\varrho$ is a strict minimum, so $\varrho$ has no critical point after $t_0$ and $\cos\sigma>0$ on $(t_0,t_+)$. On $\{\varrho\ge\varrho(t_0)\}$ the right-hand side of \eqref{eq:S} is bounded, so $t_+=\infty$. If $\varrho$ were bounded, the $\omega$-limit set would be an invariant subset of $\{\varrho=\lim\varrho\}\subset\{\cos\sigma=0\}$, which is impossible since there are no equilibria. Hence $\varrho\to\infty$.

Write \eqref{eq:S} as
\begin{equation}\label{eq:Rform}
\sigma'=R(\varrho)\,\sin\big(\sigma_\star(\varrho)-\sigma\big),\qquad R=\sqrt{\mu^2q^2+\ct^2},\qquad \tan\sigma_\star=\frac{\mu q}{\ct},\quad \sigma_\star\in(0,\tfrac\pi2).
\end{equation}

\emph{Case $\kappa<0$.} Let $k=\sqrt{-\kappa}$. As $\varrho\to\infty$, $\ct\to k$ and $m/s\to2/k$, so $(a-\tau m)/s\to-2\tau/k$ and $q\to q_\infty=k/\sqrt{k^2+4\tau^2}$. Thus $R\to R_\infty>0$ and $\sigma_\star\to\sigma_\infty$ with $\tan\sigma_\infty=\mu q_\infty/k=\mu/\sqrt{4\tau^2-\kappa}$. Fix $\epsilon>0$ small and $t_1$ such that $|\sigma_\star-\sigma_\infty|<\epsilon$ and $R>R_\infty/2$ for $t\ge t_1$. If $\sigma\ge\sigma_\infty+2\epsilon$, then $\sigma_\star-\sigma\in(-\frac\pi2,-\epsilon)$ and $\sigma'\le-\frac{R_\infty}2\sin\epsilon$. If $\sigma\le\sigma_\infty-2\epsilon$, then $\sigma_\star-\sigma\in(\epsilon,\sigma_\infty+\epsilon+\frac\pi2)$, an interval whose closure lies in $(0,\pi)$, and $\sigma'\ge c_\epsilon>0$. Hence $\sigma$ enters $(\sigma_\infty-2\epsilon,\sigma_\infty+2\epsilon)$ in finite time and stays there.

\emph{Case $\kappa=0$, $\tau\neq0$.} Now $\ct=1/\varrho$ and $q=\varrho\,\big(\varrho^2+(a-\tau\varrho^2)^2\big)^{-1/2}$, so $\varrho\,q\to1/|\tau|$ and $\varrho R\to R_\infty>0$, $\sigma_\star\to\sigma_\infty$ with $\tan\sigma_\infty=\mu/|\tau|$. In the parameter $\varsigma=\int dt/\varrho$, which tends to infinity because $\varrho\le\varrho(t_0)+t-t_0$, equation \eqref{eq:Rform} becomes $d\sigma/d\varsigma=\varrho R\sin(\sigma_\star-\sigma)$, and the previous argument applies.
\end{proof}

\begin{proof}[Proof of Theorem~\ref{thm:neg}]
Let $\Gamma$ be an orbit of \eqref{eq:S}, defined on its maximal interval. By Lemma~\ref{lem:crit}, $\varrho$ has at most one critical point along $\Gamma$, a strict minimum.

If $\varrho$ has a critical point, with value $d>0$, then after a reversal $\sigma=\frac\pi2$ there, so $\Gamma$ is the orbit $\Gamma_d$ through $(d,\frac\pi2)$. Lemma~\ref{lem:end}, applied to $\Gamma_d$ and to its reversal, shows that $\Gamma_d$ is defined on $\R$ and that both ends satisfy (iv). If $\varrho$ has no critical point, then after a reversal $\varrho$ is increasing; in backward time $\varrho$ decreases to a limit $\varrho_1\ge0$, and $\varrho_1>0$ is excluded as in the proof of Lemma~\ref{lem:end}. Hence $\Gamma=\Gamma_0$ by Proposition~\ref{prop:axis}, and its forward end satisfies (iv) by Lemma~\ref{lem:end}. This proves the classification, (ii), (iii) and the first part of (iv). By Lemma~\ref{lem:complete} these are all the complete solitons; they are properly immersed because $\varrho\to\infty$ along both ends of the profile. Since $\Phi=s\sin\sigma$ with $\sin\sigma\to\pm\sin\sigma_\infty$ at the two ends, and $\Phi$ is strictly increasing as in Lemma~\ref{lem:omega}, we get (i).

The limits of $H=\mu q\cos\sigma$ in (iv) follow, when $\kappa=-k^2<0$, from
\[
q\to\frac{k}{\sqrt{k^2+4\tau^2}},\qquad \cos\sigma_\infty=\frac{\sqrt{4\tau^2+k^2}}{\sqrt{4\tau^2+k^2+\mu^2}},
\]
and from $q=(|\tau|\varrho)^{-1}(1+o(1))$, $\cos\sigma_\infty=|\tau|/\sqrt{\tau^2+\mu^2}$ when $\kappa=0$.

(v) Let $a=0$, so that $\zeta=z$. Along an end, $\varrho$ is a strictly monotone parameter and the end is the graph $z=u(\varrho)$ with, by \eqref{eq:gauge},
\[
u'(\varrho)=\frac{\tan\sigma}{q}\longrightarrow\ \frac{\tan\sigma_\infty}{q_\infty}=\frac\mu k\quad(\kappa<0),\qquad \frac{u'(\varrho)}{\varrho}=\frac{\tan\sigma}{\varrho q}\longrightarrow\mu\quad(\kappa=0);
\]
in both cases $u'=\mu\,(s/s')(1+o(1))$. By Proposition~\ref{prop:axis}, $\Sigma_0$ is the entire graph of $u$ over $\M$, hence embedded. For $d>0$ the two ends of $\Gamma_d$ are graphs $u_\pm$ over $(d,\infty)$ with $u_+(d)=u_-(d)$, whose angles $\sigma_\pm\in(-\frac\pi2,\frac\pi2)$ both solve the scalar equation $d\sigma/d\varrho=\mu q-\ct\tan\sigma$, with $\sigma_+\to\frac\pi2$ and $\sigma_-\to-\frac\pi2$ as $\varrho\to d$. By uniqueness $\sigma_-<\sigma_+$ on $(d,\infty)$, so $u_-'<u_+'$ and $u_-<u_+$: the profile is embedded, and so is $\Sigma_d$.
\end{proof}

\begin{figure}[t]
\centering
\includegraphics[width=0.8\textwidth]{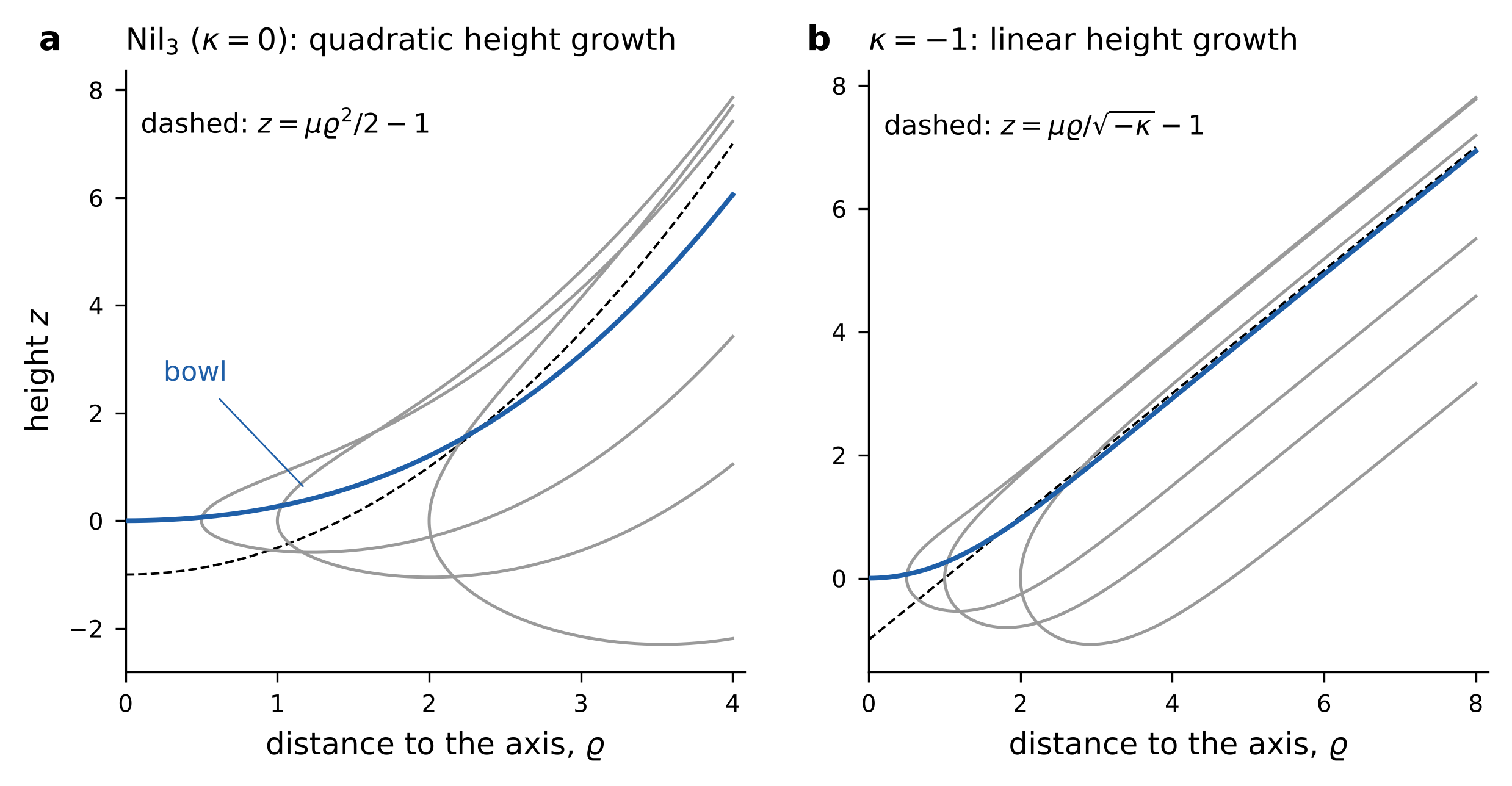}
\caption{Profiles of the rotational solitons of Theorem~\ref{thm:neg} for $\mu=1$, $\tau=\frac12$, $a=0$: the bowl $\Sigma_0$ (dark) and $\Sigma_d$ for $d=0.5,1,2$ (grey), normalised to start at height $0$. (a) $\Nil$. (b) $\kappa=-1$. The dashed curves show the growth predicted by Theorem~\ref{thm:neg}(v).}\label{fig:neg}
\end{figure}

\subsection{Refined asymptotics of the ends}
We now make Theorem~\ref{thm:neg}(iv)--(v) quantitative. We use the following elementary fact.

\begin{lemma}\label{lem:decay}
Let $\beta,\gamma>0$ and let $e(\varsigma)\to0$ be a solution of $e'=-\beta e+\phi(\varsigma)+r(\varsigma,e)$ on $[\varsigma_0,\infty)$, where $|\phi|\le Ce^{-\gamma\varsigma}$ and $|r|\le Ce^2$. Then $e=O(e^{-\min\{\beta,\gamma\}\varsigma})$ if $\beta\ne\gamma$, and $e=O(\varsigma e^{-\beta\varsigma})$ if $\beta=\gamma$.
\end{lemma}

\begin{proof}
Fix $\delta\in(0,\beta/2)$. For $\varsigma$ large, $|r|\le\delta|e|$, so $|e|'\le-(\beta-\delta)|e|+Ce^{-\gamma\varsigma}$ and $e=O(e^{-\eta\varsigma})$ with $\eta=\min\{\beta-\delta,\gamma\}$, possibly after decreasing $\delta$. Then $r=O(e^{-2\eta\varsigma})$ with $2\eta>\min\{\beta,\gamma\}$ for $\delta$ small, and the variation of constants formula $e(\varsigma)=e^{-\beta(\varsigma-\varsigma_0)}e(\varsigma_0)+\int_{\varsigma_0}^\varsigma e^{-\beta(\varsigma-t)}(\phi+r)\,dt$ gives the claim.
\end{proof}

\begin{proposition}[Asymptotics of the ends]\label{prop:asym}
Let $\kappa\le0$, $(\kappa,\tau)\ne(0,0)$, $\mu>0$, and consider an end of a soliton $\Sigma_d$ of Theorem~\ref{thm:neg}, with angle $\sigma(\varrho)\in(-\frac\pi2,\frac\pi2)$.
\begin{enumerate}[label=\textup{(\roman*)}]
\item If $\kappa<0$, then $\sigma-\sigma_\infty=O(e^{-k\varrho})$, where $k=\sqrt{-\kappa}$. If moreover $a=0$, there is a constant $c$ such that
\[
u(\varrho)=\frac{\mu}{k}\,\varrho+c+O(e^{-k\varrho}),
\]
and for $d>0$ the vertical distance $u_+-u_-$ between the two ends of $\Sigma_d$ increases to a finite limit: the two ends are asymptotic to two parallel copies of the same cone-like graph.
\item \textup{(Compare \cite[Theorem~1.1]{Pi}.)} If $\kappa=0$, let $\chi=1+\mu^2/\tau^2$. Then
\[
\sigma-\sigma_\infty=\begin{cases}O(\varrho^{-2}),&\mu>|\tau|,\\ O(\varrho^{-2}\log\varrho),&\mu=|\tau|,\\ O(\varrho^{-\chi}),&\mu<|\tau|.\end{cases}
\]
If moreover $a=0$ and $d>0$, the angles of the two ends of $\Sigma_d$ satisfy $\sigma_+-\sigma_-=C\varrho^{-\chi}(1+o(1))$ with $C>0$, and the vertical distance between the two ends satisfies
\[
u_+-u_-\ \begin{cases}\text{converges to a finite limit},&\mu>|\tau|,\\[2pt] \sim C\chi|\tau|\,\log\varrho,&\mu=|\tau|,\\[2pt] \sim\dfrac{C\chi|\tau|}{2-\chi}\,\varrho^{\,1-\mu^2/\tau^2},&\mu<|\tau|.\end{cases}
\]
\end{enumerate}
\end{proposition}

\begin{proof}
Along an end, $d\sigma/d\varrho=\mu q-\ct\tan\sigma$, and $\sigma\to\sigma_\infty<\frac\pi2$ by Lemma~\ref{lem:end}.

(i) Let $k=\sqrt{-\kappa}$. We have $\ct=k+O(e^{-2k\varrho})$ and $q=q_\infty+O(e^{-k\varrho})$, because $m/s=\frac2k\tanh\frac{k\varrho}2$ and $a/s=O(e^{-k\varrho})$. Hence $e=\sigma-\sigma_\infty$ satisfies $de/d\varrho=-\chi_0e+\phi+r$ with $\chi_0=k\sec^2\sigma_\infty>k$, $\phi=O(e^{-k\varrho})$ and $r=O(e^2)$, and Lemma~\ref{lem:decay}, with $\beta=\chi_0>\gamma=k$, gives $e=O(e^{-k\varrho})$. If $a=0$, then $u'=\tan\sigma/q=\mu/k+O(e^{-k\varrho})$, which integrates to the expansion of $u$. For the two ends, $\Delta=\sigma_+-\sigma_->0$ satisfies $d\Delta/d\varrho=-\ct(\tan\sigma_+-\tan\sigma_-)=-(\chi_0+\epsilon(\varrho))\Delta$ with $\epsilon=O(e^{-k\varrho})$, so $\Delta=C'e^{-\chi_0\varrho}(1+o(1))$, and $(u_+-u_-)'=(\tan\sigma_+-\tan\sigma_-)/q>0$ is integrable.

(ii) The argument is the same in the variable $\varsigma=\log\varrho$, in which $d\sigma/d\varsigma=\mu\varrho q-\tan\sigma$ and $\varrho\,q=|\tau|^{-1}+O(e^{-2\varsigma})$: now $de/d\varsigma=-\chi e+O(e^{-2\varsigma})+O(e^2)$ with $\chi=\sec^2\sigma_\infty$, and Lemma~\ref{lem:decay} with $\gamma=2$ gives the three cases, since $\chi>2$ if and only if $\mu>|\tau|$. As in (i), $\Delta=\sigma_+-\sigma_-=C\varrho^{-\chi}(1+o(1))$ with $C>0$, and if $a=0$ then $(u_+-u_-)'=(\tan\sigma_+-\tan\sigma_-)/q=C\chi|\tau|\,\varrho^{1-\chi}(1+o(1))$, which is integrable exactly when $\chi>2$. These are the three regimes of the expansions of the ends obtained by Pipoli in \cite[Theorem~1.1]{Pi}.
\end{proof}

\begin{remark}[Comparison with \cite{Pi}]
In \cite{Pi} the vertical field has length $\sqrt\lambda$ for a parameter $\lambda>0$, and the translators have unit vertical speed; this is $\tau=\sqrt\lambda/2$ and $\mu=1$ in our notation. The resonance $\mu=|\tau|$ is then $\lambda=4$, the value that separates the three asymptotic expansions of \cite[Theorem~1.1]{Pi}, and the exponent $1-\mu^2/\tau^2$ is the exponent $1-4/\lambda$ that appears there for $\lambda>4$.
\end{remark}

\begin{remark}[The Euclidean and round cases]
For $(\kappa,\tau)=(0,0)$ the system \eqref{eq:S} is that of the rotational translators of $\R^3$ \cite{CSS} ($a=0$) and of the helicoidal rotators--translators of \cite{Ha2} ($a\ne0$); there $q\to1$, $\sigma\to\frac\pi2$, and Theorem~\ref{thm:neg}(iv) does not apply. For $\kappa=4\tau^2$ the space is a round sphere and Theorem~\ref{thm:pos} concerns the Killing fields that commute with the Hopf field; compare \cite{MMRS}.
\end{remark}

\section{The translation class in \texorpdfstring{$\Nil$}{Nil3}}\label{sec:trans}
Let $\kappa=0$ and $\tau\ne0$; changing $z$ into $-z$ we assume $\tau>0$. By Lemma~\ref{lem:types} and Proposition~\ref{prop:normaliser}, it suffices to consider $Y=\partial_\theta$ in the model
\[
g=d\varrho^2+d\theta^2+(dz-2\tau\varrho\,d\theta)^2
\]
and $X=p\,\xi+b\,\partial_\theta$, with speed $\mu=p$. Here $f\equiv1$ and $q=(1+4\tau^2\varrho^2)^{-1/2}$, and \eqref{eq:S} is
\begin{equation}\label{eq:Strans}
\varrho'=\cos\sigma,\qquad\sigma'=\frac{\mu\cos\sigma}{\sqrt{1+4\tau^2\varrho^2}} .
\end{equation}
Let
\[
G(\varrho)=\frac{\operatorname{arcsinh}(2\tau\varrho)}{2\tau},\qquad G^{-1}(w)=\frac{\sinh(2\tau w)}{2\tau}.
\]

\begin{proposition}[Pipoli \cite{Pi}]\label{thm:trans}
Let $\Sigma$ be a complete connected soliton of $\Nil=\mathbb E(0,\tau)$, $\tau>0$, with respect to $X\in\mathfrak k$, invariant under a one-parameter group generated by a field $Y\in\mathfrak k$ of translation type. Suppose that $X$ is not a multiple of $Y$ and that $\Sigma$ is not a vertical plane. Then, up to an isometry, $Y=\partial_\theta$, $X\equiv\mu\,\xi$ modulo $Y$ with $\mu>0$, and $\Sigma$ is one of the surfaces $\Sigma_c$, $c\ge0$, given in the model above by
\begin{equation}\label{eq:Sigmac}
\varrho=\frac{\sinh(2\tau w)}{2\tau},\qquad z=\int_c^w\cosh^2(2\tau v)\,\tan\big(\mu(v-c)\big)\,dv,\qquad |w-c|<\frac{\pi}{2\mu},\quad \theta\in\R .
\end{equation}
Along the profile, $\sigma=\mu\,(G(\varrho)-c)$ and $H=\mu\cos\sigma\,(1+4\tau^2\varrho^2)^{-1/2}>0$. The surface $\Sigma_c$ is a complete, properly embedded graph over the slab $\varrho_-<\varrho<\varrho_+$, $\varrho_\pm=G^{-1}(c\pm\frac{\pi}{2\mu})$, of width
\[
\varrho_+-\varrho_-=\frac{1}{\tau}\,\cosh(2\tau c)\,\sinh\frac{\pi\tau}{\mu} ,
\]
and it is asymptotic to the minimal vertical planes $\{\varrho=\varrho_\pm\}$. Different values of $c\ge0$ give non-congruent surfaces, and as $\tau\to0$ the surface $\Sigma_c$ converges to the grim reaper cylinder $z=-\frac1\mu\log\cos(\mu(\varrho-c))$ of $\R^3$.
\end{proposition}

\begin{proof}
The translators invariant under a group of left translations were found in \cite[Theorem~1.1]{Pi}; we only indicate how the statement follows from \eqref{eq:S}. By Lemma~\ref{lem:types} we may take $Y=\partial_\theta$. In Proposition~\ref{prop:normaliser}, case (b) does not occur and in case (c) $\Sigma$ is a vertical plane, so we are in case (a) and $\Sigma$ is described by \eqref{eq:Strans}, with $\mu>0$ by Lemma~\ref{lem:sym}(b). The points with $\cos\sigma=0$ are equilibria, the vertical planes. On any other orbit, after a reversal, $\cos\sigma>0$, $\varrho$ is a parameter and $d\sigma/d\varrho=\mu\,G'(\varrho)$, so $\sigma=\mu(G(\varrho)-c)$ on the maximal interval $(\varrho_-,\varrho_+)$ where $|\sigma|<\frac\pi2$. With $w=G(\varrho)$ we have $d\varrho=\cosh(2\tau w)\,dw$ and $1/q=\cosh(2\tau w)$, so $dz=\tan\sigma\,q^{-1}d\varrho$ is \eqref{eq:Sigmac}; the width follows from $\sinh A-\sinh B=2\cosh\frac{A+B}2\sinh\frac{A-B}2$. Near $\varrho_\pm$ the function $\cos\sigma$ vanishes to first order, so the arc length and the height of the profile diverge logarithmically, which gives completeness and the asymptotic planes. The isometry $(\varrho,\theta,z)\mapsto(-\varrho,-\theta,z)$ exchanges $\Sigma_c$ and $\Sigma_{-c}$, and the width of the slab, which is invariant under isometries and increasing in $c\ge0$, distinguishes the surfaces. The limit $\tau\to0$ is immediate, since $G(\varrho)\to\varrho$.
\end{proof}

\begin{remark}
In \cite{Pi} the groups of left translations are indexed by a pitch $c'\ge0$ and each of them has exactly one invariant translator; here, by Lemma~\ref{lem:types}, the pitch is normalised to zero and appears as the position $c$ of the profile. With $\tau=\sqrt\lambda/2$ and $\mu=1$, the width above is the width $\frac{2}{\sqrt\lambda}\sqrt{1+\lambda c'^2}\,\sinh(\pi\sqrt\lambda/2)$ of \cite{Pi} when $\sinh(2\tau c)=\sqrt\lambda\,c'$. In contrast with the grim reaper cylinders of $\R^3$, which are all congruent for a given speed, the surfaces $\Sigma_c$ form a genuine one-parameter family.
\end{remark}

\section{The parabolic class}\label{sec:par}

\subsection{Pitch zero: a flat orbit space}\label{sec:parhyp}
Let $\kappa=-k^2$ with $k>0$. In the parabolic model of Lemma~\ref{lem:unified},
\begin{equation}\label{eq:parmodel}
g=d\varrho^2+e^{2k\varrho}\,d\theta^2+\Big(dz-\frac{2\tau}{k}\,e^{k\varrho}\,d\theta\Big)^2 ,
\end{equation}
the curves $\{\varrho=\mathrm{const}\}$ of the base are the horocycles centred at a point $\omega$ of the ideal boundary, which corresponds to $\varrho\to-\infty$. The maps $(\varrho,\theta,z)\mapsto(\varrho+\epsilon,e^{-k\epsilon}\theta,z)$ preserve $e^{k\varrho}d\theta$, hence they are isometries of \eqref{eq:parmodel}. They are generated by the Killing field
\begin{equation}\label{eq:D}
D=\partial_\varrho-k\,\theta\,\partial_\theta,\qquad [D,\partial_\theta]=k\,\partial_\theta,\qquad[D,\xi]=0,
\end{equation}
which is the lift, horizontal along the vertical plane $\{\theta=0\}$, of the field of the hyperbolic translations along the geodesic $\{\theta=0\}$ of the base; in the notation of Theorem~\ref{thm:cmc}(a), $\pi_*\partial_\theta=P$ and $\pi_*D=-\Xi$. A direct computation shows that
\[
\Theta=\Big(\theta^2-\frac{e^{-2k\varrho}}{k^2}\Big)\partial_\theta-\frac{2\theta}{k}\,\partial_\varrho-\frac{4\tau}{k^3}\,e^{-k\varrho}\,\partial_z
\]
is also a Killing field, so that $\mathfrak k=\mathrm{span}\{\xi,\partial_\theta,D,\Theta\}$.

A field of $\mathfrak k$ of parabolic type is, up to an isometry and a constant factor, $Y=\partial_\theta+a\,\xi$ (Lemma~\ref{lem:types}). The flow of $D$ multiplies $\partial_\theta$ by a positive constant and fixes $\xi$, so only the alternative $a=0$ or $a\neq0$ and, when $\tau\ne0$, the sign of $a\tau$, are invariant; the case $a=0$ is characterised by $\la Y,\xi\ra\to0$ at $\omega$. By \eqref{eq:D}, $D$ normalises $Y$ if and only if $a=0$: this is the exceptional situation (b) of Proposition~\ref{prop:normaliser}. In this subsection $a=0$. Then
\[
q\equiv q_\infty:=\frac{k}{\sqrt{k^2+4\tau^2}},
\]
and the orbit space of $Y=\partial_\theta$ is the plane $Q$ with coordinates $(\varrho,z)$ and the \emph{flat} metric $d\varrho^2+q_\infty^2\,dz^2$. We denote by $\Pi_m$, $m\in\R$, the surfaces
\[
\Pi_m=\Big\{z=\frac mk\,\varrho+c\Big\},\qquad c\in\R,
\]
whose profiles are the non-vertical lines of $Q$; the vertical lines are the profiles of the horocylinders $\{\varrho=c\}$.

\begin{theorem}[Parabolic class, pitch zero]\label{thm:par0}
Let $\kappa=-k^2<0$, let $Y=\partial_\theta$ in the model \eqref{eq:parmodel}, and let
\[
X=\alpha\,\xi+\gamma\,D+\beta\,Y,\qquad\alpha,\beta,\gamma\in\R .
\]
A $Y$-invariant surface is a soliton with respect to $X$ if and only if its profile is a translating soliton of the curve shortening flow of the flat plane $Q$ with velocity
\[
V=(k+\gamma)\,\partial_\varrho+\alpha\,\partial_z,\qquad |V|^2=(k+\gamma)^2+\alpha^2q_\infty^2,
\]
that is, the curvature of the profile equals $\la V,\nu\ra$. Consequently:
\begin{enumerate}[label=\textup{(\roman*)}]
\item If $V=0$, that is, $X=-kD+\beta Y$, the $Y$-invariant solitons are the surfaces $\Pi_m$, $m\in\R$, and the horocylinders.
\item If $V\ne0$, the complete $Y$-invariant solitons are: the surfaces whose profiles are the lines parallel to $V$, namely the $\Pi_m$ with $m=\alpha k/(k+\gamma)$ if $\gamma\ne-k$ and the horocylinders if $\gamma=-k$; and the surfaces whose profiles are the grim reapers of $Q$ that translate with velocity $V$. In the orthonormal coordinates $(\varrho,q_\infty z)$ of $Q$, with $V=|V|(\cos\vartheta_0,\sin\vartheta_0)$, these are the curves
\[
(\varrho,q_\infty z)=(\varrho_0,q_\infty z_0)+\frac1{|V|}\Big[-\log\cos w\,(\cos\vartheta_0,\sin\vartheta_0)+w\,(-\sin\vartheta_0,\cos\vartheta_0)\Big],\qquad|w|<\frac\pi2 .
\]
For a given $X$ they are all congruent, by the flows of $\xi$ and $D$.
\item The solitons of \textup{(ii)} over grim reapers are complete, properly embedded and homeomorphic to a plane. Each of them lies between two solitons of \textup{(ii)} over parallel lines, whose profiles are at distance $\pi/|V|$ in $Q$, and its profile is asymptotic to both lines.
\end{enumerate}
In particular, for $X=\mu\,\xi$ with $\mu>0$ we have $V=k\,\partial_\varrho+\mu\,\partial_z$, $\tan\vartheta_0=\mu/\sqrt{k^2+4\tau^2}=\tan\sigma_\infty$ and $|V|=k\sqrt{k^2+4\tau^2+\mu^2}/\sqrt{k^2+4\tau^2}$: the solitons are the surfaces $\Pi_\mu$ and one grim reaper surface, unique up to congruence, whose two ends go away from $\omega$ between two surfaces $\Pi_\mu$.
\end{theorem}

\begin{proof}
By Lemma~\ref{lem:orbit} and Proposition~\ref{prop:H} with $f=e^{k\varrho}$ and $a=0$, a $Y$-invariant surface has a profile in $Q$ with unit tangent $(\cos\sigma,\sin\sigma)$ in the orthonormal frame $e_1=\partial_\varrho$, $e_2=q_\infty^{-1}\partial_z$, the curvature of the profile with respect to $\nu=(-\sin\sigma,\cos\sigma)$ is $\sigma'$, and
\[
H=\sigma'+k\sin\sigma,\qquad\la\xi,N\ra=q_\infty\cos\sigma .
\]
The normal used there is $N=-\sin\sigma\,\partial_\varrho+\cos\sigma\,E$, where $E$ is the unit field orthogonal to $\partial_\varrho$ and $Y$ with $\la\xi,E\ra=q_\infty$. Since $D-\partial_\varrho=-k\theta\,Y$ is tangent to the surface, $\la D,N\ra=\la\partial_\varrho,N\ra=-\sin\sigma$. Hence
\[
H-\la X,N\ra=\sigma'+(k+\gamma)\sin\sigma-\alpha q_\infty\cos\sigma=\sigma'-\la V,\nu\ra ,
\]
because $V=(k+\gamma)e_1+\alpha q_\infty\,e_2$. This proves the first claim. The equation $\sigma'=\la V,\nu\ra$ reads $\sigma'=0$ if $V=0$, which gives (i), and $\sigma'=|V|\sin(\vartheta_0-\sigma)$ otherwise; its solutions are the lines parallel to $V$ and, by direct integration, the grim reapers written in (ii) \cite{Ha}. A line parallel to $V$ has slope $dz/d\varrho=\alpha/(k+\gamma)$ if $\gamma\neq-k$ and is vertical if $\gamma=-k$. The flows of $\xi$ and $D$ preserve the family of $Y$-invariant surfaces and the field $X$ modulo $Y$, and they induce on $Q$ the translations in $z$ and in $\varrho$; this gives the last claim of (ii).

(iii) The map $(\varrho,\theta,z)\mapsto(\varrho,z)$ is a submersion of $\E$ onto $Q$ whose fibres are the orbits of $Y$, and a $Y$-invariant surface is the preimage of its profile. The profile is a complete, properly embedded curve of $Q$, so the surface is properly embedded, hence complete, and homeomorphic to a plane. The grim reaper lies in the strip $|w|<\frac\pi2$ between two lines parallel to $V$ and is asymptotic to them. For $X=\mu\xi$ the values of $V$, $\vartheta_0$ and $|V|$ follow from $q_\infty=k/\sqrt{k^2+4\tau^2}$, and the ends of the grim reaper go in the direction of $V$, along which $\varrho\to+\infty$.
\end{proof}

For $X\in\R Y$ the theorem describes the minimal surfaces invariant under $Y$: their profiles are the horizontal lines (the surface $\Pi_0$) and the grim reapers of velocity $k\,\partial_\varrho$.

The surfaces $\Pi_m$ are the parabolic helicoids $P_{H,\kappa,\tau}$ of Dom\'inguez-V\'azquez and Manzano \cite[Section~2]{DVM}, where they are shown to be homogeneous, of constant mean curvature and of constant angle, and to be, with the vertical cylinders over curves of constant curvature and the slices, the only homogeneous surfaces of $\E$ when $\kappa\neq4\tau^2$. Thus parts (a) and (b) of the next proposition are contained in \cite{DVM}; we state them in the horocyclic model for later use. Part (c) is new.

\begin{proposition}[Homogeneous solitons]\label{prop:homog}
Let $\kappa=-k^2<0$.
\begin{enumerate}[label=\textup{(\alph*)}]
\item $\Pi_m$ is an orbit of the two-dimensional group generated by $\partial_\theta$ and $D+\frac mk\xi$. Every surface of the last type in Proposition~\ref{prop:normaliser}(c) is congruent to some $\Pi_m$.
\item $\Pi_m$ is an entire graph over $\Hy^2(\kappa)$ with constant mean curvature and constant angle,
\[
H=\frac{k\,m}{\sqrt{k^2+4\tau^2+m^2}},\qquad\la\xi,N\ra=\frac{k}{\sqrt{k^2+4\tau^2+m^2}} ,
\]
so that $H$ takes every value in $(-\sqrt{-\kappa},\sqrt{-\kappa})$.
\item $\Pi_m$ is a soliton with respect to $X\in\mathfrak k$ if and only if
\[
X=m\Big(1+\frac\gamma k\Big)\xi+\gamma\,D+\beta\,\partial_\theta,\qquad\gamma,\beta\in\R,
\]
except when $m=0$ and $\tau=0$, where $\Pi_0$ is a slice and every field of $\mathfrak k$ with no component along $\xi$ is tangent to it.
\end{enumerate}
\end{proposition}

\begin{proof}
(a) The function $z-\frac mk\varrho$ is annihilated by $\partial_\theta$ and by $D+\frac mk\xi$, which span the tangent plane of $\Pi_m$ at each point. Conversely, let $\mathfrak h\subset\mathfrak k$ be a two-dimensional subalgebra with $\xi\notin\mathfrak h$ that projects onto a Borel subalgebra of $\mathfrak{iso}(\Hy^2(\kappa))$. All Borel subalgebras are conjugate, so after an isometry $\mathfrak h=\mathrm{span}\{\partial_\theta+a\xi,\ D+b\,\xi\}$, and $[D+b\xi,\partial_\theta+a\xi]=k\,\partial_\theta\in\mathfrak h$ forces $a=0$. The orbits are then the surfaces $\Pi_m$ with $m=kb$.

(b) and (c). The profile of $\Pi_m$ is a line with $\tan\sigma=q_\infty m/k$, so $H=k\sin\sigma$ and $\la\xi,N\ra=q_\infty\cos\sigma$ have the stated values. Write $X=\alpha\xi+\gamma D+\beta\partial_\theta+\delta\,\Theta$ and let $c_m=\la\xi,N\ra$. Since $D+\frac mk\xi$ and $\partial_\theta$ are tangent, $\la D,N\ra=-\frac mk\,c_m$ and $\la\partial_\theta,N\ra=0$, and a direct computation with $N$ proportional to the gradient of $z-\frac mk\varrho$ gives $\la\Theta,N\ra=\frac{2c_m}{k^2}\big(m\,\theta-\frac{2\tau}{k}e^{-k\varrho}\big)$. Hence $H=\la X,N\ra$ on $\Pi_m$ if and only if
\[
\alpha-\frac{\gamma m}{k}+\frac{2\delta}{k^2}\Big(m\,\theta-\frac{2\tau}{k}\,e^{-k\varrho}\Big)=m
\]
for all $(\varrho,\theta)$, that is, $\delta=0$ and $\alpha=m(1+\gamma/k)$, unless $m=\tau=0$.
\end{proof}

For $\gamma=-k$ we recover Theorem~\ref{thm:par0}(i): under the mean curvature flow each $\Pi_m$ moves by the hyperbolic translations generated by $-kD$, as the horocylinders do (Theorem~\ref{thm:cmc}). For surfaces of constant mean curvature invariant under parabolic and hyperbolic screw motions in $\Hy^2\times\R$ see \cite{SE}, and for those invariant under parabolic isometries in $\PSL$ see \cite{Pe}.

\subsection{Ends in the parabolic and hyperbolic models}
For the remaining cases we need the analogue of Lemma~\ref{lem:end}. In the parabolic model $f'/f=k$, and in the hyperbolic model $f'/f=k\tanh(k\varrho)$ and
\[
q=\frac{\cosh k\varrho}{\sqrt{\cosh^2k\varrho+\big(a-\frac{2\tau}{k}\sinh k\varrho\big)^2}} .
\]
In both models $q\to q_\infty=k/\sqrt{k^2+4\tau^2}$ and $f'/f\to k$ as $\varrho\to+\infty$, with errors $O(e^{-k\varrho})$. Let, as in Theorem~\ref{thm:neg},
\[
\tan\sigma_\infty=\frac{\mu}{\sqrt{k^2+4\tau^2}},\qquad H_\infty=\frac{\mu k}{\sqrt{k^2+4\tau^2+\mu^2}} .
\]

\begin{lemma}[Ends]\label{lem:endsPH}
Let $\kappa=-k^2<0$, $\mu>0$, $a\in\R$, and consider the system \eqref{eq:S} in the parabolic or in the hyperbolic model. Let $(\varrho,\sigma)$ be a solution which is not an equilibrium, with $\cos\sigma(t_0)\ge0$ and, in the hyperbolic model, $\varrho(t_0)\ge0$. Then it is defined for all $t\ge t_0$, $\cos\sigma>0$ for $t>t_0$, $\varrho\to+\infty$, and the lift of $\sigma$ with values in $(-\frac\pi2,\frac\pi2)$ satisfies $\sigma-\sigma_\infty=O(e^{-k\varrho})$. The end is a graph $\zeta=u(\varrho)$ with
\[
u(\varrho)=\frac\mu k\,\varrho+c+O(e^{-k\varrho}),
\]
and $H\to H_\infty$, $\la\xi,N\ra\to H_\infty/\mu$ along it.
\end{lemma}

\begin{proof}
By Lemma~\ref{lem:crit}, $\varrho''=f'/f$ at a point where $\cos\sigma=0$, and $f'/f>0$ except on $\{\varrho=0\}$ in the hyperbolic model, where the points with $\cos\sigma=0$ are equilibria. Hence, in the region considered, a critical point of $\varrho$ is a strict local minimum, and as in Lemma~\ref{lem:end} we get $\cos\sigma>0$ and $\varrho>\varrho(t_0)$ for $t>t_0$, global existence, and $\varrho\to+\infty$: otherwise the $\omega$-limit set would consist of equilibria with $\varrho>\varrho(t_0)\ge0$, and there are none. The convergence $\sigma\to\sigma_\infty$ is proved as in the case $\kappa<0$ of Lemma~\ref{lem:end}. With $\varrho$ as parameter, $e=\sigma-\sigma_\infty$ satisfies
\[
\frac{de}{d\varrho}=\mu q-\frac{f'}{f}\tan\sigma=-\frac{k}{\cos^2\sigma_\infty}\,e+O(e^{-k\varrho})+O(e^2),
\]
and Lemma~\ref{lem:decay}, with $\beta=k/\cos^2\sigma_\infty>\gamma=k$, gives the rate. Finally $u'=\tan\sigma/q=\mu/k+O(e^{-k\varrho})$, because $\tan\sigma_\infty/q_\infty=\mu/k$, and $H=\mu\la\xi,N\ra=\mu q\cos\sigma\to\mu q_\infty\cos\sigma_\infty=H_\infty$.
\end{proof}

In both models the reversal of Lemma~\ref{lem:sym}(a) is a symmetry of \eqref{eq:S}, and we shall use the following consequence: if two arcs of a profile are graphs over the same interval of $\varrho$, their angles, taken in $(-\frac\pi2,\frac\pi2)$, both solve the scalar equation
\begin{equation}\label{eq:scalar}
\frac{d\sigma}{d\varrho}=\mu\,q(\varrho)-\frac{f'(\varrho)}{f(\varrho)}\tan\sigma ,
\end{equation}
so they are ordered, and so are the slopes $u'=\tan\sigma/q$ of the two graphs.

\subsection{Non-zero pitch}\label{sec:parscrew}
Let $Y=\partial_\theta+a\,\xi$ with $a\ne0$ in the model \eqref{eq:parmodel}; by Lemma~\ref{lem:types} one may assume $|a|=1$, but this plays no role in what follows. By Proposition~\ref{prop:normaliser} and \eqref{eq:D}, a non-homogeneous $Y$-invariant soliton is a soliton with respect to some $X=\mu\,\xi+b\,Y$, and by the isometry $(\theta,z)\mapsto(-\theta,-z)$ we may take $\mu\ge0$. Now
\[
q(\varrho)=\frac{e^{k\varrho}}{\sqrt{e^{2k\varrho}+\big(a-\frac{2\tau}{k}e^{k\varrho}\big)^2}},\qquad q\to q_\infty\ \ (\varrho\to+\infty),\qquad q=\frac{e^{k\varrho}}{|a|}\,(1+o(1))\ \ (\varrho\to-\infty),
\]
and \eqref{eq:S} is $\varrho'=\cos\sigma$, $\sigma'=\mu q\cos\sigma-k\sin\sigma$, which has no equilibria.

\begin{lemma}[The profile that reaches $\omega$]\label{lem:omegaorbit}
Let $a\ne0$ and $\mu>0$. Up to reversal there is exactly one orbit of \eqref{eq:S} on which $\cos\sigma$ never vanishes. On it, with $\cos\sigma>0$, the function $\varrho$ is a diffeomorphism onto $\R$, $0<\sigma<\frac\pi2$, and
\[
\sin\sigma=\frac{\mu}{2k|a|}\,e^{k\varrho}\,(1+o(1)),\qquad u'=\frac{\tan\sigma}{q}\longrightarrow\frac{\mu}{2k}\qquad(\varrho\to-\infty).
\]
\end{lemma}

\begin{proof}
On $\{\sigma=\pm\frac\pi2\}$ we have $\sigma'=\mp k$, so the strip $\mathcal S=\{|\sigma|<\frac\pi2\}$ is positively invariant, and, since $0<q\le1$, there is $\epsilon>0$, independent of $\varrho$, such that $\sigma'\le-k/2$ if $\frac\pi2-\epsilon\le\sigma\le\frac\pi2$ and $\sigma'\ge k/2$ if $-\frac\pi2\le\sigma\le-\frac\pi2+\epsilon$. For $\eta\in(-\frac\pi2,\frac\pi2)$ consider the orbit through $(0,\eta)$ in backward time. Let $A_+$ (respectively $A_-$) be the set of $\eta$ for which it leaves $\mathcal S$ through $\sigma=\frac\pi2$ (respectively $-\frac\pi2$). These sets are disjoint, open because the crossing is transversal, and non-empty because they contain the values at distance less than $\epsilon$ from $\pm\frac\pi2$. Hence there is $\eta_0$ whose backward orbit stays in $\mathcal S$; by Lemma~\ref{lem:endsPH} so does its forward orbit. On this orbit $\varrho$ is increasing, $\varrho\to+\infty$ forward, and $\varrho\to-\infty$ backward, since otherwise the $\alpha$-limit set would consist of equilibria.

Uniqueness: if $\sigma_1<\sigma_2$ are two solutions of \eqref{eq:scalar} with values in $(-\frac\pi2,\frac\pi2)$ on $(-\infty,\varrho_0]$, then $(\sigma_2-\sigma_1)'=-k(\tan\sigma_2-\tan\sigma_1)\le-k(\sigma_2-\sigma_1)$, so $(\sigma_2-\sigma_1)e^{k\varrho}$ is non-increasing and $\sigma_2-\sigma_1\ge c\,e^{-k\varrho}\to\infty$ as $\varrho\to-\infty$, which is absurd.

Asymptotics: $\Phi=e^{k\varrho}\sin\sigma$ is increasing along the orbit and tends to $0$ as $\varrho\to-\infty$, so $\sin\sigma>0$ and, in the parameter $\varrho$, $e^{k\varrho}\sin\sigma=\mu\int_{-\infty}^\varrho e^{kr}q(r)\cos\sigma\,dr$. Since $q=O(e^{kr})$ this gives $\sin\sigma=O(e^{k\varrho})$, hence $\cos\sigma\to1$ and the stated equivalent, and then $u'=\tan\sigma/q\to\mu/(2k)$.
\end{proof}

\begin{theorem}[Parabolic class, non-zero pitch]\label{thm:parscrew}
Let $\kappa=-k^2<0$, $a\ne0$, $\mu>0$, and let $Y=\partial_\theta+a\,\xi$ in the model \eqref{eq:parmodel}. Up to vertical translations, the complete $Y$-invariant solitons with respect to $X=\mu\,\xi+b\,Y$ are the following surfaces $\{z=\zeta+a\theta\}$, where $(\varrho,\zeta)$ runs over the profile.
\begin{enumerate}[label=\textup{(\roman*)}]
\item The surface $\mathfrak B$ of the orbit of Lemma~\ref{lem:omegaorbit}: an entire graph $z=u_0(\varrho)+a\theta$ over $\Hy^2(\kappa)$ with $u_0'>0$, $u_0'\to\mu/(2k)$ as $\varrho\to-\infty$, and $u_0(\varrho)=\frac\mu k\varrho+c+O(e^{-k\varrho})$ as $\varrho\to+\infty$.
\item For each $d\in\R$, a surface $W_d$ whose profile lies in $\{\varrho\ge d\}$ and touches $\{\varrho=d\}$ at one point. The profile is the union of two graphs $u_-<u_+$ over $(d,\infty)$, with vertical tangent at $\varrho=d$, and
\[
u_\pm(\varrho)=\frac\mu k\,\varrho+c_\pm+O(e^{-k\varrho}),\qquad c_-<c_+ .
\]
\end{enumerate}
All these surfaces are complete, properly embedded and homeomorphic to a plane, and along every end $H\to H_\infty$.
\end{theorem}

\begin{proof}
Let $\Gamma$ be an orbit. Since $\varrho''=k>0$ where $\cos\sigma=0$, $\varrho$ has at most one critical point along $\Gamma$, a strict minimum. If there is none, $\Gamma$ is the orbit of Lemma~\ref{lem:omegaorbit} up to reversal, and (i) follows from that lemma and Lemma~\ref{lem:endsPH}. If $\varrho$ has a minimum $d$, then after a reversal $\sigma=\frac\pi2$ there, and $\Gamma$ is the orbit through $(d,\frac\pi2)$. Lemma~\ref{lem:endsPH}, applied to $\Gamma$ and to its reversal, shows that both ends are graphs over $(d,\infty)$ with the stated expansion. Their angles in $(-\frac\pi2,\frac\pi2)$ solve \eqref{eq:scalar}, and tend to $\frac\pi2$ and $-\frac\pi2$ as $\varrho\to d$; hence they are ordered, $u_-'<u_+'$ on $(d,\infty)$, and since $u_-(d)=u_+(d)$ we get $u_-<u_+$ and $c_-<c_+$. The profiles are therefore complete, properly embedded curves of the orbit space, and the last claim follows as in the proof of Theorem~\ref{thm:par0}(iii), using the submersion $(\varrho,\theta,z)\mapsto(\varrho,z-a\theta)$. By Lemma~\ref{lem:complete} there are no other complete solitons.
\end{proof}

\begin{figure}[htbp]
\centering
\includegraphics[width=0.74\textwidth]{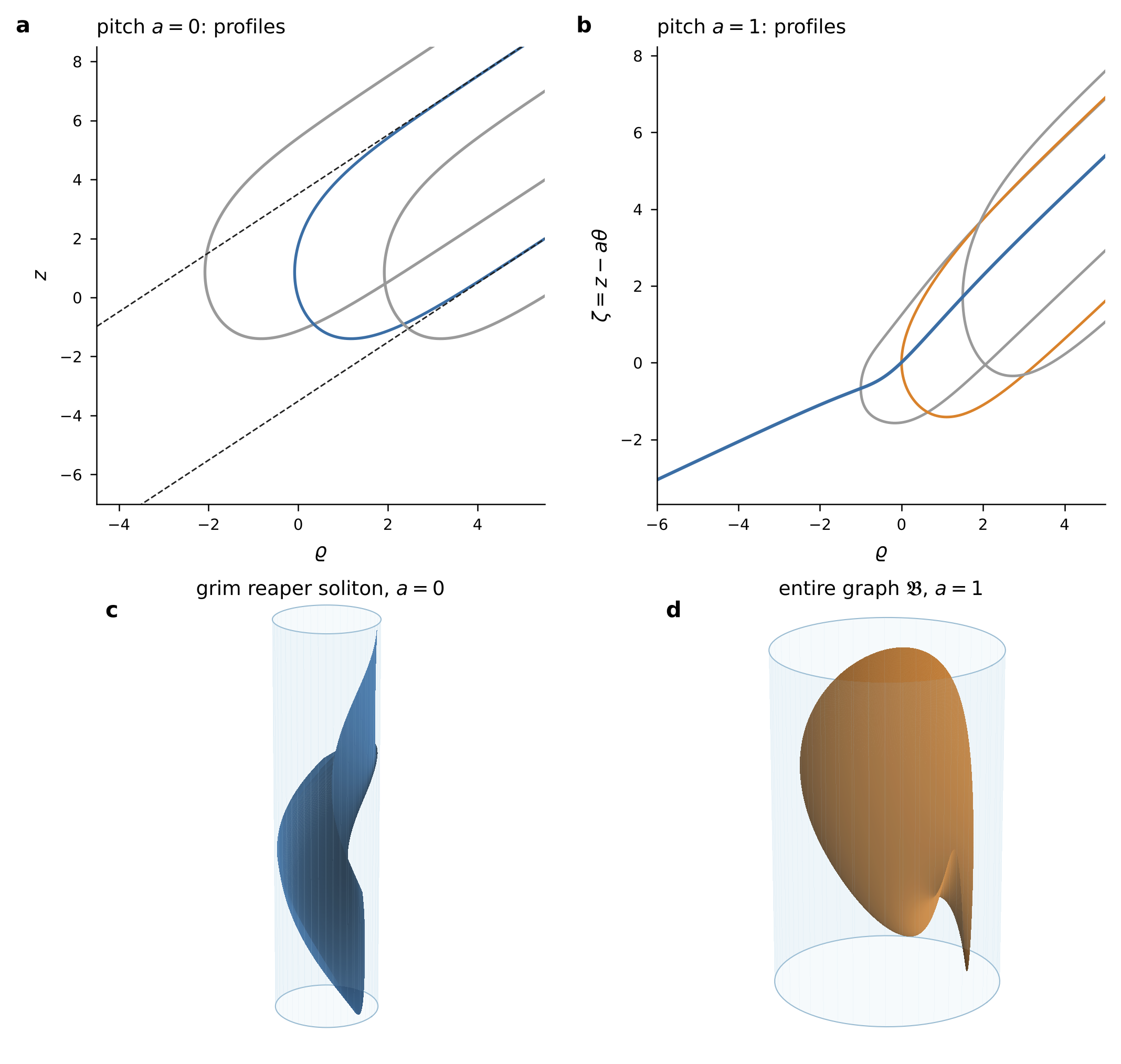}
\caption{The parabolic class for $\kappa=-1$, $\tau=1$, $\mu=1$. (a) Pitch $a=0$ (Theorem~\ref{thm:par0}): three congruent grim reaper profiles and two profiles of surfaces $\Pi_\mu$ (dashed). (b) Pitch $a=1$ (Theorem~\ref{thm:parscrew}): the profile of $\mathfrak B$ (dark) and those of $W_d$ for $d=-1,0,1.5$. (c) A grim reaper soliton of (a) and (d) the part of the entire graph $\mathfrak B$ of (b) over the disc $r<1.5$, in the Cartan model; the transparent cylinder is the boundary of the model, and $\omega$ is the point of the boundary circle on the right.}\label{fig:parab}
\end{figure}

Comparing with Theorem~\ref{thm:par0}: for $a=0$ the lines $\Pi_\mu$ have slope $\mu/k$ on the whole of $\R$ and no profile reaches $\omega$ except these; for $a\ne0$ the vertical component of $Y$ dominates near $\omega$, the slope of $\mathfrak B$ there is one half of its slope at the other end, and the family $W_d$ is not a family of congruent surfaces: the flow of $D$ sends the solitons of pitch $a$ to those of pitch $e^{k\epsilon}a$, so that $d$ is an essential parameter once $|a|$ is fixed. See Figure~\ref{fig:parab}.

\section{The hyperbolic class}\label{sec:hyp}
In the hyperbolic model
\[
g=d\varrho^2+\cosh^2(k\varrho)\,d\theta^2+\Big(dz-\frac{2\tau}{k}\sinh(k\varrho)\,d\theta\Big)^2 ,
\]
$\varrho$ is the signed distance to the geodesic $\gamma_{\mathcal A}=\{\varrho=0\}$ of the base, the axis of $\pi_*\partial_\theta$, and $\mathcal A=\{\varrho=0\}=\pi^{-1}(\gamma_{\mathcal A})$ is a minimal vertical plane. Let $Y=\partial_\theta+a\,\xi$, $a\in\R$. Here the pitch is an essential parameter. By Proposition~\ref{prop:normaliser} it suffices to consider $X=\mu\,\xi+b\,Y$, and we take $\mu>0$. The map
\[
\iota(\varrho,\theta,z)=(-\varrho,-\theta,z)
\]
is an isometry, the rotation by $\pi$ about the fibre over $(0,0)$; it fixes $\xi$, sends $\partial_\theta+a\xi$ to $-(\partial_\theta-a\xi)$, and acts on profiles by $(\varrho,\zeta)\mapsto(-\varrho,\zeta)$. Thus $\iota$ exchanges the solitons of pitch $a$ and those of pitch $-a$, and $(\varrho,\sigma)\mapsto(-\varrho,\pi-\sigma)$ maps the solutions of \eqref{eq:S} for $a$ to the solutions for $-a$. Let
\[
q_{\mathcal A}=q(0)=\frac1{\sqrt{1+a^2}},\qquad\lambda_\pm=\frac12\Big(\sqrt{\mu^2q_{\mathcal A}^2+4k^2}\mp\mu q_{\mathcal A}\Big)>0 .
\]

\begin{theorem}[Hyperbolic class]\label{thm:hyp}
Let $\kappa=-k^2<0$, $a\in\R$, $\mu>0$, and let $Y=\partial_\theta+a\,\xi$ in the hyperbolic model.
\begin{enumerate}[label=\textup{(\roman*)}]
\item The equilibria of \eqref{eq:S} are $P_\pm=(0,\pm\frac\pi2)$; both correspond to the plane $\mathcal A$, and both are saddles, with eigenvalues $\lambda_+,-\lambda_-$ at $P_+$ and $-\lambda_+,\lambda_-$ at $P_-$. The function $\Phi=\cosh(k\varrho)\sin\sigma$ is strictly increasing along every other orbit; there are no periodic orbits and no orbits joining equilibria.
\item Up to vertical translations, the complete $Y$-invariant solitons with respect to $X=\mu\,\xi+b\,Y$ other than $\mathcal A$ are the surfaces $\{z=\zeta+a\theta\}$ whose profiles $(\varrho,\zeta)$ are the following.
\begin{enumerate}[label=\textup{(\alph*)}]
\item $G_\eta$, $\eta\in(-\frac\pi2,\frac\pi2)$: an entire graph $\zeta=u(\varrho)$, $\varrho\in\R$, which crosses $\{\varrho=0\}$ with angle $\eta$, and
\[
u(\varrho)=\frac\mu k\,|\varrho|+c_\pm+O(e^{-k|\varrho|})\qquad(\varrho\to\pm\infty).
\]
\item $W_d$, $d\ne0$: a profile contained in $\{\varrho\ge d\}$ if $d>0$ and in $\{\varrho\le d\}$ if $d<0$, which touches $\{\varrho=d\}$ at one point; it is the union of two graphs $u_-<u_+$ over $\{|\varrho|>|d|\}$ on that side, with $u_\pm=\frac\mu k|\varrho|+c_\pm+O(e^{-k|\varrho|})$ and $c_-<c_+$.
\item $S^{\downarrow}_{+}$, $S^{\downarrow}_{-}$, $S^{\uparrow}_{+}$, $S^{\uparrow}_{-}$: graphs $\zeta=u(\varrho)$ over $(0,\infty)$ for the sign $+$ and over $(-\infty,0)$ for the sign $-$, with $u=\frac\mu k|\varrho|+c+O(e^{-k|\varrho|})$ as $|\varrho|\to\infty$, which are asymptotic to $\mathcal A$: as $\varrho\to0$,
\[
u\to-\infty,\quad|\varrho|=C\,e^{\lambda_+q_{\mathcal A}\,\zeta}(1+o(1))\ \ \text{on }S^{\downarrow}_{\pm},\qquad u\to+\infty,\quad|\varrho|=C\,e^{-\lambda_-q_{\mathcal A}\,\zeta}(1+o(1))\ \ \text{on }S^{\uparrow}_{\pm} ,
\]
for constants $C>0$.
\end{enumerate}
\item All these surfaces are complete, properly embedded and homeomorphic to a plane, and $H\to H_\infty$ along every end that is not asymptotic to $\mathcal A$. The surfaces $G_\eta$ are entire graphs $z=u(\varrho)+a\theta$ over $\Hy^2(\kappa)$.
\item If $a\tau=0$, the system \eqref{eq:S} is invariant under $(\varrho,\sigma)\mapsto(-\varrho,\pi-\sigma)$; then the reflection $\varrho\mapsto-\varrho$ of the orbit space exchanges $G_\eta$ and $G_{-\eta}$, $W_d$ and $W_{-d}$, $S^{\cdot}_{+}$ and $S^{\cdot}_{-}$, and the profile of $G_0$ is symmetric.
\end{enumerate}
\end{theorem}

\begin{proof}
(i) An equilibrium has $\cos\sigma=0$ and $k\tanh(k\varrho)\sin\sigma=0$, so $\varrho=0$. At $P_+$, with $\sigma=\frac\pi2+y$, the linearised system is $\varrho'=-y$, $y'=-k^2\varrho-\mu q_{\mathcal A}\,y$, with characteristic polynomial $\lambda^2+\mu q_{\mathcal A}\lambda-k^2$, whose roots are $\lambda_+>0$ and $-\lambda_-<0$; the eigenvector of the root $\lambda$ is $(1,-\lambda)$. The reversal exchanges $P_+$ and $P_-$ and changes the sign of the eigenvalues. By \eqref{eq:Phi}, $\Phi'=\mu fq\cos^2\sigma\ge0$, and $\cos\sigma$ vanishes at isolated times along an orbit that is not an equilibrium, so $\Phi$ is strictly increasing; as $\Phi$ is a function on the cylinder $\R\times\R/2\pi\mathbb Z$, there are no periodic orbits and no homoclinic orbits. We show below that the unstable orbits of both saddles are unbounded, so no orbit joins $P_-$ to $P_+$ or conversely.

\emph{Forward behaviour.} Let $\mathcal E_+$ be the set of points with $\varrho\ge0$ and $\cos\sigma\ge0$ other than $P_\pm$, and $\mathcal E_-$ the set of points with $\varrho\le0$ and $\cos\sigma\le0$ other than $P_\pm$. By Lemma~\ref{lem:endsPH}, an orbit that meets $\mathcal E_+$ stays in it, with $\varrho\to+\infty$ and $\sigma\to\sigma_\infty$; applying this to the pitch $-a$ and using the map $(\varrho,\sigma)\mapsto(-\varrho,\pi-\sigma)$, an orbit that meets $\mathcal E_-$ stays in it, with $\varrho\to-\infty$ and $\sigma\to\pi-\sigma_\infty$, and its end is a graph with $u=\frac\mu k|\varrho|+c+O(e^{-k|\varrho|})$. Let $\Gamma$ be an orbit, not an equilibrium, that does not meet $\mathcal E_+\cup\mathcal E_-$ for $t\ge t_0$. The complement of $\mathcal E_+\cup\mathcal E_-\cup\{P_\pm\}$ consists of the open sets $\{\varrho<0,\cos\sigma>0\}$ and $\{\varrho>0,\cos\sigma<0\}$, so $\Gamma$ stays in one of them; there $\varrho$ is monotone and bounded, and its $\omega$-limit set, which is contained in a set $\{\varrho=\varrho_*,\cos\sigma=0\}$ and is invariant, is an equilibrium. Hence every orbit either enters $\mathcal E_+$, or enters $\mathcal E_-$, or converges to $P_+$ or to $P_-$. By the reversal, the same trichotomy holds in backward time, with $\mathcal E_\pm$ replaced by their images $\mathcal R_+=\{\varrho\ge0,\cos\sigma\le0\}$ and $\mathcal R_-=\{\varrho\le0,\cos\sigma\ge0\}$ (without the equilibria): an orbit that meets $\mathcal R_\pm$ stays there in backward time, and $\varrho\to\pm\infty$ as $t\to-\infty$.

\emph{The separatrices.} By the stable manifold theorem \cite[Chapter~IX]{Har}, the stable and the unstable manifolds of the saddle $P_+$ are smooth curves, on each of which the flow has the form $x'=\lambda x+O(x^2)$ in a smooth parameter $x$, where $\lambda$ is the corresponding eigenvalue. Thus exactly two orbits tend to $P_+$ as $t\to-\infty$, tangentially to $\pm(1,-\lambda_+)$. Near $P_+$ they lie in $\{\varrho>0,\sigma<\frac\pi2\}\subset\mathcal E_+$ and in $\{\varrho<0,\sigma>\frac\pi2\}\subset\mathcal E_-$, respectively, so they are graphs over $(0,\infty)$ and $(-\infty,0)$ on which $\varrho\to\pm\infty$; these are the profiles $S^{\downarrow}_{\pm}$. On them $(\varrho,\sigma-\frac\pi2)=C_1e^{\lambda_+t}(1,-\lambda_+)(1+o(1))$ and $\zeta'=\sin\sigma/q\to1/q_{\mathcal A}$, so $\zeta=t/q_{\mathcal A}+c+o(1)\to-\infty$ and $|\varrho|=Ce^{\lambda_+q_{\mathcal A}\zeta}(1+o(1))$. Exactly two orbits tend to $P_+$ as $t\to+\infty$, tangentially to $\pm(1,\lambda_-)$; near $P_+$ they lie in $\mathcal R_+$ and in $\mathcal R_-$, so in backward time $\varrho\to\pm\infty$: these are the profiles $S^{\uparrow}_{\pm}$, on which $\zeta\to+\infty$ and $|\varrho|=Ce^{-\lambda_-q_{\mathcal A}\zeta}(1+o(1))$ as $t\to+\infty$. The orbits asymptotic to $P_-$ are the reversals of these four. In particular the unstable orbits of $P_\pm$ are unbounded, which completes the proof of (i).

\emph{The other orbits.} By Lemma~\ref{lem:complete}, the complete solitons correspond to the orbits of \eqref{eq:S}. Let $\Gamma$ be an orbit that is neither an equilibrium nor a separatrix. By the trichotomy, $\varrho\to\pm\infty$ at both ends of $\Gamma$. Recall that a critical point of $\varrho$ is a strict minimum if $\varrho>0$ and a strict maximum if $\varrho<0$. If $\varrho\to+\infty$ at both ends, $\varrho$ has a minimum $d$ along $\Gamma$, and $d>0$; after a reversal $\Gamma$ is the orbit through $(d,\frac\pi2)$, which lies in $\mathcal E_+$ forward and in $\mathcal R_+$ backward, and has no other critical point of $\varrho$. As in the proof of Theorem~\ref{thm:parscrew}, its two ends are graphs $u_-<u_+$ over $(d,\infty)$. This is $W_d$, $d>0$, and the case of two ends with $\varrho\to-\infty$ gives $W_d$, $d<0$, by the same argument with $\mathcal E_-$ and $\mathcal R_-$. Suppose finally that $\varrho\to-\infty$ at one end and $\varrho\to+\infty$ at the other; after a reversal, $\varrho\to-\infty$ as $t\to-\infty$. A point of $\Gamma$ with $\cos\sigma=0$ and $\varrho>0$ belongs to $\mathcal R_+$, which would force $\varrho\to+\infty$ as $t\to-\infty$; similarly a point with $\cos\sigma=0$ and $\varrho<0$ belongs to $\mathcal E_-$, which would force $\varrho\to-\infty$ as $t\to+\infty$. Hence $\cos\sigma>0$ along $\Gamma$, which is the orbit through $(0,\eta)$ for a unique $\eta\in(-\frac\pi2,\frac\pi2)$; conversely this orbit lies in $\mathcal E_+$ forward and in $\mathcal R_-$ backward. This is $G_\eta$. This proves (ii).

(iii) Every profile is a complete, properly embedded curve of the orbit space: this is clear for the graphs $G_\eta$, it follows from $u_-<u_+$ for $W_d$, and for the separatrices from the fact that they are graphs that are asymptotic to the line $\{\varrho=0\}$. We conclude as in Theorem~\ref{thm:par0}(iii). (iv) If $a\tau=0$, then $q$ is even, and the claim follows from the symmetry of the system and from the characterisation of each profile in (ii).
\end{proof}

\begin{figure}[htbp]
\centering
\includegraphics[width=0.74\textwidth]{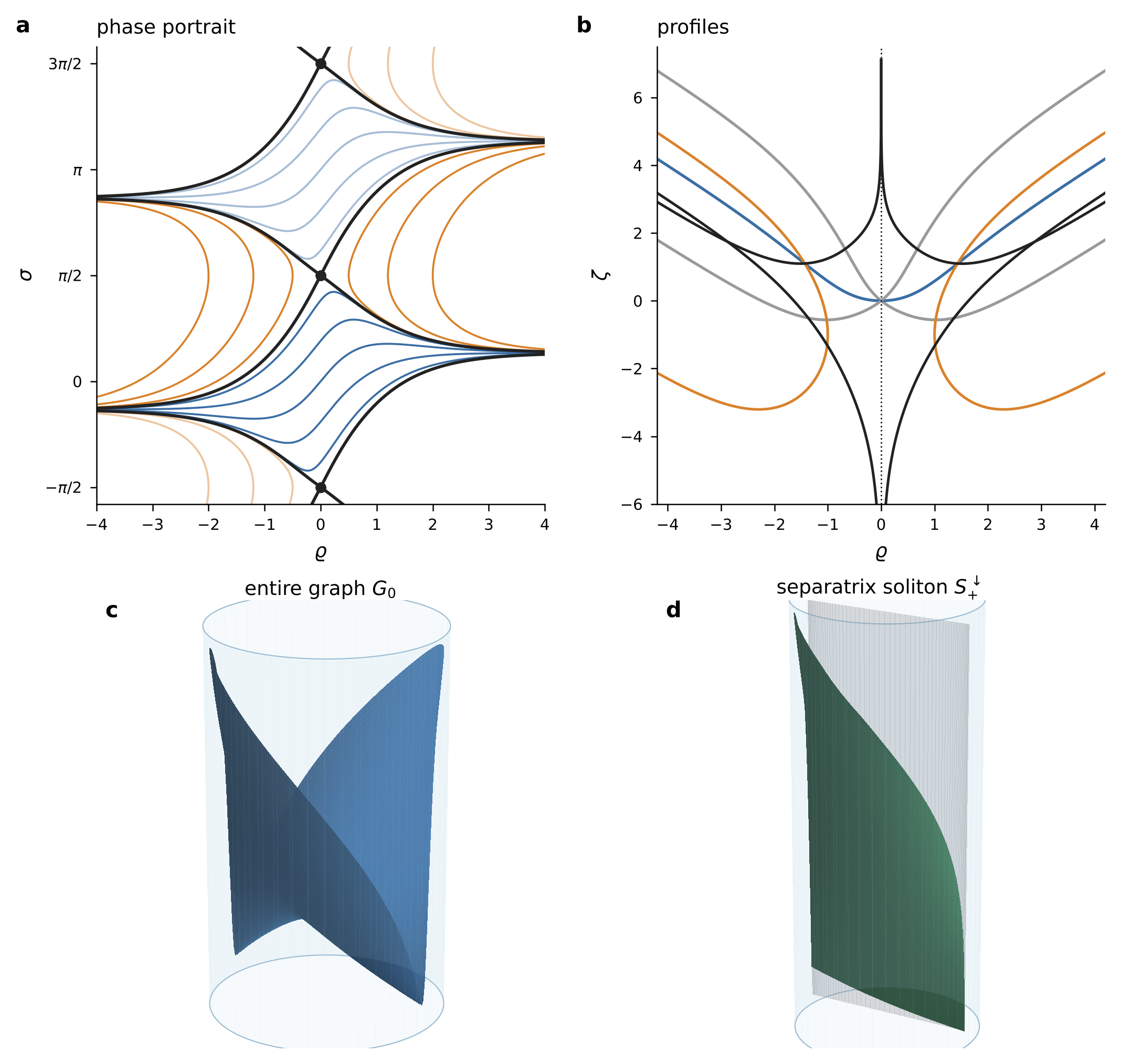}
\caption{The hyperbolic class for $\kappa=-1$, $\tau=1$, $\mu=1$, $a=0$ (Theorem~\ref{thm:hyp}). (a) Phase portrait of \eqref{eq:S}: the saddles $P_\pm$ and their separatrices (black), orbits of the graphs $G_\eta$ (blue) and of the surfaces $W_d$ (orange); lighter curves are reversals. (b) Profiles: $G_\eta$ for $\eta=0$ (blue) and $\eta=\pm0.9$ (grey), $W_{\pm1}$ (orange), and the four separatrices (black), translated vertically. (c) The entire graph $G_0$ and (d) the soliton $S^{\downarrow}_{+}$ with the plane $\mathcal A$ (grey), in the Cartan model, where the axis $\gamma_{\mathcal A}$ is a diameter of the disc.}\label{fig:hyp}
\end{figure}

The phase portrait and some profiles are shown in Figure~\ref{fig:hyp}. As functions of $\varrho>0$, the angles of the profiles solve \eqref{eq:scalar} and are ordered as follows, from the largest to the smallest: the upper branches of $W_d$, $d>0$; $S^{\downarrow}_{+}$; the graphs $G_\eta$, with $\eta$ decreasing; $S^{\uparrow}_{+}$; the lower branches of $W_d$. The separatrix solitons climb or descend exponentially fast along the minimal plane $\mathcal A$, with different rates $\lambda_+q_{\mathcal A}<\lambda_-q_{\mathcal A}$.

\section{The flow of invariant surfaces and equivariant stability}\label{sec:stab}

In this section $t$ denotes time. A smooth family of immersed surfaces $\{\Sigma_t\}$ \emph{moves by mean curvature} if its normal velocity is $H$, that is, $\la\partial_tF,N\ra=H$ for a parametrisation $F(\cdot,t)$, with the conventions of Section~\ref{sec:prelim}; a surface $\Sigma$ is a soliton with respect to $X$ exactly when the surfaces $\Fl^X_t(\Sigma)$ move by mean curvature.

\subsection{The reduced flow}

\begin{proposition}[The flow of invariant surfaces]\label{prop:redflow}
Let $Y=\partial_\theta+a\,\xi$ in one of the models of Lemma~\ref{lem:unified}, and let $\{\Sigma_t\}_{t\in I}$ be a smooth family of $Y$-invariant surfaces, with profiles $\Gamma_t$ in the orbit space. Then $\{\Sigma_t\}$ moves by mean curvature if and only if
\begin{equation}\label{eq:redflow}
\hat g(\partial_t\Gamma_t,\nu)=\hat k_g-\hat g(\hat\nabla\log L,\nu),
\end{equation}
where $\nu$ is the unit normal of $\Gamma_t$, $\hat k_g$ is its geodesic curvature with respect to $\nu$ in the metric $\hat g$, and $L=|Y|$. If $\Gamma_t$ is the graph $\zeta=u(\varrho,t)$, this is the equation
\begin{equation}\label{eq:graphflow}
u_t=\frac{(q\,u_\varrho)_\varrho}{q\,\big(1+q^2u_\varrho^2\big)}+\frac{f'}{f}\,u_\varrho ,
\end{equation}
and the solitons with respect to $X\equiv\mu\,\xi$ modulo $Y$ whose profiles are graphs $\zeta=\bar u(\varrho)$ are the solutions $u=\bar u(\varrho)+\mu t$.
\end{proposition}

\begin{proof}
Let $N$ be the horizontal lift of $\nu$, as in \eqref{eq:N}. The projection onto the orbit space is a Riemannian submersion and $N$ is horizontal, so the normal velocity of $\Sigma_t$ is $\hat g(\partial_t\Gamma_t,\nu)$. By the proof of Proposition~\ref{prop:H}, $H=\hat k_g+\frac{L'}L\sin\sigma$, and $\hat g(\partial_\varrho,\nu)=-\sin\sigma$, $\hat\nabla\log L=\frac{L'}L\,\partial_\varrho$; this gives \eqref{eq:redflow}. For a graph, $\tan\sigma=q\,u_\varrho$ and $\hat g(\partial_\zeta,\nu)=q\cos\sigma$, so the normal velocity is $q\cos\sigma\,u_t$. The derivative with respect to the arc length of $\Gamma_t$ is $\cos\sigma\,\partial_\varrho$, so by Proposition~\ref{prop:H} $H=\cos\sigma\,\big(\sigma_\varrho+\frac{f'}f\tan\sigma\big)$, where $\sigma_\varrho=(q\,u_\varrho)_\varrho/(1+q^2u_\varrho^2)$. This gives \eqref{eq:graphflow}. The flow of $\xi$ acts on the profiles by the translations in $\zeta$, and that of $Y$ trivially, which gives the last claim.
\end{proof}

Equivalently, since $\hat k_g-\hat g(\hat\nabla\log L,\nu)$ is $L$ times the geodesic curvature in the metric $L^2\hat g$, whose geodesics are the profiles of the minimal invariant surfaces \cite{HL}, the profiles move by a curve shortening flow of the metric $L^2\hat g$ with the mobility $L^2$.

\subsection{The parabolic class of pitch zero}
Let $\kappa=-k^2<0$ and $Y=\partial_\theta$ in the model \eqref{eq:parmodel}. Here the orbit space is the flat plane $Q$ of Section~\ref{sec:parhyp}, and $\log L=k\varrho-\log q_\infty$ has the parallel gradient $k\,\partial_\varrho$, which can be removed by a translation. By \eqref{eq:D}, the flows of $\xi$ and $D$ map $Y$-invariant surfaces to $Y$-invariant surfaces and induce on $Q$ the translations along $\partial_z$ and $\partial_\varrho$.

\begin{proposition}[The flow in the parabolic class of pitch zero]\label{prop:parflow}
Let $\{\Sigma_t\}_{t\in I}$ be a smooth family of $Y$-invariant surfaces, with profiles $\Gamma_t\subset Q$. Then $\{\Sigma_t\}$ moves by mean curvature if and only if the curves
\[
\widetilde\Gamma_t=\Gamma_t+k\,t\,\partial_\varrho ,
\]
which are the profiles of the surfaces $\Fl^D_{kt}(\Sigma_t)$, move by the curve shortening flow of the flat plane $Q$.
\end{proposition}

\begin{proof}
By \eqref{eq:redflow}, $\{\Sigma_t\}$ moves by mean curvature if and only if $\hat g(\partial_t\Gamma_t,\nu)=\hat k-k\,\hat g(\partial_\varrho,\nu)$, where $\hat k$ is the curvature of $\Gamma_t$. The translations of $Q$ are isometries, so $\widetilde\Gamma_t$ has the same normal and the same curvature as $\Gamma_t$ at corresponding points, and its normal velocity is $\hat g(\partial_t\Gamma_t,\nu)+k\,\hat g(\partial_\varrho,\nu)$.
\end{proof}

For $\Sigma_t=\Fl^X_t(\Sigma)$ with $X=\alpha\,\xi+\gamma\,D+\beta\,Y$, the curve $\widetilde\Gamma_t$ is the profile of $\Sigma$ translated by $tV$, and Proposition~\ref{prop:parflow} gives again the first claim of Theorem~\ref{thm:par0}. In particular the surfaces over the lines of $Q$, which are stationary for the curve shortening flow, evolve by the isometries $\Fl^D_{-kt}$: the horocylinders move towards $\omega$ with speed $k$, and each $\Pi_m$ moves through the family of its vertical translates. Since the behaviour of the curve shortening flow near lines and near grim reapers is understood, we obtain the stability of the solitons of Theorem~\ref{thm:par0} under perturbations with the same symmetry. In orthonormal coordinates $(x,y)$ of $Q$, the curve shortening flow of graphs $y=u(x,t)$ is the equation $u_t=u_{xx}/(1+u_x^2)$.

\begin{theorem}[Equivariant stability]\label{thm:stab}
Let $\kappa=-k^2<0$ and $Y=\partial_\theta$ in the model \eqref{eq:parmodel}.
\begin{enumerate}[label=\textup{(\alph*)}]
\item \emph{Homogeneous graphs and horocylinders.} Let $\ell$ be a line of $Q$, let $\Sigma_\ell$ be the surface whose profile is $\ell$, and let $(x,y)$ be orthonormal coordinates of $Q$ with $\ell=\{y=0\}$. Let $\Sigma_0$ be a $Y$-invariant surface whose profile is a graph $y=v_0(x)$, $x\in\R$, where $v_0$ is bounded in the $C^{2+\epsilon}$ norm for some $\epsilon\in(0,1)$ and
\begin{equation}\label{eq:NT}
\lim_{R\to\infty}\ \sup_{x_0\in\R}\ \frac1{2R}\Big|\int_{x_0-R}^{x_0+R}v_0(x)\,dx\Big|=0 .
\end{equation}
Then there is a family $\{\Sigma_t\}_{t\ge0}$ of $Y$-invariant surfaces that starts at $\Sigma_0$ and moves by mean curvature, such that the profile of $\Fl^D_{kt}(\Sigma_t)$ is a graph $y=v(x,t)$ with
\[
\sup_{x\in\R}|v(x,t)|\longrightarrow0\qquad(t\to\infty).
\]
That is, $\Sigma_t$ approaches uniformly the evolution $\Fl^D_{-kt}(\Sigma_\ell)$ of $\Sigma_\ell$. The condition \eqref{eq:NT} is also necessary for this convergence. If moreover $v_0\in L^1(\R)$, then $\sup_x|v(x,t)|\le C(1+t)^{-1/2}$.
\item \emph{Grim reaper solitons.} Let $X=\alpha\,\xi+\gamma\,D+\beta\,Y$ with $V\ne0$, let $c=|V|$, and let $\Sigma$ be a grim reaper soliton of Theorem~\ref{thm:par0}\textup{(ii)}. Let $(x,y)$ be orthonormal coordinates of $Q$ in which $V=c\,\partial_y$ and the profile of $\Sigma$ is
\[
y=\bar u(x):=\frac1c\log\sec(c\,x),\qquad|x|<\frac\pi{2c}.
\]
Let $\Sigma_0$ be a $Y$-invariant surface whose profile is a graph $y=u_0(x)$ over the same interval, with $u_0$ of class $C^{2+\epsilon}$ for some $\epsilon\in(0,1)$, with bounded curvature and finite total curvature, and with $\sup|u_0-\bar u|<\infty$. Then there is a family $\{\Sigma_t\}_{t\ge0}$ of $Y$-invariant surfaces that starts at $\Sigma_0$ and moves by mean curvature, such that the profile of $\Fl^X_{-t}(\Sigma_t)$ is a graph $y=w(x,t)$ over the same interval and
\[
w(\cdot,t)\longrightarrow\bar u+c_0\quad\text{in }C^\infty_{\mathrm{loc}}\ \text{as }t\to\infty,\qquad c_0=\frac c\pi\int_{-\pi/(2c)}^{\pi/(2c)}\big(u_0-\bar u\big)\,dx .
\]
That is, in the frame that moves with $X$ the surfaces $\Sigma_t$ converge to the grim reaper soliton $\Fl^Z_{c_0/c}(\Sigma)$, $Z=(k+\gamma)D+\alpha\,\xi$, the translate of $\Sigma$ by the mean displacement of the initial profile.
\end{enumerate}
\end{theorem}

\begin{proof}
By Proposition~\ref{prop:parflow}, a solution $\widetilde\Gamma_t$ of the curve shortening flow of $Q$ gives the family $\Sigma_t=\Fl^D_{-kt}(\widetilde\Sigma_t)$ that moves by mean curvature, where $\widetilde\Sigma_t$ is the surface with profile $\widetilde\Gamma_t$, and $\widetilde\Gamma_0=\Gamma_0$.

(a) The profile of $\Fl^D_{kt}(\Sigma_t)$ is $\widetilde\Gamma_t$. By the theorem of Nara and Taniguchi \cite[Theorem~1.4]{NT}, for $v_0\in C^{2+\epsilon}(\R)$ the equation $v_t=v_{xx}/(1+v_x^2)$ has a global classical solution with $v(\cdot,0)=v_0$, and $\sup_x|v(x,t)-h(x,t)|\le C\,t^{-1/2}$, where $h$ is the solution of the heat equation with the same initial value. Hence $v$ converges uniformly to zero if and only if $h$ does, that is, if and only if \eqref{eq:NT} holds \cite[Corollary~3.1]{NT}; and $\sup_x|h(x,t)|\le\|v_0\|_{L^1}(4\pi t)^{-1/2}$ if $v_0\in L^1(\R)$. The assertion about $\Sigma_\ell$ follows because $\ell$ is stationary, so that $\Fl^D_{-kt}(\Sigma_\ell)$ is the evolution of $\Sigma_\ell$.

(b) The flow of $X$ induces on $Q$ the translations along $\gamma\,\partial_\varrho+\alpha\,\partial_z=V-k\,\partial_\varrho$, so the profile of $\Fl^X_{-t}(\Sigma_t)$ is $\widetilde\Gamma_t-tV$, and the flow of $Z$ induces the translations along $V$. If $\widetilde\Gamma_t$ is the graph of $u(\cdot,t)$, then $U(x,t)=c\,u(x/c,t/c^2)$ solves the same equation on $(-\frac\pi2,\frac\pi2)$, the function $\bar u$ becomes $\log\sec x$, and the hypotheses are invariant under this scaling. By the stability theorem for the grim reaper of Park \cite[Theorems~1.3 and~4.1]{Park} there is a global solution with $U(\cdot,t)-t\to\log\sec x+C_0$ in $C^\infty_{\mathrm{loc}}$, where $C_0$ is the mean of $U(\cdot,0)-\log\sec x$ over $(-\frac\pi2,\frac\pi2)$. In the original variables $w=u-ct$ and $c_0=C_0/c$, which is the mean of $u_0-\bar u$.
\end{proof}

\begin{remark}\label{rem:stab}
(i) No rate of convergence holds in (a) under \eqref{eq:NT} alone, although the result of \cite{NT} is quoted with the rate $(1+t)^{-1/2}$ in \cite[Proposition~1.1]{WW}. Indeed, for a solution of $v_t=v_{xx}/(1+v_x^2)=(\arctan v_x)_x$ and every $R>0$,
\[
\sup_xv(x,t)\ \ge\ \frac1{2R}\int_{-R}^{R}v(x,t)\,dx\ \ge\ \frac1{2R}\int_{-R}^{R}v_0\,dx-\frac{\pi t}{2R},
\]
because the integral changes at the rate $\arctan v_x(R,t)-\arctan v_x(-R,t)\ge-\pi$. For $v_0(x)=1/\log(e+x^2)$, which satisfies the hypotheses of (a), the choice $R=t^2$ gives $\sup_xv(x,t)\ge(4\log t)^{-1}(1+o(1))$. In general, applying the same inequality to $v$ and to $-v$ with $t=R^{2/3}$, a bound $\sup|v|\le C(1+t)^{-1/2}$ requires that the means of $v_0$ over $[-R,R]$ be $O(R^{-1/3})$.

(ii) When $u_0-\bar u$ is bounded in $C^{2+\epsilon}$ and $u_0''$ has finitely many zeros and is positive near the ends of the interval, part (b) follows from the earlier theorem of Wang and Wo \cite[Theorem~1.4]{WW}, applied to the grim reaper translated by $c_0$; the result of \cite{Park}, which removes these hypotheses, is at present a preprint. The shift $c_0$ reflects the conservation of $\int(u-\bar u-ct)\,dx$ along the flow.

(iii) For $X=\mu\,\xi$, part (b) says that the grim reaper soliton that lies between two surfaces $\Pi_\mu$ attracts, in the frame that moves with $\mu\,\xi$, every $Y$-invariant surface as in the statement, up to the translation $\Fl^Z_{c_0/c}$ with $Z=kD+\mu\,\xi$; part (a), with $\ell$ the profile of $\Pi_\mu$, gives the corresponding statement for $\Pi_\mu$, which evolves by $\Fl^D_{-kt}$, that is, by $\Fl^{\mu\xi}_t$ up to a reparametrisation of the surface.

(iv) The theorem concerns only perturbations that are invariant under $Y$, and it asserts the existence of a solution with the stated behaviour, not its uniqueness.
\end{remark}

\subsection{Comparison in the other classes}
In the other classes the orbit space is not flat, or the gradient of $\log L$ is not parallel, and we have no reduction to a known flow. What follows from \eqref{eq:graphflow} without further estimates is that the entire graphs are barriers. Write \eqref{eq:graphflow} as $u_t=\mathcal F(\varrho,u_\varrho,u_{\varrho\varrho})$, where
\[
\mathcal F(\varrho,p,r)=\frac{\frac{q'}q\,p+r}{1+q^2p^2}+\frac{f'}f\,p,\qquad
\partial_r\mathcal F=\frac1{1+q^2p^2},\qquad
\partial_p\mathcal F=\frac{q'/q}{1+q^2p^2}-\frac{2q^2p\,\big(\frac{q'}q\,p+r\big)}{(1+q^2p^2)^2}+\frac{f'}f .
\]

\begin{proposition}[Comparison]\label{prop:comparison}
Consider \eqref{eq:graphflow} in the parabolic or in the hyperbolic model, where $\varrho\in\R$, and let $u$ and $v$ be solutions on $\R\times[0,T]$ such that $u-v$, $u_\varrho$, $u_{\varrho\varrho}$, $v_\varrho$ and $v_{\varrho\varrho}$ are bounded. Then $\sup_\R(u-v)(\cdot,t)$ is non-increasing and $\inf_\R(u-v)(\cdot,t)$ is non-decreasing in $t$. The same holds in the elliptic model with $\kappa\le0$ and $a=0$, for solutions that are smooth rotational functions on $\M$ and differ from the profile $\bar u$ of the bowl $\Sigma_0$ of Theorem~\ref{thm:neg} by functions that are bounded together with their derivatives up to order two.
\end{proposition}

\begin{proof}
The function $w=u-v$ satisfies $w_t=\mathsf A\,w_{\varrho\varrho}+\mathsf B\,w_\varrho$, where $\mathsf A$ and $\mathsf B$ are the integrals over $\varsigma\in[0,1]$ of $\partial_r\mathcal F$ and $\partial_p\mathcal F$ at $(\varrho,\,v_\varrho+\varsigma w_\varrho,\,v_{\varrho\varrho}+\varsigma w_{\varrho\varrho})$. Thus $0<\mathsf A\le1$. In the parabolic and hyperbolic models $q\le1$, and $q'/q=f'/f-L'/L$ and $f'/f$ are bounded on $\R$, so $|\mathsf B|\le K$ for a constant $K$. Let $m_0=\sup w(\cdot,0)$, let $\psi=\sqrt{1+\varrho^2}+(2+K)\,t$, and for $\varepsilon>0$ let $\hat w=w-m_0-\varepsilon\psi$. Since $|\psi_\varrho|\le1$ and $0<\psi_{\varrho\varrho}\le1$, we have $\hat w_t-\mathsf A\,\hat w_{\varrho\varrho}-\mathsf B\,\hat w_\varrho\le-\varepsilon$. Now $\hat w<0$ at $t=0$, and $\hat w\to-\infty$ as $|\varrho|\to\infty$, uniformly in $t$, because $w$ is bounded. If $\hat w$ vanished somewhere, there would be a first time $t_1>0$ and a point $\varrho_1$ with $\hat w(\varrho_1,t_1)=0$, where $\hat w_t\ge0$, $\hat w_\varrho=0$ and $\hat w_{\varrho\varrho}\le0$, a contradiction. Hence $w\le m_0+\varepsilon\psi$ for every $\varepsilon$, that is, $\sup w(\cdot,t)\le m_0$; applying this on $[t_0,T]$ and to $-w$ gives the claim.

In the elliptic model with $\kappa\le0$ and $a=0$, the function $q$ is smooth and even, $f'/f=\ct$, and under the hypotheses $\varrho \mathsf B$ is bounded on $(0,1]$ and $\mathsf B$ is bounded on $[1,\infty)$: for $\kappa<0$ because $\ct$, $q'/q$, $\bar u'$ and $\bar u''$ are bounded there, and for $\kappa=0$ because moreover $q=O(\varrho^{-1})$, $\bar u'=O(\varrho)$ and $\bar u''=O(1)$, so that $q^2p$ is bounded. Since $0\le\psi_\varrho\le\min\{\varrho,1\}$, the function $\mathsf B\psi_\varrho$ is bounded and the argument above applies with another constant $K$; at a point of maximum on the axis, $\hat w$ is a smooth rotational function, so $\ct \hat w_\varrho$ has the limit $\hat w_{\varrho\varrho}\le0$ and the contradiction is the same.
\end{proof}

\begin{corollary}[The entire graphs are barriers]\label{cor:barrier}
Let $\Sigma$ be the entire graph $\mathfrak B$ of Theorem~\ref{thm:parscrew}, or a graph $G_\eta$ of Theorem~\ref{thm:hyp}, or the bowl $\Sigma_0$ of Theorem~\ref{thm:neg} with $a=0$, a soliton with respect to $X\equiv\mu\,\xi$ whose profile is $\zeta=\bar u(\varrho)$. Let $u$ be a solution of \eqref{eq:graphflow} on $[0,T)$, $T\le\infty$, rotational in the case of the bowl, such that $u-\bar u-\mu t$ is bounded together with its derivatives in $\varrho$ up to order two on $[0,T']$, for every $T'<T$. Then, for $0\le t<T$,
\[
\inf\big(u(\cdot,0)-\bar u\big)\ \le\ u(\varrho,t)-\mu t-\bar u(\varrho)\ \le\ \sup\big(u(\cdot,0)-\bar u\big).
\]
That is, a family of $Y$-invariant graphs that moves by mean curvature and starts between two vertical translates $\Fl^\xi_{c_1}(\Sigma)$ and $\Fl^\xi_{c_2}(\Sigma)$ of the soliton stays, in this class, between $\Fl^X_t\Fl^\xi_{c_1}(\Sigma)$ and $\Fl^X_t\Fl^\xi_{c_2}(\Sigma)$.
\end{corollary}

\begin{proof}
By Proposition~\ref{prop:redflow} the functions $\bar u+\mu t+c$ are solutions of \eqref{eq:graphflow}. In the parabolic and hyperbolic models $\bar u'$ is bounded, by Lemmas~\ref{lem:endsPH} and~\ref{lem:omegaorbit}, and so is $\bar u''=(\mu-\frac{f'}f\bar u')(1+q^2\bar u'^2)-\frac{q'}q\bar u'$, which is the equation $\mathcal F(\varrho,\bar u',\bar u'')=\mu$. Hence Proposition~\ref{prop:comparison} applies to $u$ and $\bar u+\mu t+c$ on $[0,T']$; for the bowl its second part applies.
\end{proof}

In the parabolic and hyperbolic models the flow of the perturbed graphs exists for all time. For $T>0$ let $\R_T=\R\times[0,T]$, and let $C^{2+\epsilon,1+\epsilon/2}(\R_T)$ be the parabolic H\"older space, as in \cite{LSU,NT}.

\begin{proposition}[Existence]\label{prop:exist}
Consider \eqref{eq:graphflow} in the parabolic or in the hyperbolic model, and let $\zeta=\bar u(\varrho)$ be the profile of $\mathfrak B$ or of a graph $G_\eta$, a soliton with respect to $X\equiv\mu\,\xi$. Let $w_0$ be bounded in $C^{2+\epsilon}(\R)$ for some $\epsilon\in(0,1)$. Then there is a solution $u$ of \eqref{eq:graphflow} on $\R\times[0,\infty)$ with $u(\cdot,0)=\bar u+w_0$ such that $w=u-\mu t-\bar u$ belongs to $C^{2+\epsilon,1+\epsilon/2}(\R_T)$ for every $T>0$, and it is the only solution for which $w$, $w_\varrho$ and $w_{\varrho\varrho}$ are bounded on each $\R_T$. Moreover $\inf w_0\le w\le\sup w_0$, and
\[
\sup_{\R}|u_\varrho(\cdot,t)|\le e^{\mathsf K t}\,\sup_{\R}|u_\varrho(\cdot,0)|,\qquad \mathsf K=\sup_{\R}\Big(\Big|\Big(\frac{q'}q\Big)'\Big|+\frac12\Big(\frac{q'}q\Big)^2+\Big|\Big(\frac{f'}f\Big)'\Big|\Big)<\infty .
\]
\end{proposition}

\begin{proof}
In these models $q\le1$, and the functions $q$, $\mathsf q=q'/q=f'/f-L'/L$ and $\mathsf f=f'/f$ are bounded on $\R$ together with all their derivatives; in particular $\mathsf K<\infty$. By the proof of Corollary~\ref{cor:barrier}, $\bar u'$ and $\bar u''$ are bounded, and differentiating $\bar u''=(\mu-\mathsf f\bar u')(1+q^2\bar u'^2)-\mathsf q\bar u'$ we see that so is $\bar u'''$.

Fix $T>0$, let $\mathsf P=e^{\mathsf K T}\sup|\bar u'+w_0'|+1$, and let $\mathsf h$ be a smooth bounded function on $\R$ with bounded derivatives and $\mathsf h(p)=p$ for $|p|\le\mathsf P$. Consider the equation obtained from \eqref{eq:graphflow} by truncating the gradient in the denominator,
\[
u_t=\mathcal F_{\mathsf P}(\varrho,u_\varrho,u_{\varrho\varrho}),\qquad \mathcal F_{\mathsf P}(\varrho,p,r)=\frac{\mathsf q\,p+r}{1+q^2\mathsf h(p)^2}+\mathsf f\,p .
\]
For $w=u-\mu t-\bar u$ it reads $w_t=\mathsf a(\varrho,w_\varrho)\,w_{\varrho\varrho}+\mathsf b(\varrho,w_\varrho)$, where $\mathsf a=\big(1+q^2\mathsf h(\bar u'+w_\varrho)^2\big)^{-1}$ is bounded between two positive constants, $\mathsf b$ is smooth with $|\mathsf b|\le C(1+|w_\varrho|)$, and $\mathsf b(\varrho,0)=\mathcal F_{\mathsf P}(\varrho,\bar u',\bar u'')-\mu=0$ because $|\bar u'|\le\mathsf P$. This is a uniformly parabolic quasilinear equation whose coefficients are smooth and bounded, together with their derivatives, for bounded values of $w_\varrho$, and the general theory \cite[Chapter~V]{LSU} gives a solution $w\in C^{2+\epsilon,1+\epsilon/2}(\R_T)$ with $w(\cdot,0)=w_0$, exactly as in \cite[Proposition~2.1]{NT}; it is smooth for $t>0$.

The function $p=u_\varrho=\bar u'+w_\varrho$ is bounded and continuous on $\R_T$, and differentiating the equation with respect to $\varrho$ gives
\[
p_t=\partial_r\mathcal F_{\mathsf P}\,p_{\varrho\varrho}+\Big(\partial_p\mathcal F_{\mathsf P}-\frac{2\mathsf q\,q^2\mathsf h(p)^2}{(1+q^2\mathsf h(p)^2)^2}\Big)p_\varrho+\Big(\frac{\mathsf q'}{1+q^2\mathsf h(p)^2}-\frac{2\mathsf q^2q^2\mathsf h(p)^2}{(1+q^2\mathsf h(p)^2)^2}+\mathsf f'\Big)\,p ,
\]
a linear equation for $p$ whose coefficients are bounded on $\R_T$; since $2x/(1+x)^2\le\frac12$ for $x\ge0$, the coefficient of $p$ is bounded by $\mathsf K$ in absolute value. By the maximum principle, applied as in the proof of Proposition~\ref{prop:comparison} to $e^{-\mathsf K t}p$ and to $-e^{-\mathsf K t}p$, we get $|p(\cdot,t)|\le e^{\mathsf K t}\sup|p(\cdot,0)|\le\mathsf P-1$ on $\R_T$. Hence $\mathsf h(u_\varrho)=u_\varrho$, and $u$ solves \eqref{eq:graphflow} on $\R_T$. By Proposition~\ref{prop:comparison}, two solutions for which $w$, $w_\varrho$ and $w_{\varrho\varrho}$ are bounded on $\R_T$ and which agree at $t=0$ coincide. Therefore the solutions obtained for different values of $T$ agree, and define a solution for all $t\ge0$; the bounds for $w$ are those of Corollary~\ref{cor:barrier}.
\end{proof}

\subsection{Asymptotic stability for \texorpdfstring{$\kappa<0$}{kappa<0}}
Corollary~\ref{cor:barrier} is a statement in $C^0$. When $\kappa<0$ we can go further, because the perturbations are transported from infinity towards the interior. Let $\bar u$ be the profile of one of the solitons of Corollary~\ref{cor:barrier}, with angle $\bar\sigma$. The linearisation of \eqref{eq:graphflow} at $\bar u+\mu t$ is $w_t=\cos^2\!\bar\sigma\,w_{\varrho\varrho}+\bar b\,w_\varrho$, where, since $\frac{q'}q\bar u'+\bar u''=\bar\sigma_\varrho/(q\cos^2\!\bar\sigma)$ and $q\,\bar u'=\tan\bar\sigma$,
\begin{equation}\label{eq:bbar}
\bar b=\partial_p\mathcal F(\varrho,\bar u',\bar u'')=\frac{f'}f+\frac{q'}q\cos^2\!\bar\sigma-\bar\sigma_\varrho\sin2\bar\sigma .
\end{equation}

\begin{lemma}[Transport at the ends]\label{lem:bbar}
Let $\kappa=-k^2<0$. For $\mathfrak B$, for the graphs $G_\eta$ and for the bowl $\Sigma_0$ with $a=0$, $\bar b\to k$ as $\varrho\to+\infty$. Moreover $\bar b\to2k$ as $\varrho\to-\infty$ for $\mathfrak B$, $\bar b\to-k$ as $\varrho\to-\infty$ for $G_\eta$, and $\bar b=\ct+O(\varrho)$ as $\varrho\to0$ for the bowl.
\end{lemma}

\begin{proof}
Along the profile $\bar\sigma_\varrho=\mu q-\frac{f'}f\tan\bar\sigma$. As $\varrho\to+\infty$ we have $f'/f\to k$, $q\to q_\infty$, $q'/q\to0$ and $\bar\sigma\to\sigma_\infty$ with $\mu q_\infty=k\tan\sigma_\infty$ (Lemmas~\ref{lem:end} and~\ref{lem:endsPH}), so $\bar\sigma_\varrho\to0$ and $\bar b\to k$. For $\mathfrak B$, as $\varrho\to-\infty$ we have $f'/f=k$, $L\to|a|$ and $L'\to0$, so $q'/q=f'/f-L'/L\to k$, and $q\to0$, $\bar\sigma\to0$ by Lemma~\ref{lem:omegaorbit}, so $\bar\sigma_\varrho\to0$ and $\bar b\to2k$. For $G_\eta$, as $\varrho\to-\infty$ we have $f'/f\to-k$, $q'/q\to0$ and $\bar\sigma_\varrho\to0$. For the bowl, $q$ is even with $q(0)=1$, so $q'/q=O(\varrho)$, and $\bar\sigma=O(\varrho)$ with $\bar\sigma_\varrho$ bounded by Proposition~\ref{prop:axis}.
\end{proof}

Thus the transport is directed from $+\infty$ towards $\omega$ for $\mathfrak B$, from both ends towards $\mathcal A$ for $G_\eta$, and from infinity towards the axis for the bowl; this is the mechanism behind the translation by $k\,t\,\partial_\varrho$ in Proposition~\ref{prop:parflow}. In the middle $\bar b$ may change sign, and it does so for some of the graphs $G_\eta$. The next lemma provides a weight that compensates for this.

\begin{lemma}[A weight]\label{lem:weight}
Let $\kappa<0$, let $\bar u$ be as in Lemma~\ref{lem:bbar}, and let $\mathsf a_0\in(0,1]$. There are constants $\delta>0$, $\mathsf r_0>0$ and a function $\Upsilon$ of $\varrho$, of class $C^1$ and piecewise smooth, with $\Upsilon'$ and $\Upsilon''$ bounded, such that
\begin{equation}\label{eq:weight}
\mathsf A\,\Upsilon''+\mathsf B\,\Upsilon'\ \ge\ \mathsf r_0\qquad\text{whenever}\quad \mathsf a_0\le \mathsf A\le1,\quad|\mathsf B-\bar b(\varrho)|\le\delta ,
\end{equation}
for both one-sided values of $\Upsilon''$ at the finitely many points where it jumps, and such that: for $\mathfrak B$, $\Upsilon'\ge1$; for $G_\eta$, $\Upsilon\to+\infty$ as $\varrho\to\pm\infty$; for the bowl, $\Upsilon=\varrho^2/(2\varrho_a)$ near $\varrho=0$ and $\Upsilon\to+\infty$ as $\varrho\to\infty$.
\end{lemma}

\begin{proof}
We define $\Upsilon$ through $\upsilon=\Upsilon'$. \emph{The graph $\mathfrak B$.} By Lemma~\ref{lem:bbar} there are $b_1>0$ and $\varrho_1$ with $\bar b\ge2b_1$ for $|\varrho|\ge\varrho_1$; let $K=\sup_{[-\varrho_1,\varrho_1]}|\bar b|$, $\delta=b_1/2$ and $\mathcal N=(K+\delta+1)/\mathsf a_0$. Put $\upsilon=1$ on $(-\infty,-\varrho_1]$, $\upsilon=e^{\mathcal N(\varrho+\varrho_1)}$ on $[-\varrho_1,\varrho_1]$, and $\upsilon=1+(\upsilon(\varrho_1)-1)\,e^{-b_1(\varrho-\varrho_1)/2}$ on $[\varrho_1,\infty)$. On the first interval $\Upsilon''=0$ and $\mathsf B\Upsilon'\ge2b_1-\delta$. On the second, $\mathsf A\Upsilon''+\mathsf B\Upsilon'\ge(\mathsf a_0\mathcal N-K-\delta)\,\upsilon=\upsilon\ge1$. On the third, $0\ge\Upsilon''\ge-\frac{b_1}2\upsilon$ and $\mathsf B\ge\frac32b_1$, so $\mathsf A\Upsilon''+\mathsf B\Upsilon'\ge b_1\upsilon\ge b_1$. Hence \eqref{eq:weight} holds with $\mathsf r_0=\min\{1,b_1\}$.

\emph{The graphs $G_\eta$.} Now $\bar b\ge2b_1$ for $\varrho\ge\varrho_1$ and $\bar b\le-2b_1$ for $\varrho\le-\varrho_1$, where we may take $\varrho_1\ge1$. With $K$, $\delta$ as above, put $\upsilon=-1$ on $(-\infty,-\varrho_1]$, let $\upsilon$ be the solution of $\upsilon'=(1+(K+\delta)|\upsilon|)/\mathsf a_0$ on $[-\varrho_1,\varrho_1]$ with $\upsilon(-\varrho_1)=-1$, so that $\upsilon(\varrho_1)\ge1$, and define $\upsilon$ on $[\varrho_1,\infty)$ as before. On the first interval $\mathsf B\Upsilon'=-\mathsf B\ge2b_1-\delta$; on the second, $\mathsf A\Upsilon''+\mathsf B\Upsilon'\ge \mathsf a_0\upsilon'-(K+\delta)|\upsilon|=1$; the third is as before. Since $\upsilon=-1$ near $-\infty$ and $\upsilon\ge1$ near $+\infty$, $\Upsilon\to+\infty$ at both ends.

\emph{The bowl.} By Lemma~\ref{lem:bbar} there are $b_1>0$ and $0<\varrho_a<\varrho_1$ with $\bar b\ge2b_1$ on $(0,\varrho_a]\cup[\varrho_1,\infty)$. With $K=\sup_{[\varrho_a,\varrho_1]}|\bar b|$ and $\delta$, $\mathcal N$ as above, put $\upsilon=\varrho/\varrho_a$ on $[0,\varrho_a]$, $\upsilon=e^{\mathcal N(\varrho-\varrho_a)}$ on $[\varrho_a,\varrho_1]$, and define $\upsilon$ on $[\varrho_1,\infty)$ as before. On the first interval $\mathsf B\ge0$ and $\mathsf A\Upsilon''\ge \mathsf a_0/\varrho_a$, and the other two are as for $\mathfrak B$; so \eqref{eq:weight} holds with $\mathsf r_0=\min\{1,b_1,\mathsf a_0/\varrho_a\}$.
\end{proof}

\begin{theorem}[Asymptotic stability, $\kappa<0$]\label{thm:asstab}
Let $\kappa=-k^2<0$ and let $\Sigma$ be the entire graph $\mathfrak B$ of Theorem~\ref{thm:parscrew}, or a graph $G_\eta$ of Theorem~\ref{thm:hyp}, or the bowl $\Sigma_0$ of Theorem~\ref{thm:neg} with $a=0$, a soliton with respect to $X\equiv\mu\,\xi$ whose profile is $\zeta=\bar u(\varrho)$. Let $u$ be a solution of \eqref{eq:graphflow} for $t\ge0$, rotational in the case of the bowl, such that $w=u-\mu t-\bar u$ is bounded together with $w_\varrho$ and $w_{\varrho\varrho}$ on $[0,T]$, for every $T>0$, and let $w_0=w(\cdot,0)$ and $c\in\R$.
\begin{enumerate}[label=\textup{(\alph*)}]
\item If $\Sigma=\mathfrak B$ and $w_0(\varrho)\to c$ as $\varrho\to+\infty$, then for every $\varrho_0\in\R$
\[
\sup_{\varrho\ge\varrho_0}\,\big|u(\varrho,t)-\mu t-\bar u(\varrho)-c\big|\longrightarrow0\qquad(t\to\infty).
\]
\item If $\Sigma=G_\eta$ and $w_0(\varrho)\to c$ as $\varrho\to\pm\infty$, then $u(\cdot,t)-\mu t-\bar u\to c$ uniformly on $\R$ as $t\to\infty$.
\item If $\Sigma$ is the bowl and $w_0(\varrho)\to c$ as $\varrho\to\infty$, then $u(\cdot,t)-\mu t-\bar u\to c$ uniformly as $t\to\infty$.
\end{enumerate}
That is, in the frame that moves with $X$, a family of $Y$-invariant graphs that moves by mean curvature, and whose initial distance to the vertical translate $\Fl^\xi_c(\Sigma)$ tends to zero at the ends from which the perturbations are transported, converges to $\Fl^\xi_c(\Sigma)$: uniformly in \textup{(b)} and \textup{(c)}, and uniformly on the complement of every neighbourhood of $\omega$ in \textup{(a)}. For $\Sigma=\mathfrak B$ and $\Sigma=G_\eta$, a solution $u$ as above exists, and is unique in this class, for every $w_0$ bounded in $C^{2+\epsilon}(\R)$, $\epsilon\in(0,1)$ (Proposition~\ref{prop:exist}).
\end{theorem}

\begin{proof}
Replacing $\bar u$ by $\bar u+c$ we may assume $c=0$. By Corollary~\ref{cor:barrier}, $|w|\le C_1:=\max\{1,\sup|w_0|\}$. In the parabolic and hyperbolic models $\bar u'$ and $\bar u''$ are bounded (proof of Corollary~\ref{cor:barrier}), and so are they for the bowl: $\bar u'=O(\varrho)$ at the axis by Proposition~\ref{prop:axis}, $\bar u'\to\mu/k$ by Theorem~\ref{thm:neg}(v), and $\bar u''=(\mu-\ct\bar u')(1+q^2\bar u'^2)-\frac{q'}q\bar u'$. Let $\mathsf a_0=\big(1+(\sup|\bar u'|+1)^2\big)^{-1}$, and let $\delta$, $\mathsf r_0$, $\Upsilon$ be given by Lemma~\ref{lem:weight}, with $|\Upsilon'|,|\Upsilon''|\le\Upsilon_1$. The function $\partial_p\mathcal F-f'/f$ is a smooth function of $q$, $q'/q$, $p$ and $r$, and $q\le1$ and $q'/q$ are bounded, so there is $\varepsilon_*\in(0,1]$ such that
\begin{equation}\label{eq:segment}
\Big|\int_0^1\partial_p\mathcal F\big(\varrho,\bar u'+\varsigma e_1,\bar u''+\varsigma e_2\big)\,d\varsigma-\bar b(\varrho)\Big|\le\delta\qquad\text{if }|e_1|,|e_2|\le\varepsilon_* ,
\end{equation}
and for such $e_1$ the corresponding mean of $\partial_r\mathcal F=(1+q^2p^2)^{-1}$ lies in $[\mathsf a_0,1]$. Fix $\lambda>0$ with $\lambda\Upsilon_1^2\le \mathsf r_0/2$ and $(\lambda\Upsilon_1+\lambda^2\Upsilon_1^2)\,C_1\le\varepsilon_*$, let $\mathsf r=\mathsf r_0/2$, and for $\Upsilon_0\in\R$ let
\[
E(\varrho,t)=C_1\exp\big(-\lambda\,(\Upsilon(\varrho)+\mathsf r\,t-\Upsilon_0)\big),\qquad\Omega=\{(\varrho,t):\ t\ge0,\ \Upsilon(\varrho)+\mathsf r\,t>\Upsilon_0\},
\]
so that $0<E<C_1$ in $\Omega$ and $E=C_1$ on the lateral boundary of $\Omega$.

\emph{Barriers.} In $\Omega$ we have $|E_\varrho|=\lambda|\Upsilon'|E\le\varepsilon_*$ and $|E_{\varrho\varrho}|=|\lambda^2\Upsilon'^2-\lambda\Upsilon''|E\le\varepsilon_*$. Hence, for $\varepsilon\ge0$ and for either sign,
\[
\mathcal F(\varrho,\bar u'\pm E_\varrho,\bar u''\pm E_{\varrho\varrho})-\mu=\pm\big(\mathsf A\,E_{\varrho\varrho}+\mathsf B\,E_\varrho\big)=\pm E\,\big(\mathsf A\lambda^2\Upsilon'^2-\lambda(\mathsf A\Upsilon''+\mathsf B\Upsilon')\big),
\]
where $\mathsf A\in[\mathsf a_0,1]$ and $|\mathsf B-\bar b|\le\delta$ by \eqref{eq:segment}. By \eqref{eq:weight} and the choice of $\lambda$, $\mathsf A\lambda^2\Upsilon'^2-\lambda(\mathsf A\Upsilon''+\mathsf B\Upsilon')\le\lambda^2\Upsilon_1^2-\lambda \mathsf r_0\le-\lambda \mathsf r=E_t/E$. Therefore $v^+=\bar u+\mu t+\varepsilon+E$ satisfies $v^+_t\ge\mathcal F(\varrho,v^+_\varrho,v^+_{\varrho\varrho})$ in $\Omega$, and $v^-=\bar u+\mu t-\varepsilon-E$ satisfies the opposite inequality.

\emph{Comparison.} Let $\varepsilon>0$. By hypothesis there is $\Upsilon_0$ such that $|w_0|\le\varepsilon$ on $\{\Upsilon>\Upsilon_0\}$: this set is a half-line $(\varrho_R,\infty)$ for $\mathfrak B$ and for the bowl, and the union of two half-lines for $G_\eta$. Let $\hat w=u-v^+=w-\varepsilon-E$ on $\overline\Omega$. Then $\hat w\le0$ at $t=0$, and $\hat w\le C_1-\varepsilon-C_1<0$ on the lateral boundary of $\Omega$. In $\Omega$, $\hat w_t\le \mathsf A'\hat w_{\varrho\varrho}+\mathsf B'\hat w_\varrho$, where $\mathsf A'$ and $\mathsf B'$ are the means of $\partial_r\mathcal F$ and $\partial_p\mathcal F$ between $v^+$ and $u$, and the argument in the proof of Proposition~\ref{prop:comparison} applies on $\Omega\cap\{t\le T\}$: for $\varepsilon'>0$, a positive maximum of $\hat w-\varepsilon'\psi$ would be attained at a point of $\Omega$ with $t>0$, because $\hat w$ is bounded and $\hat w\le0$ on the rest of the boundary, and for a fixed $\varrho$ the set of times with $(\varrho,t)\in\Omega$ is a half-line, so at that point $(\hat w-\varepsilon'\psi)_t\ge0$, $(\hat w-\varepsilon'\psi)_\varrho=0$ and both one-sided second derivatives in $\varrho$ are non-positive, a contradiction. Hence $w\le\varepsilon+E$ in $\Omega$, and in the same way $w\ge-\varepsilon-E$.

\emph{Conclusion.} For $\mathfrak B$ the function $\Upsilon$ is increasing, so for $\varrho\ge\varrho_0$ and $t$ large we have $(\varrho,t)\in\Omega$ and $|w(\varrho,t)|\le\varepsilon+C_1e^{-\lambda(\Upsilon(\varrho_0)+\mathsf rt-\Upsilon_0)}$; hence $\limsup_{t\to\infty}\sup_{\varrho\ge\varrho_0}|w|\le\varepsilon$ for every $\varepsilon>0$. For $G_\eta$ and for the bowl $\Upsilon$ is bounded below, so for $t$ large every $(\varrho,t)$ belongs to $\Omega$ and $\sup_\varrho|w(\cdot,t)|\le\varepsilon+C_1e^{-\lambda(\inf\Upsilon+\mathsf rt-\Upsilon_0)}$.
\end{proof}

\begin{remark}\label{rem:transport}
(i) In (a) the convergence is not uniform on $\R$ in general, because by Lemma~\ref{lem:bbar} the perturbations are transported towards $\omega$; compare, for pitch zero, the example $v_0=\tanh x$ of \cite[Section~3]{NT}, for which the solution converges to zero at each point but not uniformly. In (b), if the limits of $w_0$ at the two ends are different, we do not know the behaviour of the flow.

(ii) For $\mathfrak B$ and $G_\eta$ the existence of the flow in the class considered is Proposition~\ref{prop:exist}. For the bowl, part (c) of Theorem~\ref{thm:asstab} assumes it: the equation \eqref{eq:graphflow} is singular at the axis, and the corresponding statement should be proved for the equation of the vertical graphs over $\Hy^2(\kappa)$, which we do not do here.

(iii) For the bowls of $\Nil$ the transport coefficient decays: since $q'/q=-\varrho^{-1}(1+o(1))$ and $\bar\sigma_\varrho=\varrho^{-1}(\mu\varrho q-\tan\bar\sigma)=o(\varrho^{-1})$, \eqref{eq:bbar} gives $\bar b=\varrho^{-1}\sin^2\!\sigma_\infty\,(1+o(1))$, and $\cos^2\!\bar\sigma\to\cos^2\!\sigma_\infty$, so at infinity the linearised equation is, up to a constant factor, the radial heat equation in dimension $1+\tan^2\!\sigma_\infty=1+\mu^2/\tau^2$, the exponent of Proposition~\ref{prop:asym}\textup{(ii)}. The exponential barriers above are not available, and the asymptotic stability of these bowls, which holds in $\R^3$ \cite{CSS}, remains open, as does the stability of all these solitons under perturbations without symmetry.
\end{remark}

\section{Solitons with constant mean curvature}\label{sec:cmc}

In $\Hy^n$ the horospheres are the solitons of constant mean curvature \cite{LRS-H3}. The next result identifies their analogues among the vertical cylinders and in the elliptic class; together with Proposition~\ref{prop:cmcPH} it gives Theorem~\ref{thm:cmcintro}. For $\kappa<0$, a \emph{horocylinder} is the vertical cylinder over a horocycle of $\Hy^2(\kappa)$; it has $H=\sqrt{-\kappa}$, which, in the normalisation $H/2$, is the critical mean curvature of $\E$.

\begin{theorem}\label{thm:cmc}
\begin{enumerate}[label=\textup{(\alph*)}]
\item Let $\Sigma_\gamma$ be a vertical cylinder that is a soliton with respect to $X\in\mathfrak k$ and has constant mean curvature $c$. Then either $c=0$, $\gamma$ is a geodesic and $\pi_*X$ is tangent to $\gamma$; or $\kappa<0$, $c^2=-\kappa$, $\Sigma_\gamma$ is a horocylinder, and
\[
\pi_*X=\sqrt{-\kappa}\;\Xi+b\,P,\qquad b\in\R,
\]
where $P$ is a parabolic Killing field fixing the centre of the horocycle and $\Xi$ is the Killing field of the translations along a geodesic ending at that centre, of unit speed on its axis and pointing towards the centre. Conversely, every horocylinder is a soliton for these fields.
\item Let $Y=\partial_\theta+a\,\xi$ in the elliptic model \eqref{eq:metric}, and let $\Sigma$ be a connected $Y$-invariant soliton with respect to $X=p\,\xi+b\,\partial_\theta$, with $\mu=p-ab\neq0$. If $\Sigma$ has constant mean curvature, or if its angle function $\la\xi,N\ra$ is constant, then $\kappa>0$ and $\Sigma$ is the minimal tube $T_0$.
\end{enumerate}
\end{theorem}

\begin{proof}
(a) Let $V=\pi_*X$, let $\mathcal J$ be the rotation by $\frac\pi2$ in $\M$ with $n=\mathcal JT$, where $T$ is the unit tangent of $\gamma$, and write $\nabla_UV=\varpi\,\mathcal JU$, which is possible because $V$ is Killing. Along $\gamma$ put $\phi=\la V,T\ra$ and $\psi=\la V,n\ra$. Using $\nabla_TT=k_gn$, $\nabla_Tn=-k_gT$ and the identity $\nabla_U(\nabla V)=-R(V,U)$ for Killing fields, which gives $T(\varpi)=-\kappa\psi$, we obtain
\begin{equation}\label{eq:killingode}
\phi'=k_g\psi,\qquad \psi'=\varpi-k_g\phi,\qquad \varpi'=-\kappa\,\psi .
\end{equation}
By Theorem~\ref{thm:cyl}, $\Sigma_\gamma$ is a soliton of constant mean curvature $c$ if and only if $k_g\equiv c$ and, since the soliton equation is $k_g=\la V,n\ra=\psi$, also $\psi\equiv c$. Then \eqref{eq:killingode} gives $\phi'=c^2$ and $\varpi=c\phi$, so $c^3=\varpi'=-\kappa c$. If $c=0$, then $\gamma$ is a geodesic and $\psi\equiv0$. If $c\neq0$, then $c^2=-\kappa$, so $\kappa<0$ and $\gamma$, having constant curvature $\sqrt{-\kappa}$, is a horocycle. Conversely, if $\gamma$ is a horocycle with $k_g=c=\sqrt{-\kappa}$, the solutions of \eqref{eq:killingode} with $\psi\equiv c$ are those with initial values $(\phi_0,c,c\phi_0)$, a one-parameter family; since a Killing field is determined by its value and its covariant derivative at a point, the fields $V$ with $\psi\equiv c$ form an affine line. In the half-plane model $\{y>0\}$ with metric $(dx^2+dy^2)/(-\kappa y^2)$ and $\gamma=\{y=1\}$, $n=\sqrt{-\kappa}\,y\,\partial_y$, this line is $\{-\kappa(x\partial_x+y\partial_y)+b\,\partial_x\}$: indeed $\la x\partial_x+y\partial_y,n\ra=1/\sqrt{-\kappa}$ and $\la\partial_x,n\ra=0$ on $\gamma$. Here $\partial_x$ is parabolic and $\sqrt{-\kappa}\,(x\partial_x+y\partial_y)$ has unit length on its axis $\{x=0\}$.

(b) By Proposition~\ref{prop:H}, $H=\mu\la\xi,N\ra=\mu q\cos\sigma$ on a soliton, so the two hypotheses are equivalent; let $H\equiv H_0$. If $H_0=0$, then $\cos\sigma\equiv0$, so $\varrho$ is constant and $\sigma'=0$, which by \eqref{eq:S} forces $\ct(\varrho)=0$: the surface is $T_0$. Suppose $H_0\ne0$. Then $\cos\sigma=H_0/(\mu q)\neq0$, so $\varrho$ is a parameter along the profile, and $H=\sigma'+\ct\sin\sigma$ reads $(s\sin\sigma)'=H_0\,s$ in terms of $\varrho$. Since $m'=2s$, there is a constant $C$ with
\[
s\sin\sigma=\tfrac12H_0\,m+C,\qquad s\cos\sigma=\frac{H_0}{\mu}\sqrt{s^2+(a-\tau m)^2}.
\]
Squaring, adding, and using $s^2=m-\frac\kappa4m^2$ from \eqref{eq:ids}, we get a polynomial identity in $m$ on an interval:
\[
\big(\tfrac12H_0m+C\big)^2+\frac{H_0^2}{\mu^2}\Big(m-\frac\kappa4m^2+(a-\tau m)^2\Big)=m-\frac\kappa4m^2 .
\]
The constant term gives $C^2+H_0^2a^2/\mu^2=0$, so $C=0$ and $a=0$. The coefficient of $m$ then gives $H_0^2=\mu^2$, and the coefficient of $m^2$ gives $\frac14\mu^2+\tau^2-\frac\kappa4=-\frac\kappa4$, that is, $\mu=0$, a contradiction.

\end{proof}

By Proposition~\ref{thm:flow}, under the mean curvature flow a horocylinder evolves through horocylinders with the same centre, moving towards it at constant speed, as the horocycles of $\Hy^2(\kappa)$ do under the curve shortening flow.

\subsection{The parabolic and hyperbolic classes}
The next result is the counterpart of Theorem~\ref{thm:cmc}(b).

\begin{proposition}\label{prop:cmcPH}
Let $\kappa=-k^2<0$, $\mu\ne0$, and let $\Sigma$ be a $Y$-invariant soliton with respect to $X=\mu\,\xi+b\,Y$, where $Y=\partial_\theta+a\,\xi$ in the parabolic or in the hyperbolic model. Suppose that $\Sigma$ has constant mean curvature or constant angle $\la\xi,N\ra$. Then either $\Sigma$ is the minimal plane $\mathcal A$ of the hyperbolic model, or $\Sigma$ is congruent to the homogeneous surface $\Pi_\mu$ of Proposition~\ref{prop:homog}. The second case occurs exactly when $a=0$ in the parabolic model and when $a=\pm\mu/k$ in the hyperbolic model; in the latter case, for $\mu>0$ and $a=\mu/k$, it is the graph $G_\eta$ with $\sin\eta=2\tau/\sqrt{k^2+4\tau^2+\mu^2}$.
\end{proposition}

\begin{proof}
As in Theorem~\ref{thm:cmc}(b), the two hypotheses are equivalent because $H=\mu q\cos\sigma$; let $H\equiv H_0$. If $H_0=0$, then $\cos\sigma\equiv0$, $\varrho$ is constant and $\sigma'=0$ forces $f'(\varrho)=0$: this is $\mathcal A$. Let $H_0\ne0$. Then $\varrho$ is a parameter, $H=\sigma'+\frac{f'}f\sin\sigma$ reads $(f\sin\sigma)'=H_0f$, and since $M'=2f$,
\[
f\sin\sigma=\tfrac12H_0M+C,\qquad f\cos\sigma=\frac{H_0}{\mu}\sqrt{f^2+(a-\tau M)^2},
\]
so that
\begin{equation}\label{eq:polyPH}
\big(\tfrac12H_0M+C\big)^2+\frac{H_0^2}{\mu^2}\big(f^2+(a-\tau M)^2\big)=f^2 .
\end{equation}
Conversely, if \eqref{eq:polyPH} holds identically, these formulas define a solution of \eqref{eq:S} with $H\equiv H_0$. In the parabolic model $f^2=\frac{k^2}4M^2$, and \eqref{eq:polyPH} is a polynomial identity in $M$: the constant term gives $C=0$ and $a=0$, and the coefficient of $M^2$ gives $H_0^2=\mu^2k^2/(k^2+4\tau^2+\mu^2)$; then $\sin\sigma=H_0/k$ is constant and $\Sigma=\Pi_\mu$. In the hyperbolic model $f^2=1+\frac{k^2}4M^2$; the coefficients of $M^2$, $M$ and $1$ give
\[
H_0^2=\frac{\mu^2k^2}{k^2+4\tau^2+\mu^2},\qquad C=\frac{2a\tau H_0}{\mu^2},\qquad C^2+\frac{H_0^2}{\mu^2}(1+a^2)=1,
\]
and substituting the first two relations in the third gives $a^2=\mu^2/k^2$. For each of the two values of $a$ the solution is unique up to reversal and vertical translation, and, since $f(0)=1$, it crosses $\{\varrho=0\}$ with $\sin\eta=C$. On the other hand, by Proposition~\ref{prop:homog}, $\Pi_\mu$ is a soliton with respect to $\mu\xi$ with constant mean curvature, invariant under the group generated by $D+\frac\mu k\xi$; the field $D$ is of hyperbolic type, of unit length and horizontal on the vertical plane over its axis, so in the hyperbolic model built on that axis $D+\frac\mu k\xi=\pm(\partial_\theta\pm\frac\mu k\xi)$, according to the orientation of the axis. Hence the solutions found are $\Pi_\mu$ and its image under $\iota$.
\end{proof}

\begin{proof}[Proof of Theorem~\ref{thm:cmcintro}]
That the horocylinders and the surfaces $\Pi_m$ are solitons, with the stated values of $H$, is contained in Theorem~\ref{thm:cmc}(a) and Proposition~\ref{prop:homog}(b),(c). Conversely, let $\Sigma$ be a soliton with respect to $X\in\mathfrak k$, invariant under $Y\in\mathfrak k$, with $H\equiv H_0\ne0$. If $Y\in\R\xi$, $\Sigma$ is a vertical cylinder and Theorem~\ref{thm:cmc}(a) applies. Otherwise we are in one of the cases of Proposition~\ref{prop:normaliser}. In case (c), $\Sigma$ is a vertical cylinder, to which Theorem~\ref{thm:cmc}(a) applies, a slice, which is minimal, or a surface $\Pi_m$. In case (a), $X\equiv\mu\xi$ modulo $Y$ with $\mu\ne0$, since $\mu=0$ gives $H=0$. If $\pi_*Y$ is elliptic, Theorem~\ref{thm:cmc}(b) shows that $H_0\ne0$ is impossible; if $\pi_*Y$ is parabolic or hyperbolic, Proposition~\ref{prop:cmcPH} gives $\Sigma\subset\Pi_\mu$; and if $\kappa=0$ and $\pi_*Y$ is a translation, then by Proposition~\ref{thm:trans} $H=\mu\cos\big(\mu(G(\varrho)-c)\big)G'(\varrho)$ along the profile, which is not constant on any interval. In case (b), and in case (a) with $\pi_*Y$ parabolic of pitch zero, Theorem~\ref{thm:par0} applies: if the profile is not a line, then $\sigma$ is not constant and $H=\sigma'+k\sin\sigma=|V|\sin(\vartheta_0-\sigma)+k\sin\sigma$ is constant on an interval of values of $\sigma$ only if $V=k\,\partial_\varrho$, where $H\equiv0$.
\end{proof}

\section{Proof of the classification and known cases}\label{sec:other}

We can now prove the main theorem, and then compare it with the results that were known in particular spaces.

\begin{proof}[Proof of Theorem~\ref{thm:class}]
If $Y\in\R\xi$, then $\Sigma$ is a union of fibres, that is, a vertical cylinder, and Theorem~\ref{thm:cyl} gives (1). Otherwise $\pi_*Y\ne0$ and, by Lemma~\ref{lem:types}, $Y=\partial_\theta+a\xi$ in one of the four models of Lemma~\ref{lem:unified}. We apply Proposition~\ref{prop:normaliser}. In case (c), $\Sigma$ is a vertical cylinder, a slice, which is minimal, or, by Proposition~\ref{prop:homog}(a), a surface $\Pi_m$, which is a soliton exactly for the fields of Proposition~\ref{prop:homog}(c) and is minimal if $m=0$; this is (2). In case (b), $\pi_*Y$ is parabolic of pitch zero, $X=\alpha\xi+\gamma D+\beta Y$ with $\gamma\ne0$, and Theorem~\ref{thm:par0} gives the first part of (5), the surfaces over lines being covered by (1) and (2). In case (a), $X\equiv\mu\,\xi$ modulo $Y$ and, by Lemma~\ref{lem:complete}, the profile of $\Sigma$ is an orbit of \eqref{eq:S} defined on its maximal interval, continued across the axis when it reaches it. If $\mu=0$ then $H=\mu\la\xi,N\ra=0$; so $\mu\ne0$, and the solutions of \eqref{eq:S} are classified by Theorems~\ref{thm:pos} and~\ref{thm:neg} in the elliptic model, by Proposition~\ref{thm:trans} in the translation model, where $a=0$ by Lemma~\ref{lem:types} and $\tau\ne0$, by Theorems~\ref{thm:par0} and~\ref{thm:parscrew} in the parabolic model and by Theorem~\ref{thm:hyp} in the hyperbolic model. The minimal solutions with $\mu\neq0$, namely the tube $T_0$, the vertical planes of $\Nil$ and the plane $\mathcal A$, are excluded by hypothesis. The converse and the embeddedness are contained in the results quoted.
\end{proof}

\begin{remark}[Relation with known results]\label{rem:known}
Particular cases of the results of this section are known in two spaces. The works quoted below use the mean $H/2$ of the principal curvatures and Killing fields with a fixed normalisation, so their equations correspond to the speed $\mu=2$ here. In the half-plane model, $\partial_x$ is the parabolic field $Y$ of pitch zero and $x\partial_x+y\partial_y=-D/k$.

\emph{(a) $\Hy^2\times\R$ ($\tau=0$, $k=1$).} Bueno and L\'opez \cite{BL-grim} classify the surfaces invariant under vertical, parabolic or hyperbolic translations that are solitons with respect to one of the fields $\partial_z$, $\partial_x$, $x\partial_x+y\partial_y$; see also \cite{LMa,LP} for vertical translators with these symmetries in $M\times\R$ and $\Hy^n\times\R$. Their parabolic examples are the cases $(\alpha,\gamma)=(2,0)$, $(0,-2)$ and $(0,0)$ of Theorem~\ref{thm:par0}: \cite[Theorem~4.1]{BL-grim} gives the surface $z=-2\log y$, which is $\Pi_2$, and an explicit surface which is the grim reaper of velocity $V=\partial_\varrho+2\,\partial_z$; \cite[Theorem~6.2]{BL-grim} gives the slices and the surfaces lying between two slices at distance $\pi$, in agreement with $|V|=1$; and the minimal case is in \cite[Section~3]{BL-grim}. Surfaces invariant under a parabolic translation composed with a vertical one, the class of Theorem~\ref{thm:parscrew} for $\tau=0$, are the \emph{tilted} grim reapers of \cite[Theorem~4.3]{BL-grim}, where they are described as embedded vertical bi-graphs with two contact points with the ideal boundary; these are the surfaces $W_d$. The entire graph $\mathfrak B$ of Theorem~\ref{thm:parscrew}\textup{(i)} does not appear there.

Finally, \cite[Theorem~4.4]{BL-grim} treats the hyperbolic translations by a phase plane with two equilibria that represent the vertical plane over the axis, and finds four types of generating curves, which correspond to $G_0$, $G_\eta$, the separatrices and $W_d$ in Theorem~\ref{thm:hyp} for $\tau=0$, $a=0$, $\mu=2$; the limit angle $\arctan2$ found there is $\sigma_\infty$.

\emph{(b) $\mathrm{SL}(2,\R)$ with the metric of \cite{LM-SL2}, a quotient of $\mathbb E(-4,1)$ ($k=2$, $\tau=1$).} The surfaces invariant under the subgroup $N$ of the Iwasawa decomposition form the parabolic class of pitch zero, and L\'opez and Munteanu integrate explicitly the solitons with respect to the vertical field $\xi$, to $\partial_x=Y$ and to $x\partial_x+y\partial_y$ \cite[Theorems~3.1, 4.1 and~5.1]{LM-SL2}. These are the cases $(\alpha,\gamma)=(2,0)$, $(0,0)$ and $(0,-1)$ of Theorem~\ref{thm:par0}; in particular the solution of constant mean curvature of \cite[Theorem~4.1]{LM-SL2}, with $|H|/2=1/\sqrt3$, is $\Pi_2$. The surfaces called invariant under the subgroup $A$ in \cite{LM-SL2} are parametrised there, in the notation of that paper, as $n(x(s))\,a(t)\,k(\theta(s))$; this class is different from that of Theorem~\ref{thm:hyp}, whose surfaces are the orbits of a curve under the lifts of the dilations of the half-plane. The surfaces invariant under the compact subgroup $K$ are vertical cylinders, so the corresponding solitons are described by Theorem~\ref{thm:cyl} and \cite{dST}; the surfaces invariant under rotations or screw motions about a fibre, studied in Sections~\ref{sec:axis}--\ref{sec:neg}, are not considered in \cite{LM-SL2}.

\end{remark}

\subsection*{Some open questions}
The results of this paper concern surfaces with a one-parameter symmetry, and they leave open the questions that go beyond ordinary differential equations. We mention five.

\emph{Entire graphs.} In $\R^3$ the bowl is the only translator that is an entire graph \cite[Corollary~1.3]{SX}, a consequence of the convexity theorem of \cite{SX} and of the classification of the entire convex translators in \cite{Wa}. Is the bowl $\Sigma_0$ of Theorem~\ref{thm:neg} the only entire vertical graph of $\Nil$ that is a soliton with respect to $\xi$? For $\kappa<0$ the corresponding statement is false: the surfaces $\Pi_\mu$ of Proposition~\ref{prop:homog}, $\mathfrak B$ of Theorem~\ref{thm:parscrew} and $G_\eta$ of Theorem~\ref{thm:hyp} are entire vertical graphs over $\Hy^2(\kappa)$ and solitons with respect to $\mu\,\xi$, and $\Pi_\mu$, which has constant mean curvature, is not congruent to the bowl. The problem there is to describe all the entire vertical graphs that are solitons with respect to $\xi$, for instance in terms of their behaviour at the ideal boundary of $\Hy^2(\kappa)$, and to characterise the bowl among them. In $\Hy^2\times\R$ the bowl is the only properly immersed translator with finite topology and one end that is smoothly asymptotic to it \cite{Bu-uniq}; the proof uses reflections across vertical planes, which are not isometries when $\tau\ne0$.

\emph{Berger spheres.} Are the solitons of Theorem~\ref{thm:pos} the only complete solitons with respect to $\xi$ of a Berger sphere whose ends accumulate on a Clifford torus?

\emph{Stability.} Section~\ref{sec:stab} treats perturbations with the same symmetry, for the parabolic class of pitch zero and, when $\kappa<0$, for the entire graphs $\mathfrak B$, $G_\eta$ and the bowls. Are the bowls of $\Nil$ asymptotically stable (Remark~\ref{rem:transport}), as the bowl of $\R^3$ is \cite{CSS}? What happens to the surfaces with two ends? And which solitons are stable under perturbations without symmetry? For the horospheres of hyperbolic space, dynamical stability as radial graphical solutions was established in \cite{LR-stab}.

\emph{The role in the flow.} A blow-up of the mean curvature flow of $\E$ at a singularity is a flow in Euclidean space (compare Proposition~\ref{prop:scaling}), so the solitons of $\E$ are not models of singularities: they can only appear without rescaling, as limits for large times. For $\kappa\le0$, does the flow of an entire vertical graph with the asymptotic behaviour of the bowl converge to $\Sigma_0$, up to the isometries generated by $\xi$, without assuming rotational symmetry? And which eternal solutions of the flow in $\E$ are solitons?

\emph{Embeddedness.} It is settled here only for the classes listed in Theorem~\ref{thm:class}: we do not know which of the surfaces of Theorem~\ref{thm:pos}, and which of the helicoidal surfaces of Theorem~\ref{thm:neg}, are embedded.

\section{Homotheties and limits}\label{sec:limits}

\subsection{Scaling}
\begin{proposition}\label{prop:scaling}
For $\lambda>0$, the space $\E$ with its metric multiplied by $\lambda^2$ is isometric to $\mathbb E(\kappa/\lambda^2,\tau/\lambda)$. Under this identification a $Y$-invariant soliton of pitch $a$ and speed $\mu$ becomes a soliton of pitch $\lambda a$ and speed $\mu/\lambda$. Hence the solitons of Theorems~\ref{thm:pos} and~\ref{thm:neg} depend, up to homothety, only on
\[
\frac{\kappa}{\tau^2},\qquad \frac{\mu}{|\tau|},\qquad a\,\tau\qquad(\tau\ne0),
\]
and in $\Nil$ only on $\mu/|\tau|$ and $a\tau$.
\end{proposition}

\begin{proof}
The substitution $(\varrho,\theta,z)\mapsto(\lambda\varrho,\theta,\lambda z)$ in \eqref{eq:metric}, together with $s_{\kappa/\lambda^2}(\lambda\varrho)=\lambda s_\kappa(\varrho)$ and $m_{\kappa/\lambda^2}(\lambda\varrho)=\lambda^2m_\kappa(\varrho)$, gives the first claim. For the metric $g'=\lambda^2g$ we have $H'=H/\lambda$, $N'=N/\lambda$ and $g'(X,N')=\lambda\la X,N\ra$, so a soliton with respect to $X$ for $g$ is a soliton with respect to $X/\lambda^2$ for $g'$. The unit vertical field of $g'$ is $\xi'=\xi/\lambda$; hence $\mu\xi/\lambda^2=(\mu/\lambda)\xi'$ and $Y=\partial_\theta+a\xi=\partial_\theta+\lambda a\,\xi'$.
\end{proof}

The constants of the main theorems are consistent with this: $\mu_*$ is homogeneous of degree $-1$ under $(\kappa,\tau,a)\mapsto(\kappa/\lambda^2,\tau/\lambda,\lambda a)$, and $\tan\sigma_\infty$ is invariant.

\begin{remark}\label{prop:cont}
The profiles $\Gamma_0$ and $\Gamma_d$ depend continuously on $(\kappa,\tau,a,\mu)$, uniformly on compact arc length intervals: for $\Gamma_d$ this is the continuous dependence of the solutions of \eqref{eq:S} on parameters, and for $\Gamma_0$ it follows because the contraction $\mathcal T$ in the proof of Proposition~\ref{prop:axis} depends continuously on the parameters, with a uniform contraction constant on compact sets. Hence the solitons $\Sigma_d$ of $\Nil$ and $\PSL$ converge on compact sets, as $\tau\to0$, to those of $\R^3$ and $\Hy^2(\kappa)\times\R$, and those of the Berger spheres and of $\PSL$ converge, as $\kappa\to0$, to those of $\Nil$. The convergence is not uniform at infinity. In $\Nil$, $\tan\sigma_\infty=\mu/|\tau|\to\infty$ as $\tau\to0$, in agreement with $\sigma\to\frac\pi2$ in $\R^3$, and the transition takes place at distance $\varrho\sim1/|\tau|$ from the axis; and as $\kappa\to0^-$ with $\tau\ne0$ fixed, the limit angle jumps from $\arctan(\mu/2|\tau|)$ to $\arctan(\mu/|\tau|)$.
\end{remark}

\subsection{The sub-Riemannian limit of the Heisenberg group}
Let $\kappa=0$. In the coordinate $\tilde z=z/\tau$ the metric \eqref{eq:metric} is $d\varrho^2+\varrho^2d\theta^2+\tau^2(d\tilde z-\varrho^2d\theta)^2$, which converges as $\tau\to\infty$ to the sub-Riemannian structure of the Heisenberg group. A soliton of speed $\mu$ satisfies $H=v\,\la\partial_{\tilde z},N\ra$ with $v=\mu/\tau$, so the natural limit is $\tau\to\infty$ with $v$ fixed. Pipoli \cite[Theorem~1.2]{Pi} studied the limit $\tau\to\infty$ with the speed $\mu$ fixed, in which $v\to0$: there the bowl converges to a horizontal plane and the translating catenoids to an explicit surface which is minimal for the sub-Riemannian structure. The next proposition describes the bowls in the other regime.

\begin{proposition}\label{prop:subriem}
Let $\kappa=0$, $a=0$ and $v>0$. There is a function $\Psi_v:[0,\infty)\to[0,v)$, increasing from $\Psi_v(0)=0$ to $\lim_{x\to\infty}\Psi_v(x)=v$, such that for every $\tau>0$ the bowl of speed $\mu=v\tau$ in $\mathbb E(0,\tau)$ has
\[
\tan\sigma(\varrho)=\Psi_v(\tau\varrho).
\]
As $\tau\to\infty$, the bowls converge, in the coordinates $(\varrho,\theta,\tilde z)$ and uniformly on compact sets, to the paraboloid
\[
\tilde z=\frac v2\,\varrho^2 .
\]
\end{proposition}

\begin{proof}
For $a=0$, $\mu\varrho q=v\,p(\tau\varrho)$ with $p(x)=x/\sqrt{1+x^2}$, so in the variable $x=\tau\varrho$ the function $w=\tan\sigma$ satisfies
\[
x\,\frac{dw}{dx}=(1+w^2)\big(v\,p(x)-w\big),
\]
an equation that does not involve $\tau$. Let $\Psi_v$ be the solution corresponding to the bowl for $\tau=1$, which by Proposition~\ref{prop:axis} is the unique solution with $w\to0$ as $x\to0$; this proves the first formula, which is also a consequence of Proposition~\ref{prop:scaling}. Since $p<1$, the constant $v$ is a strict supersolution, so $\Psi_v<v$; and $\Psi_v\to v$ by Lemma~\ref{lem:end}. Where $\Psi_v'=0$ we have $\Psi_v=vp$ and $x\Psi_v''=(1+\Psi_v^2)\,v\,p'>0$, so every critical point is a strict minimum; since $\Psi_v>0=\Psi_v(0)$ near $0$, there is none, and $\Psi_v$ is increasing. Finally, by \eqref{eq:gauge},
\[
\frac{d\tilde z}{d\varrho}=\frac{\tan\sigma}{\tau q}=\Psi_v(\tau\varrho)\,\frac{\sqrt{1+\tau^2\varrho^2}}{\tau}\ \longrightarrow\ v\,\varrho\qquad(\tau\to\infty)
\]
for every $\varrho>0$, with $0\le d\tilde z/d\varrho\le v(\varrho+1/\tau)$; by dominated convergence $\tilde z(\varrho)\to v\varrho^2/2$ uniformly on compact sets.
\end{proof}

\appendix

\section{The models used in the figures}\label{sec:special}

In the Cartan coordinates $(x,y,z)$ of Section~\ref{sec:prelim} we have $x+iy=r\,e^{i\theta}$ with
\begin{equation}\label{eq:chart}
r(\varrho)=\frac{2}{\sqrt\kappa}\tan\frac{\sqrt\kappa\,\varrho}{2}\quad(\kappa>0),\qquad r=\varrho\quad(\kappa=0),\qquad r(\varrho)=\frac{2}{\sqrt{-\kappa}}\tanh\frac{\sqrt{-\kappa}\,\varrho}{2}\quad(\kappa<0).
\end{equation}
The model is all of $\R^3$ when $\kappa\ge0$ (for $\kappa>0$ the fibre $F_\kappa$ is at infinity) and the solid cylinder $r<2/\sqrt{-\kappa}$ when $\kappa<0$. The field $Y=\partial_\theta+a\,\partial_z$ generates Euclidean screw motions of the chart, so a $Y$-invariant surface with profile $(\varrho(t),\zeta(t))$ is the Euclidean surface of revolution ($a=0$) or helicoidal surface ($a\ne0$)
\[
(t,u)\longmapsto\big(r(\varrho(t))\cos u,\ r(\varrho(t))\sin u,\ \zeta(t)+a\,u\big).
\]
The axis $F_0$ is the $z$-axis, and for $\kappa>0$ the minimal tube $T_0$ is the cylinder $r=2/\sqrt\kappa$. For $\kappa>0$ the Cartan model hides the fact that the space is a sphere: the fibres are closed, and $T_0$ is a torus. For the Berger spheres, $\kappa=4$, we therefore use $\Sp^3\subset\mathbb{C}^2$ instead. Let $\eta$ be the $1$-form dual to the Hopf field $p\mapsto ip$ with respect to the round metric $g_1$, so that $\mathbb E(4,\tau)$ is $\Sp^3$ with the metric $g_1+(\tau^2-1)\,\eta\otimes\eta$. In the coordinates of the elliptic model, where $s=\frac12\sin2\varrho$ and $m=\sin^2\varrho$, the map
\begin{equation}\label{eq:S3chart}
(\varrho,\theta,z)\longmapsto\big(\cos\varrho\;e^{-iz/\tau},\ \sin\varrho\;e^{i(\theta-z/\tau)}\big)
\end{equation}
is a local isometry onto this metric: with $\alpha=-z/\tau$ and $\beta=\theta-z/\tau$ one has $\eta=d\alpha+\sin^2\!\varrho\,d\theta$ and $g_1-\eta\otimes\eta=d\varrho^2+\sin^2\!\varrho\cos^2\!\varrho\,d\theta^2$. The fibres are the Hopf circles, of length $2\pi\tau$, the axis $F_0$ is the great circle $\{z_2=0\}$, the antipodal fibre $F_\kappa$ is $\{z_1=0\}$, and $T_0$ is the Clifford torus $|z_1|=|z_2|$. Composing \eqref{eq:S3chart} with the stereographic projection from the point $(0,i)\in F_\kappa$,
\[
(z_1,z_2)\longmapsto\frac{(\operatorname{Re}z_1,\ \operatorname{Im}z_1,\ \operatorname{Re}z_2)}{1-\operatorname{Im}z_2},
\]
$F_0$ becomes the unit circle of the horizontal plane, $F_\kappa$ the vertical axis, and $T_0$ the torus of revolution obtained from the circle of radius $1$ centred at distance $\sqrt2$ from the axis. This projection is not isometric, and it is conformal only for the round metric $\tau=1$.

\begin{figure}[htbp]
\centering
\includegraphics[width=0.86\textwidth]{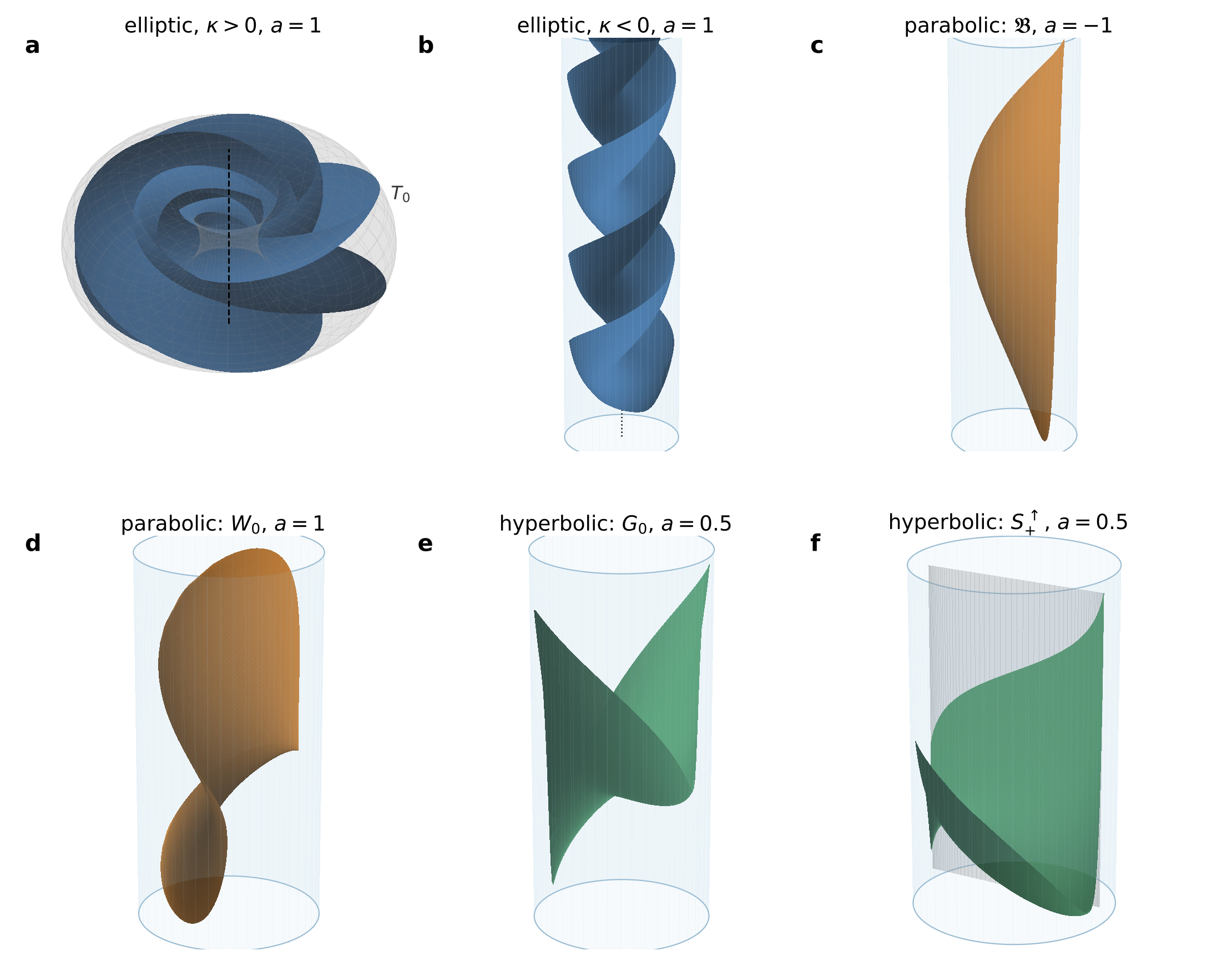}
\caption{Solitons of Theorem~\ref{thm:class}. (a) Berger sphere $\mathbb E(4,0.6)$, $\mu=2<\mu_*\approx6.88$, in the stereographic projection of $\Sp^3$: the helicoidal soliton $\Sigma_0$ of pitch $a=1$ of Theorem~\ref{thm:pos}, which contains the axis $F_0$. Only the part between $F_0$ and the first crossing of the minimal Clifford torus $T_0$ (grey) on each side is drawn, swept by the whole orbit of $Y$, which is closed because $a/\tau=5/3$ is rational; the surface continues across $T_0$, on which its two ends accumulate. The dashed line is the fibre $F_\kappa$. (b)--(f) $\mathbb E(-1,1)$, $\mu=1$, in the Cartan model; the transparent cylinder $r=2$ is the boundary of the model. (b) The helicoidal soliton $\Sigma_0$ of pitch $a=1$ of Theorem~\ref{thm:neg}, which contains the axis (two turns). (c) Parabolic class: the entire graph $\mathfrak B$ of Theorem~\ref{thm:parscrew} for $a=-1$, the pitch opposite to that of Figure~\ref{fig:parab}(d). (d) The surface $W_0$ of the same theorem for $a=1$. (e) Hyperbolic class (Theorem~\ref{thm:hyp}), pitch $a=0.5$: the entire graph $G_0$. (f) The separatrix soliton $S^{\uparrow}_{+}$ for $a=0.5$, asymptotic to the plane $\mathcal A$ (grey). In (c) and (d) only the part of the surface over the disc $r<1.5$ is drawn.}\label{fig:surfnew}
\end{figure}

Figure~\ref{fig:surfnew} shows solitons of each class: panel (a) in the model of $\Sp^3$ just described, and the others in the Cartan model, where for the parabolic and hyperbolic classes the horocyclic and Fermi models of Section~\ref{sec:models} are first mapped isometrically to the Cartan model. We chose helicoidal solitons of the elliptic class in a Berger sphere and in $\PSL$, and solitons of non-zero pitch of the parabolic and hyperbolic classes, which are among the cases of Theorem~\ref{thm:class} that do not appear in the works discussed in Remark~\ref{rem:known}.

\clearpage

\subsection*{Declaration on the use of AI tools}

During the preparation of this work, the author used the generative AI assistant Claude (model Claude Fable 5.2, Anthropic, accessed through claude.ai) exclusively for auxiliary tasks related to manuscript preparation. Specifically, the tool was used for orthographic revision, assistance with typing and formatting mathematical expressions and text in LaTeX, and assistance in developing Python code used to generate the figures presented in the manuscript. The tool was not used to develop mathematical results, formulate conjectures, perform mathematical computations, establish proofs, or draw scientific conclusions. The author takes full responsibility for the mathematical content, arguments, results, and conclusions of the paper, as well as for the final version of the manuscript.

\end{document}